\documentclass[reqno,10pt]{amsart}
\usepackage{mathrsfs}  
\usepackage{dsfont}
\usepackage{cancel} 
\usepackage[dvipsnames]{xcolor}
\usepackage{enumitem}
\usepackage{mathtools}
\usepackage[final]{hyperref}
\usepackage{bm}
\usepackage{subcaption}
\usepackage{comment}
\usepackage{xargs}
\usepackage{soul}
\usepackage{subcaption}
\usepackage[textsize=tiny,textwidth=2.05cm]{todonotes}
\newcommandx{\task}[2][1=]{\todo[linecolor=blue,backgroundcolor=blue!30,#1]{#2}}
\newcommandx{\note}[2][1=]{\todo[linecolor=green,backgroundcolor=green!30,#1]{#2}}
\newcommandx{\error}[2][1=]{\todo[linecolor=red,backgroundcolor=red!30,#1]{#2}}
\usepackage{marginnote}
\usepackage[dvipsnames]{xcolor}
\usepackage{mathrsfs}
\usepackage{mathtools}
\usepackage{esint}
\usepackage{stackengine}
\usepackage{hyperref}
\usepackage{tikz}
\usetikzlibrary{calc,patterns,angles,quotes}
\usepackage{bbm}
\usepackage{tkz-euclide}
\usepackage{relsize}

\usepackage[backend=biber, giveninits=true, sorting = nyt]{biblatex}		

\renewbibmacro{in:}{%
	\ifentrytype{article}{}{\printtext{\bibstring{in}\intitlepunct}}}
\bibliography{references}

\AtEveryBibitem{%
	\clearfield{issn} 
	\clearfield{doi} 
    \clearfield{isbn}
    \clearfield{month}
	
	\ifentrytype{online}{}{
		\clearfield{url}
	}
}

\newtheorem{theorem}{Theorem}[section]
\newtheorem{lemma}[theorem]{Lemma}
\newtheorem{proposition}[theorem]{Proposition}
\newtheorem{corollary}[theorem]{Corollary}

\theoremstyle{definition}
  \newtheorem{definition}[theorem]{Definition}

\theoremstyle{remark}
  \newtheorem{remark}[theorem]{Remark}

\newcommand{\dt}{\di t}
\newcommand{\dx}{\di x}
\newcommand{\ds}{\di s}

\newcommand{\eps}{\varepsilon}
\newcommand{\N}{\mathbb{N}}

\newcommand{\R}{\mathbb{R}}
\newcommand{\C}{\mathbb{C}}

\newcommand{\weakly}{\rightharpoonup}

\usepackage{stackengine}

\newcommand*{\di}{\mathrm{d}}

\newcommand{\en}{_{\varepsilon_n}}
\newcommand{\inftyzero}{_{\infty, 0}} 
\newcommand{\xiy}{^\xi_y}

\DeclareMathOperator{\dist}{dist}

\newcommand{\EEE}{\color{black}}

\newcommand{\I}{\mathcal{I}}
\renewcommand{\S}{\mathbb{S}}
\renewcommand{\L}{\mathcal{L}}
\renewcommand{\H}{\mathcal{H}}

\DeclarePairedDelimiterX\setof[1]\{\}{#1}
\DeclarePairedDelimiterX\abs[1]\lvert\rvert{#1}
\DeclarePairedDelimiterX\norm[1]\lVert\rVert{#1}
\DeclarePairedDelimiterX\sprod[2]\langle\rangle{#1, #2}

\usepackage{enumitem}
\numberwithin{equation}{section}

\setlist[enumerate,1]{font=\normalfont}
\setlist[itemize,1]{font=\normalfont}
\newlist{thmlist}{enumerate}{1}
\setlist[thmlist]{label=(\roman{thmlisti}),
	ref=(\roman{thmlisti}),font=\normalfont,
	noitemsep}

\title[Ambrosio--Tortorelli  approximation of quasi-static 
    crack evolution]
    {Ambrosio--Tortorelli \EEE approximation of quasi-static 
    crack evolution
     in 
    planar linearized elasticity}

\subjclass[2020]{ 49J45, 70G75, 74A25,  74R10}
\keywords{Brittle materials, variational fracture, free-discontinuity problems, quasi-static crack propagation, irreversibility condition,  Ambrosio--Tortorelli,  $\Gamma$-convergence.}

\author[B.~Duong]{Ba Duc Duong}
\address[Ba Duc Duong]{
  Department of Mathematics \\
  Friedrich-Alexander Universit\"at Erlangen-N\"urnberg \\
  Cauerstr.~11, D-91058 Erlangen, Germany
}
\email{ba.duc.duong@fau.de}

\author[M. Friedrich]{Manuel Friedrich} 
\address[Manuel Friedrich]{Department of Mathematics, Johannes Kepler Universit\"at Linz. Altenbergerstrasse 69, 4040 Linz,
    Austria}
\email{manuel.friedrich@jku.at}

\thanks{    
\emph{Statement on the use of AI.}
AI-based tools (Claude, Anthropic) were used in the preparation of this
manuscript only for language editing of the abstract and the introduction,
as an aid in producing the TikZ code of the figures, and for a final check
of the proofs. During the latter, the AI tool suggested adding
Lemma~\ref{lem:slicing_blowup} and its proof. Apart from this, all
mathematical results, arguments, and proofs were developed by the authors.
The authors take full responsibility for the entire content of the paper.\EEE
\EEE}

\begin{document}

\begin{abstract}   
In this paper, we show that quasi-static crack evolutions in the sense of
Francfort and Marigo \cite{FrancfortMarigo1998} can be approximated by
quasi-static evolutions of the Ambrosio--Tortorelli functional in
2d linearized elasticity, where the crack is replaced by a
damage phase-field variable. For each small parameter $\varepsilon > 0$,
we construct a quasi-static evolution
$t \mapsto (u_\varepsilon(t), v_\varepsilon(t))$ of displacements and
phase-field variables which satisfies a global stability condition and an
energy balance for the elliptic approximation. As $\varepsilon \to 0$, we
prove that these evolutions converge to a quasi-static crack evolution. Compared to the scalar case
treated in \cite{Giacomini2005}, new difficulties arise in establishing
global stability of the limit displacement $u(t)$  due to the lack of control on the full gradient. \EEE To overcome them, we
show that regions of vanishing area where the phase-field variable is not
close to zero can be modified at small energetic cost, in the spirit of
the jump transfer lemma~\cite{FrancfortLarsen2003, FriedrichSolombrino2018}.
\end{abstract}

\maketitle

\section{Introduction}

 Phase-field models have become one of the most widely used tools for the
numerical simulation of fracture in brittle materials. In such models, the
sharp crack is replaced by a diffuse damage zone whose width is proportional
to a small regularization parameter $\eps > 0$, which is  described in
terms of an auxiliary scalar phase-field variable $v$. In the context of the variational theory of fracture, this approach goes
back to the seminal numerical experiments of {\sc Bourdin}, {\sc Francfort},
and {\sc Marigo} \cite{BourdinFrancfortMarigo2000}, who combined the
Ambrosio--Tortorelli regularization \cite{AmbrosioTortorelli1990} of the
Griffith energy with an alternate minimization algorithm in the
displacement and the phase-field variable. These ideas  were subsequently developed into a numerical scheme for
quasi-static crack growth based on time-discrete incremental minimization
under an irreversibility constraint \cite{Bourdin2007}, see also
\cite{BourdinFrancfortMarigo2008} for an extensive account. A key feature of
phase-field models is that the crack geometry does not need to be tracked
explicitly: curvilinear crack paths, branching, and coalescence of cracks
emerge from energy minimization without remeshing, and the resulting
elliptic problems can be treated with standard finite-element techniques.
This has triggered a vast literature in computational mechanics, see
\cite{AmbatiGerasimovDeLorenzis2015,  Wick2020, WuEtAl2020} for
comprehensive overviews.

From a mathematical point of view, the use of phase-field models is
justified by the fact that, as $\eps \to 0$, the regularized energies
converge in the sense of $\Gamma$-convergence \cite{dMaso1993} to a
sharp-interface Griffith energy. This has been established in various
settings, ranging from the scalar antiplane case
\cite{AmbrosioTortorelli1990} and the vectorial case with general bulk
energies \cite{Focardi2001} to linearized elasticity \cite{Chambolle2004, ChambolleCrismale2019,
 FocardiIurlano2014,  Iurlano2014}. This, however,
only guarantees the convergence of global minimizers of \emph{static}
problems, whereas numerical simulations compute \emph{evolutions} of
cracks driven by time-dependent loadings, typically obtained by
incremental minimization under an irreversibility constraint on the
phase-field variable. Whether such phase-field evolutions converge to a
physically meaningful sharp-crack evolution as $\eps \to 0$ is a
considerably more delicate question.  To the best of our knowledge, the only available result in that direction
for free-discontinuity problems  is due to {\sc Giacomini}
\cite{Giacomini2005} and concerns the scalar antiplane setting. The main
goal of the present paper is to  address this issue \EEE in the setting of
planar linearized elasticity.

The limiting model corresponds to the notion of quasi-static crack
evolution introduced by {\sc Francfort} and {\sc Marigo}
\cite{FrancfortMarigo1998}. In their approach, the evolution of a crack
is governed by the global minimization of a Griffith-type energy, in which
the elastic energy stored in the body competes with a surface energy
proportional to the area of the crack. Cast in the framework of
rate-independent systems, the model rests on three principles: cracks
cannot heal, the body is in equilibrium at each instant in time, and the total
energy is balanced by the work of the external loading, so that no
energy is dissipated beyond the creation of new crack surface. First
existence   results \EEE were obtained in \cite{dMasoToader2002_approximation_results, Chambolle2003}
in two dimensions, under a priori restrictions on the
topology of admissible cracks. Subsequent works dispensed with such
restrictions by passing to a weak formulation in the space of special
functions of bounded variation ($SBV$) \cite{AmbrosioFuscoPallara2000} and
suitable extensions of it. Without attempting to be exhaustive, we refer
to \cite{FrancfortLarsen2003} for the antiplane case, to
\cite{dMasoFrancfortToader2005, dMasoGiacominiPonsiglione2009,
dMasoLazzaroni2010} for nonlinear elasticity, and to
\cite{FriedrichSolombrino2018} for planar linearized elasticity. 
For alternative notions of evolution based on local stability, we refer
to \cite{dMasoToader2002_local_minimization, KneesMielkeZanini2008,
 Larsen2010, NegriOrtner2008}. Overviews
of the variational theory of fracture can be found in
\cite{BourdinFrancfortMarigo2008, Francfort2022}.

The literature on static approximation results for the Griffith functional
has largely overshadowed the analysis of evolutionary counterparts, and
rigorous results in this direction are relatively scarce. In the
phase-field context, the fundamental contribution is due to
{\sc Giacomini} \cite{Giacomini2005}, who considered a quasi-static
evolution of the Ambrosio--Tortorelli approximation in the antiplane
setting and showed its convergence to an irreversible quasi-static crack
evolution in the sense of \cite{FrancfortLarsen2003}. Other approximation
schemes for which the convergence to a quasi-static crack evolution has
been established include discontinuous finite-element approximations
\cite{GiacominiPonsiglione2003, GiacominiPonsiglione2006}, an adaptive
finite-element model \cite{CrismaleFriedrichSeutter2025}, and an
eigenfracture approach \cite{DuongFriedrich2026}. Moreover, crack
evolutions have been identified as effective variational limits of
atomistic models \cite{FriedrichSeutter2025}, in homogenization
\cite{GiacominiPonsiglione2006_Gamma_convergence_approach}, in
linearization \cite{FriedrichSteinkeStinson2025}, and in a
cohesive-to-brittle passage \cite{Giacomini2005_Size_effects}.

A different line of research focuses on the phase-field problem itself,
in particular on the time-discrete schemes used in practice and on
evolutions which are not based on global minimality. In this direction,
alternate minimization schemes and unilateral gradient flows have been
analyzed in \cite{AlmiBelzNegri2019,
AlmiNegri2020, BabadjianMillot2014, KneesNegri2017}, where the time-continuous limits are characterized, e.g.,
in terms of balanced viscosity evolutions. A general framework for such
parametrized quasi-static evolutions, including existence and
approximation results as well as an application to phase-field fracture,
has been developed in \cite{Negri2014} (see also \cite{Negri2013} for the
limit $\eps \to 0$ in the case of a prescribed crack path). In a static
setting, the convergence of critical points of the Ambrosio--Tortorelli
functional as $\eps \to 0$ has been studied in
\cite{FrancfortLeSerfaty2009, BabadjianMillotRodiac2024}.

In this paper, we extend the result of \cite{Giacomini2005} to the setting
of planar linearized elasticity. More precisely, for a given reference domain
$\Omega \subset \R^2$, displacements $u \colon \Omega \to \R^2$, and
phase-field variables $v \colon \Omega \to [0,1]$, we consider energies of
the form
\begin{align}\label{E1}
 F_\eps \EEE(u,v) = \int_{\Omega} (\eta_\eps + v^2 )\, \mathbb{C} e(u) : e(u)
\, {\rm d}x
+ \kappa \int_\Omega \Big( \frac{(1-v)^2}{2\eps} + \frac{\eps}{2} |\nabla v|^2 \Big)
\, {\rm d}x,
\end{align}
where $e(u) = \frac{1}{2}(\nabla u + \nabla u^T)$ denotes the symmetrized
gradient, $\mathbb{C}$ is the elasticity tensor, $\kappa > 0$ is the
 fracture \EEE toughness, and $0 < \eta_\eps \ll \eps$. As $\eps \to 0$, these energies
$\Gamma$-converge to the Griffith energy
\begin{align}\label{E2}
 F \EEE (u) = \int_{\Omega} \mathbb{C} e(u) : e(u) \, {\rm d}x
+ \kappa \, \mathcal{H}^{1}(J_u)
\end{align}
for $u \in GSBD^2(\Omega)$, see \cite{Chambolle2004, Iurlano2014,
ChambolleCrismale2019}. Note that this extension, while seemingly natural, is highly non-trivial,
also in comparison with the vectorial setting of \cite{Focardi2001}. In
fact, the natural functional framework for linearized elasticity is the
space $GSBD$ of \emph{generalized special functions of bounded
deformation} \cite{dMaso2013}, which is analytically considerably more
delicate than $(G)SBV$. In particular, the elastic energy only controls
the symmetrized gradient of the displacement. In order not to overburden
the reader with technicalities related to this generalized space, we also
discuss a variant of our result under $L^\infty$-constraints on the
displacements, which can be formulated in the space $SBD$
\cite{AmbrosioCosciadMaso1997}.

We first show that, for fixed $\eps > 0$, there exists a quasi-static
phase-field evolution for the energy \eqref{E1}, where irreversibility is
enforced by requiring the phase-field variable to be non-increasing in
time, see Proposition~\ref{theorem:minimizer_AT}. The proof relies on the
usual approach via a time-discretized incremental minimization scheme and
is essentially contained in \cite{Giacomini2005}, up to minor
modifications due to the vectorial setting. Our main result,
Theorem~\ref{theorem:griffithmin}, then addresses the limiting passage
$\eps \to 0$: we show that these evolutions converge to an irreversible
quasi-static crack evolution in the sense of \cite{FriedrichSolombrino2018}.
The limit consists of displacements $u(t)$ and crack sets $\Gamma(t)$,
$t \in [0,1]$, such that the cracks grow monotonically in time, each
configuration $(u(t), \Gamma(t))$ is globally stable with respect to all
admissible competitors with larger crack sets (unilateral minimality),
and the total energy satisfies an energy balance, see
Definition~\ref{main def-lim}. In addition, the phase-field energies
\eqref{E1} converge to  (a variant incorporating the precrack of\EEE)  the Griffith energy \eqref{E2} at every time along
the evolution.

The main mathematical challenge of this work lies in showing that the
static equilibrium property survives the limit $\eps \to 0$ at every
time. To this end, we need to adapt the jump-transfer argument of
\cite{FrancfortLarsen2003}: given a competitor for the limiting
configuration, its additional crack has to be carried over to the
minimizing sequence in such a way that the energy is controlled. In
\cite{Giacomini2005}, this construction is transferred to the phase-field
setting by an elegant use of the interplay between the displacement and
the phase-field variable. More precisely, the core of the construction
consists in defining competitors $w_\eps$ for the phase-field variable
together with cut-off functions $\varphi_\eps$, which are then used to
define the competitors for the displacement. In order to control the
energy of these competitors, it is essential that the support of
$\nabla \varphi_\eps$ is contained in $\lbrace w_\eps = 0 \rbrace$. A key
idea in \cite{Giacomini2005} is to use the displacement variable itself
to define $w_\eps$, see \cite[Lemma~6.3]{Giacomini2005}. This argument
relies on the fact that, in the antiplane setting, the elastic energy
controls the full gradient of the displacement with the same
integrability as the Modica--Mortola term. It breaks down as soon as the
integrability of the two contributions differs or, as in our case, the
elastic energy only controls the symmetrized gradient. In this sense, the
technique is finely tailored to the scalar Ambrosio--Tortorelli
functional, and it seems that it cannot be transferred to phase-field
models in linearized elasticity.

  Instead, we use the construction in the original proof \EEE in
\cite{FrancfortLarsen2003} and its adaptation to linearized elasticity in
\cite{FriedrichSolombrino2018}   in a novel way. \EEE There, the $BV$ coarea formula is used to
 fill holes in \EEE the jump set by adding a set of small length such that,
roughly speaking, the resulting set locally divides the domain into two
parts. We refer to this construction as a \emph{separating extension} of
the crack set. In the phase-field setting, the main new difficulty is
that this separating set has to be converted into an admissible
phase-field variable.  This can be done by explicit competitors in the
vicinity of segments (see Lemma~\ref{lemma:manual_fixing}) or points (see
Lemma~\ref{lem:square_fixing}).   However, a naive application of such competitors may fail, as we illustrate with the following instructive example: suppose
that there are $k$ disjoint line segments of length $\sim 1/k$ on which we
want to set $w_\eps = 0$. A capacity argument shows that the necessary
Modica--Mortola energy is at least of order $\eps (\ln k)^{-1}$ for each
segment. This leads to a total energy contribution at least of order
$\eps k (\ln k)^{-1}$. As the number $k$ cannot be controlled by the
arguments in \cite{FriedrichSolombrino2018}, this energy contribution is
in general not negligible. \EEE

The key observation of our proof is that, for a covering of the
separating extension by squares of sidelength much smaller than $\eps$,
most squares are \emph{good} in the sense that the estimate for the
explicit competitor in Lemma~\ref{lem:square_fixing} can be improved, see
\eqref{eq:nabla_estimate}, whereas the contribution of the remaining
\emph{bad} squares can be shown to be negligible. Here, a square is
called good if, on many of its slices, the phase-field variable $v_\eps$
already takes small values. A key tool in this procedure are Lemmas \ref{lem:competitor}--\ref{lem:good_slice_almost_everywhere}, which provide an estimate for the amount of slices where $v_\eps$ attains small values. This procedure is   tuned to the setting in dimension $2$ and, as it seems,   cannot be directly transferred  to \EEE higher dimensions.   

Let us briefly explain the improved energy estimate
\eqref{eq:nabla_estimate}. Since the new competitors $w_\eps$ are defined
as the minimum of the explicit competitors and $v_\eps$, additional
energy is only required where the explicit competitor lies below
$v_\eps$. For a suitable choice of thresholds, in this case $v_\eps$ necessarily 
attains large values somewhere in the square. As $v_\eps$ is at the same
time small on many slices, the fundamental theorem of calculus shows that
the Modica--Mortola part of the energy \eqref{E1} of $v_\eps$ is large in
this square. This allows us to show that the additional Modica--Mortola
energy of $w_\eps$ compared to that of $v_\eps$ is negligible. 

 We also provide a variant of our main result in the space
$SBD \cap L^\infty$, see Theorem~\ref{sbdcase}. This simpler, yet relevant,
case already contains the main novelty of our work, as the arguments in
Sections~\ref{sec:stability_result}--\ref{sec:proof_new_construction} do not
rely on the function space $GSBD$ at all. Nevertheless, some further
challenges arise in the $GSBD$-setting compared to the $SBD$-case and to
\cite{Giacomini2005}, which we now briefly describe. \EEE 

First, a suitable compactness argument for the Ambrosio--Tortorelli
approximation as $\eps \to 0$ is needed. While
\cite[Lemmas~5.3--5.5]{Giacomini2005} can directly apply
$SBV$-compactness to functions of the form
$u_\eps(t)\mathds{1}_{\{v_\eps(t) > b^j_\eps(t)\}}$ with
$b^j_\eps(t) \in [2^{-(j+1)}, 2^{-j}]$, such a straightforward approach is not
available in the functional setting of $GSBD$. Since the assumptions of  standard compactness results (see, e.g., \cite[Theorem~11.3]{dMaso2013}) \EEE are not satisfied in our situation,
we instead rely on  more sophisticated  \EEE  results
\cite[Theorem~3.1]{FriedrichSteinkeStinson2025} and 
\cite[Theorem~1.1]{ChambolleCrismale2021},  along with a \EEE notion of
convergence which takes care of the phenomenon that pieces can break off to infinity. 

Applied to the truncations above, \cite[Theorem~1.1]{ChambolleCrismale2021}
only yields convergence outside of an exceptional set, which in addition
gives rise to an additional jump set, see
\cite[(1.4) and (1.5a)--(1.5c)]{ChambolleCrismale2021}. As a consequence,
the $\Gamma$-liminf inequalities for the Ambrosio--Tortorelli functional
in $GSBD$, see \cite[(4.7)]{Iurlano2014} and
\cite[(5.2b)]{ChambolleCrismale2019}, are not applicable, since
convergence does not hold on the entire domain. Instead, we derive a
suitable variant of the liminf inequality for the surface part in
Theorem \ref{theorem:liminf_modifications_2D},
which relates the additional jump set arising from
\cite[(1.5c)]{ChambolleCrismale2021} to the surface part of the
Ambrosio--Tortorelli energy, see \eqref{eq:liminf_surface_2D}.

The paper is organized as follows. After some preliminaries on $(G)SBD$-functions and the  Ambrosio--Tortorelli \EEE functional in Section \ref{sec:notation}, we present the model and our main results in Section \ref{sec:main results}.  Section~\ref{sec:proof_evolution_AT}
is devoted to the existence of a quasi-static phase-field evolution for
fixed $\eps$. In Section~\ref{sec:proof_convergence_to_Griffith}, we perform the limit
$\eps \to 0$, where the proof of the stability of unilateral minimizers is
deferred to Sections~\ref{sec:stability_result}--\ref{sec:proof_new_construction}.

\section{Preliminaries}
\label{sec:notation}
 In this section, we introduce some notation and  collect \EEE basic properties of $(G)SBD$ functions and the  Ambrosio--Tortorelli \EEE functional in linearized elasticity. \EEE  We begin with some 
basic notation. 
\begin{itemize}
    \item Let $\Omega\subset\Omega'\subset\R^2$ 
        be bounded  domains with   Lipschitz boundary  such that  also \EEE 
        $ \Omega'\setminus\Omega$ has Lipschitz boundary. 
    \item We set $\R^{2\times 2}_\mathrm{sym}$ and 
    $ \R^{2\times 2}_\mathrm{skew}$ to 
        be the set of symmetric and skew-symmetric 
        matrices, respectively.   We denote \EEE the scalar product for matrices by $\colon$, i.e., for matrices $A,B  \in \R^{2 \times 2}$, we set $A\colon B = \sum_i\sum_j A_{ij}B_{ij}\EEE$.   
    \item We call an affine map
     $a(x)\EEE:=Ax+b$ with 
    $ A\in\R^{2\times 2}_\mathrm{skew}$ and $b\in\R^2$
    a \textit{rigid motion}. 
    \item The characteristic function 
    of a set $ A\subset\Omega'$ is 
    denoted by $\mathds{1}_{A}$.   The symmetric difference of two sets $A,B \subset \R^2 $ is denoted by $A \triangle B$. \EEE
    \item We denote the $d$-dimensional Lebesgue measure 
    and the $(d-1)$-dimensional Hausdorff measure 
    by $\L^d$ and $\H^{d-1}$ for $d\in\{1, 2\}$, 
    respectively.    By $\tilde{\subset}$ we denote inclusions up to $\H^1$-negligible sets. \EEE 
    \item We write $\partial^*$ for the 
    essential boundary of a set, see \cite[Definition 3.60]{AmbrosioFuscoPallara2000}.
    \item A partition $(P_j)_{j\in\N}$ of 
    $\Omega' $ is  called \EEE a \textit{Caccioppoli partition} of 
    $\Omega'$ if $\sum_{j}\H^1(\partial^* P_j)<\infty$.
\end{itemize}

\subsection{Some properties of $(G)SBD$}
The space $BD(\Omega')$ of functions with bounded 
deformation is the set $u \in L^1(\Omega';\R^2)$ such 
that the symmetrized distributional gradient 
$Eu := \frac{1}{2} (Du^T + Du)$ is a finite 
$\R^{2 \times 2}_{\rm sym}$-valued 
measure  in $\Omega'$.  
Likewise, we say $u$ is  a 
\emph{special  function of bounded deformation} 
if $Eu$ has vanishing Cantor part $E^c u$. 
Then, $Eu$ can be decomposed as 
\begin{align*}
 Eu  = e(u) \mathcal{L}^2 + [u] \odot \nu_u \mathcal{H}^{1}|_{J_u},
 \end{align*}
where $e(u)$ is the absolutely continuous part of 
$Eu$ with respect to the Lebesgue measure 
 $\mathcal{L}^2$, \EEE $J_u$ the jump set,  $\nu_u$ is a 
normal of $J_u$, and   $[u] := u^+ - u^-$,   
with $u^{\pm}$ being the one-sided limits of 
$u$ at $J_u$.  If in addition 
$e(u) \in L^2(\Omega';\R^{2 \times 2}_{\rm sym})$ 
and $\mathcal{H}^{1}(J_u) < +\infty$, we write 
  $u \in SBD^2(\Omega')$. \EEE 
For basic properties of this function space 
we refer to  
\cite{AmbrosioCosciadMaso1997,
BelletiniCosciadalMaso1998}. \EEE
We state a compactness result  for  $SBD^2(\Omega')$
 proved in \cite{AmbrosioCosciadMaso1997}.
\EEE
\begin{theorem}[Compactness]
    \label{th:compactness_GSBD_dal_Maso}
    Let $(y_k)_{k}$ be a sequence in $SBD^2(\Omega')  \cap L^\infty(\Omega';  \R^2 \EEE ) \EEE $. 
    Suppose  that \EEE there exists a constant $M>0$  such that 
    \begin{align*}
                \int_{\Omega'} |e(y_k)|^2\,\dx + 
        \H^1(J_{y_k}) +  \Vert y_k \Vert_{L^\infty(\Omega')}\leq M
    \end{align*}
    independently of $k$. Then, there exists a
    (not relabeled) subsequence $(y_k)_{k}$ 
    and a function 
    $y\in SBD^2(\Omega') \cap L^\infty(\Omega';\R^2)$ 
    such that 
    \begin{equation*}
    \begin{aligned}
        &y_k\to y \quad \text{in } L^1(\Omega';\R^2), \\
        &e(y_k) \weakly e(y) \quad\text{weakly in }
        L^2(\Omega';\R^{2\times 2}_\mathrm{sym}), \\
        &\H^1(J_y) \leq \liminf_{k\to\infty} 
        \H^1(J_{y_k}).
    \end{aligned}
\end{equation*}
\end{theorem}

 Without  a priori  $L^\infty$-bounds, 
the Griffith  energy \eqref{E2} \EEE is not well-posed in 
$SBD^2( \Omega' \EEE )$ and one has to formulate the problem 
in the larger space of   
\emph{generalized functions of bounded deformation} 
$GSBD^2( \Omega' \EEE )$. We do not include its definition here, 
but expect some familiarity of the reader with this space
 in order to follow the technical aspects in this paper 
 related to the lack of an $L^\infty$-control.
  The reader only interested in the $SBD$-version of 
  our main result (see Theorem \ref{sbdcase}) can 
  readily replace $GSBD$ by $SBD$ in the entire paper.
   In particular, lemmas and auxiliary statements 
   only relevant for the $GSBD$-case are clearly 
   indicated  as  such.

Compactness in $GSBD$ can be obtained under lower 
order control on the function, as  shown  in 
\cite{dMaso2013}. Due to the lack of such control on 
the displacements, however, this result is not expedient in our setting. In fact, it is possible that certain parts of the domain `travel off to infinity'. We present two compactness results addressing this issue, one based on identifying a set where the sequence tends to infinity and one which is based on suitable modifications. We 
\EEE   begin with a slight adaptation of  
\cite[Theorem 1.1]{ChambolleCrismale2021}.  
\begin{theorem}[Compactness]
    \label{th:Vito_Chambolle}
    Let $  (u_n)_{n}$ be a sequence in 
    $GSBD^2(\Omega')$
    such that 
    \begin{align*}
        \int_{\Omega'} |e(u_n)|^2\dx + 
        \H^1(J_{u_n}) \le \EEE M 
    \end{align*}
    for some   $M>0$ independent of $n$. Then, there 
    exists a subsequence, still denoted by $(u_n)_n$, 
    such that 
    \begin{align}\label{Binfty}
        B_u^\infty:= \{x\in\Omega' \colon \, |u_n( x\EEE)|\to+\infty\}
    \end{align}
    has finite perimeter, and
    there exists 
    $u\in GSBD^2(\Omega')$ 
    with $u=0$ on $B_u^\infty$   satisfying \EEE
    \begin{equation}
        \begin{aligned}
        \label{eq:convergence_vito}
        u_n\to \, & u \quad 
        \emph{ in measure  on }
        \Omega'\setminus B^\infty_u, \\
        e(u_n)\rightharpoonup \,& e(u) \quad  
        \emph{ weakly \EEE in }  L^2 \EEE (\Omega'\setminus B^\infty_u
        \R^{2\times 2}_\mathrm{sym}), \\
        \H^1\big(J_u\cup (\partial^*B^\infty_u  \cap \Omega') \EEE \big)
        \leq \,&
        \liminf_{n\to\infty}
        \H^1(J_{u_n}).
        \end{aligned}
    \end{equation}
\end{theorem}
 Note that by replacing $u = 0$ by  $u =t$ in $B_u^\infty$ for a suitable $t \in \R^2$, one can assume that $J_u \, \tilde{\supset}\, \partial^*B^\infty_u  \cap \Omega'$.   In the sequel, \EEE we say that 
$u_n\to (u,  B_u^\infty \EEE )$  
converges in $GSBD^2_\infty(\Omega')$, whenever  $B_u^\infty$ is given by \eqref{Binfty}, \EEE $u$ satisfies 
$ u= t$ in $B_u^\infty$   such that $J_u  \, \tilde{\supset} \, \partial^*B^\infty_u  \cap \Omega'$, \EEE  and  
\begin{equation}
    \begin{aligned}
        \label{eq:gsbd_set_convergence}
            u_n\to \, & u \quad 
            \emph{in measure in }\EEE\Omega'\setminus  B_u^\infty, \EEE \\
            e(u_n)\rightharpoonup \,& e(u) \quad  
            \emph{ weakly \EEE in } L^2 \EEE (\Omega'\setminus  B_u^\infty; \EEE  
            \R^{2\times 2}_\mathrm{sym}), \\
            \H^1(J_u)
            \leq \,&
            \liminf_{n\to\infty}
            \H^1(J_{u_n}).
    \end{aligned}
\end{equation}
We continue with a compactness theorem  based on modifications, \EEE first shown in 
\cite[Theorem 6.1]{FriedrichSolombrino2018} and  later
refined in \cite[Theorem 3.1]{FriedrichSteinkeStinson2025}. 
\begin{theorem}[Compactness  via modification\EEE]
    \label{th:compactness_GSBD}
 Let $ g, g_n\in H^1(\Omega'; \R^2)$ such that $g_n \to g$ in $H^1(\Omega';\R^2)$. \EEE
    Let $(u_n)_{n\in\N}\subset GSBD^2(\Omega')$ 
    be a sequence with 
    \begin{align*}
 \sup_{n \in \N}  \EEE  \int_{\Omega'} |e(u_n)|^2\,\dx 
        +\H^1(J_{u_n}) < \infty,
    \end{align*}
  and $u_n=g_n$ on $\Omega' \setminus \overline{\Omega}$. \EEE  Then, there exists  a subsequence (not relabeled), \EEE 
    a sequence of sets $\mathcal{S}^n:= (S^n_k)_{k\in\N_0}$  in $\Omega$ \EEE
    such that 
    $ \mathcal{S}^n\cup (\Omega'\setminus 
  \bigcup_{k\in\N_0}\EEE S^n_k)$ is a Caccioppoli partition 
    of $\Omega'$,  a sequence of  rigid \EEE 
    motions $(a^n_k)_{k\in\N}$,  and $y \in GSBD^2( \Omega' \EEE )$  with $y = g$ on $\Omega' \setminus \overline{\Omega}$ \EEE such that 
    \begin{enumerate}[label=(\roman*)]
        \item $u_n-\mathds{1}_{S^n_0}(u_n- g_n\EEE)
        -\sum_{k=1}^\infty a^n_k \mathds{1}_{S^n_k}
        \to y$  in measure \EEE in $\Omega'$, 
        \item $e (u_n) \weakly e (y)$ weakly in 
        $L^2(\Omega';\EEE \R^{2\times 2}_\mathrm{sym})$, 
        \item $ \H^1(J_y\cap U)
        \leq \liminf_{n\to\infty} \H^1(J_{u_n}\cap U)$
        for all  open \EEE 
        subsets $U\subset \Omega'$,\EEE
        \item $ \H^1(\bigcup_{k=0}^\infty 
        \partial^* S^n_k\setminus J_{u_n})\to 0$, and
        \item $\L^2(S^n_0)\to 0$. 
    \end{enumerate} 
\end{theorem}
\begin{remark}\label{remark-compactness}
By a compactness result for Caccioppoli partitions   (see \cite[Theorem~4.19]{AmbrosioFuscoPallara2000}) \EEE we may find $(S_k)_{k \ge 1}$  with  $\mathcal{L}^2(S_k \triangle S_k^n) \to 0$ as $n \to \infty$. Comparing (i) with Theorem \ref{th:Vito_Chambolle}   and recalling  that  the functions $a_k^n$ are rigid motions, \EEE we thus get $S_k \subset \Omega' \setminus B_u^\infty$ or $S_k \subset B_u^\infty$ for all $k \in \N$. We set $\mathcal{K} \subset \N$ to be the subset of components satisfying $S_k \subset \Omega' \setminus B_u^\infty$. Again using  Theorem \ref{th:Vito_Chambolle}  we thus find that $a^n_k = 0$ for all $k \in \mathcal{K}$ is an admissible choice in the construction of Theorem \ref{th:compactness_GSBD}. Then, arguing as before \eqref{eq:gsbd_set_convergence}, potentially replacing $a^n_k$ by $a^n_k + t_k$  for some $t_k\in \R^2$ independent of $n$ for all $k \in \N \setminus \mathcal{K}$, we can guarantee that the limit $y$  satisfies $J_y \, \tilde{\supset} \,  J_u$, \EEE where $u$ denotes the limit obtained from Theorem~\ref{th:Vito_Chambolle}. 
\end{remark}
\EEE

 We  \EEE introduce slicing  notation for functions in  $GSBD$. 
Fix $\xi\in \mathbb{S}^{1}:= \{\xi\in\R^2\colon \, 
|\xi|=1\}$. We set 
\begin{align*}
    \Pi^\xi:= \{y\in\R^2\colon \, y\cdot \xi=0\}, \quad
    \Omega^\xi_y:= \{t\in\R\colon \, y+t\xi\in\Omega\} 
    \text{ for }y\in\Pi^\xi,  \quad \Omega^\xi:= 
    \{y\in\Pi^\xi\colon \, \Omega^\xi_y\neq\emptyset\}.
\end{align*}
For $u\colon\EEE\Omega\to\R^2$ 
we define 
\begin{align*}
    u^\xi_y(t)\EEE:= u(y+t\xi)\cdot\xi.
\end{align*}
Concerning the jump set of those functions, we  set 
\begin{align*}
    J^\xi_u:= \{x\in J_u \colon \, [u]\cdot\xi\EEE\neq 0\}.
\end{align*}
 For \EEE $\H^1$-a.e.\ $y\in \Omega^\xi$ 
we have 
\begin{align*}
    &  (J^\xi_u)^\xi_y=J_{u^\xi_y}\EEE, \\
    &u^\pm(y+t\xi)\cdot\xi=(u^\xi_y)^\pm(t)\quad
    \text{for every }t\in (J_u)^\xi_y, 
    \nonumber
\end{align*}
where the normals to $J_u$ and 
$J_{u^\xi_y}$ are oriented such that 
$\xi\cdot \nu_u\geq 0$ and $\nu_{u^\xi_y}=1$.  We close the subsection with a variant \EEE of \cite[Lemma 2.7]{ChambolleCrismale2021} which will be necessary in the proof of Theorem \ref{theorem:liminf_modifications_2D}. 
\begin{lemma}[Blow-up of norm along slices]
    \label{lem:slicing_blowup}
    Let $(u_n)_{n}$ and $B^\infty_u$ be as in Theorem 
    \ref{th:Vito_Chambolle}. Then there exists a subsequence 
    $n_k\to \infty$ such that for  $\H^1$-a.e. $\xi\in \S^1$ we have for  $\L^2$-a.e.\ $x\in B^\infty_u$ that \EEE
    \begin{align*}
        |u_{n_k}(x)\cdot \xi|\to \infty. 
    \end{align*}
\end{lemma}

\begin{proof}
First, it is elementary to check that for each $\zeta \in \mathbb{S}^1$ it holds \EEE     
    \begin{align}
        \label{eq:H1_estimate}
        \H^1\big(\{\xi\in \S^1\colon \, | \zeta \EEE \cdot \xi|\leq \delta\}\big)\leq C\delta
    \end{align}
    with $C$ independent of $\delta$ and $\zeta$.  For $n\in\N$ and $M>0$  we set 
    \begin{align*}
        P^M_n:= \big\{(x, \xi)\in B^\infty_u\times \S^1\colon |u_n(x)\cdot \xi|\leq M\big\}. 
    \end{align*}
By dominated convergence \EEE we get 
    \begin{equation*}
        \begin{aligned}
                      (\L^2\otimes \H^1)(   P^M_n \EEE )  &            \leq  \int_{B^\infty_u}  \mathcal{H}^1 \EEE \left\{\xi\in \S^1:|\zeta_{u_n(x)}\cdot \xi|\leq \frac{M}{|u_n(x)|}\right\} \,\dx \\
             & \leq \int_{B^\infty_u} \min\left\{\H^1(\S^1), \frac{C M}{|u_n(x)|}\right\}\,\dx \to 0 \quad \text{ for }n\to\infty, 
        \end{aligned}
    \end{equation*}
    where  $\zeta_{u_n(x)}\in \S^1$ \EEE is such that $u_n(x)= |u_n(x)|\zeta_{u_n(x)}$. (If $u_n(x)=0$, we choose $\zeta_{u_n(x)}\in\mathbb{S}^1$ arbitrarily and use the
convention $M/0=+\infty$.) Here, \EEE we used \eqref{eq:H1_estimate} in the second  step with $\delta = \frac{M}{|u_n(x)|}$. Then, \EEE we can choose a subsequence $(n_k)_k$ \EEE such that 
    \begin{align*}
        (\L^2\otimes \H^1)(P^k_{n_k})\leq 2^{-k} \quad \text{for every }k. 
    \end{align*}
    Applying the Borel--Cantelli lemma for the sequence 
    $(P^k_{n_k})_{k}$ and the measure $\L^2\otimes \H^1$, we get that the set 
    \begin{align*}
        P:=\limsup_{k\to\infty}P^k_{n_k} =\bigcap_{j\geq 1}\bigcup_{k\geq j}P^k_{n_k}  
    \end{align*}
    is an $ \L^2\otimes \H^1$-null set. For $(x, \xi)\notin P$ there exists $k_0 \in \N$ with 
    \begin{align*}
        |u_{n_k}(x)\cdot\xi|>k \quad \text{for all }k\geq k_0.
    \end{align*}
Thus, \EEE $ |u_{n_k}(x)\cdot\xi|\to \infty$ for every 
    $(x, \xi)\in (B^\infty_u \times \S^1)\setminus P \EEE$. Finally, an application of Fubini's theorem concludes the proof. \EEE  
\end{proof} 
\subsection{Ambrosio--Tortorelli \EEE  and Griffith model \EEE in  linearized elasticity}\label{sec:phasefield}
Let 
$\Omega\subset \R^2$ be a bounded  domain  with   Lipschitz boundary  
and fix $\varepsilon>0$.  
Consider the energy 
\begin{align}
    \label{eq:AT_energy}
    \mathcal{F}_\varepsilon(u, v):= \int_{ \Omega}\left(
        \eta_\varepsilon + v^2
    \right)Q(e (u))\,\dx + 
    \frac{\kappa\varepsilon}{2}\int_{ \Omega} 
    |\nabla v|^2\,\dx 
    + 
    \frac{\kappa}{2\varepsilon}\int_{ \Omega}
    (1-v)^2\,\dx ,
\end{align}
where $u\in H^1(  \Omega; \EEE  \R^2\EEE)$ denotes 
the elastic displacement 
and $ v\in H^1(  \Omega; [0,1] \EEE )$ denotes the phase-field variable.  
The first part of the energy represents  the elastic \EEE  energy, with $Q\colon  \R^{2 \times 2} \to [0,\infty) \EEE $ being 
a positive definite quadratic form, i.e.\  
$Q(F)=\C F\colon F\EEE $ for all $F\in \R^{2\times 2} \EEE $ and some 
$\C\in\R^{2 \times 2  \times 2 \times 2\EEE}$ with $Q(F)>0$ for all  $F\in \R^{2 \times 2}_{\rm sym}$ with \EEE  $F\neq 0$.  Moreover, \EEE
$\eta_\varepsilon$ is a regularization parameter  which is required \EEE  
to obtain coercivity  for the energy \eqref{eq:AT_energy} and  \EEE
 shall satisfy 
\begin{align}\label{eta}
\frac{\eta_\varepsilon}{\varepsilon}\to 0 \quad \text{ for 
$\varepsilon\to 0$}.
\end{align}  
The second part represents the fracture energy, where
$\kappa>0$ is the fracture toughness.  In  \EEE
\cite{Iurlano2014,ChambolleCrismale2019} it has been shown
in different topologies 
that $\mathcal{F}_\varepsilon$ $\Gamma$-converges 
to the Griffith energy functional
 given by 
\begin{align}
    \label{eq:Griffith_energy}
    {F}(u):= \int_{ \Omega}Q(e (u))\,\dx +\kappa \H^1(J_u) 
\end{align}
for $u\in GSBD^2(\Omega)$.

This model \EEE can also be equipped with boundary 
conditions 
 which will be imposed by \EEE
considering a larger open set 
$\Omega'  \supset \EEE  \Omega$ such that 
$\Omega'\setminus\overline{\Omega}$ is  a Lipschitz 
set.  Then, $\partial_D\Omega:= \partial\Omega \cap 
 \Omega'$  corresponds to  the Dirichlet boundary.  \EEE
Given $ g\in H^1( \R^2;  \R^2 \EEE )$,   we \EEE
require $u = g$ on 
$\Omega' \setminus \overline{\Omega}$ for admissible 
functions $u \in  H^1 (\Omega';  \R^2 \EEE )$,
and slightly change \eqref{eq:AT_energy} 
into the form 
\begin{align}
    \label{eq:AT_energy_boundary}
    F_\varepsilon(u, v):= \int_{\Omega}\left(
        \eta_\varepsilon + v^2
    \right)Q(e (u))\,\dx + 
    \frac{\kappa\varepsilon}{2}\int_{\Omega'} 
    |\nabla v|^2\,\dx 
    + 
    \frac{\kappa}{2\varepsilon}\int_{\Omega'}
    (1-v)^2\,\dx.
\end{align} 
 We follow here the model in \cite{BourdinFrancfortMarigo2000}, where boundary conditions for $u$ but not for $v$ are imposed. Let us mention that in other approaches a boundary condition $v=1$ on 
$\Omega'\setminus\overline{\Omega}$ is added as well,    see e.g.\ \cite{ChambolleCrismale2019, Giacomini2005}.  In our setting, however, this constraint cannot be implemented due to technical issues related to the jump transfer in Section \ref{sec:stability_result}. Still, let us mention that, from an intuitive point of view, values of $v$ other than  $1$ on $\Omega' \setminus \overline{\Omega}$  are energetically not convenient.  \EEE  

The corresponding $\Gamma$-limit  of the sequence in \eqref{eq:AT_energy_boundary} \EEE is again of the form 
\eqref{eq:Griffith_energy}, but only finite if
 $u \in GSBD^2(\Omega')$ satisfies $u = g$
  on \EEE 
 $\Omega' \setminus \overline{\Omega}$.   We note that for functions $u \in GSBD^2(\Omega')$ 
 with \EEE $u = g$ on 
 $\Omega' \setminus \overline{\Omega}$, 
 the jump set satisfies $J_u \subset \Omega 
 \cup \partial_D \Omega$, i.e., 
 jump along the Dirichlet boundary is in 
 principle possible and accounted for in the 
 surface part of \eqref{eq:Griffith_energy}.

\subsection{A $\Gamma$-liminf  inequality in $GSBD$}
For our purposes, we need to prove a variant 
 of  the $\Gamma$-liminf-inequality in the passage from $F_\eps$ to $F$. \EEE   In fact, in  \cite{ChambolleCrismale2019, Iurlano2014}, $\Gamma$-convergence has been shown with respect to measure convergence, and some adaptations are in order  to deal with the type of convergence resulting from Theorem \ref{th:Vito_Chambolle}. This section can be omitted by the reader only interested in the $SBD$-case. 
\EEE  We begin with a 
result in one dimension, which will then be generalized 
 to  dimension two. \EEE  For the rest of the section,  consider a sequence  \EEE $\varepsilon_n\to 0$. 
\begin{proposition}[Liminf-inequality for modifications in 1D]
    Let $\I \EEE\subset \R$  be an open interval 
     and   consider \EEE two sequences of functions   
     $(u_n, v_n)_{ n}\EEE  \subset \EEE 
    H^1 (\I)\times  
    H^1(\I)$  with \EEE  
    $0\leq  v_n \EEE \leq 1$. 
     Additionally, 
    let  $u \colon \mathcal{I} \to \R$ \EEE 
    be a piecewise absolutely continuous 
    function with a finite  number \EEE of jumps, 
     $ u =  {\rm const} \EEE $ 
    in $ B^\infty_u$, where $ B^\infty_u:= 
    \{x\in \I\colon |u_n(x)|\to\infty\}$,  and $ A_n\subset  \I \EEE $ be such that 
     $\mathds{1}_{A_n}  \to  \mathds{1}_{\I }$ in measure. 
     Then, if 
    $u_n \to u$   in measure \EEE in 
    $\I\setminus B^\infty_u$ and $u_n' \mathds{1}_{A_n}\EEE\weakly u'$ 
    weakly in $L^2(\I\setminus B^\infty_u)$, 
    it holds that \EEE 
    \begin{align}
        \label{eq:Gamma_convergence_bulk_1D_GSBD}
        \int_{\I}|u'|^2\,\dx \leq 
        \liminf_{n\to\infty} 
        \int_{\I} (\eta_{\varepsilon_n}+v_n^2)
        | u_n'\EEE|^2\,\dx 
    \end{align}
    as well as 
    \begin{align}
        \label{eq:Gamma_convergence_surface_1D_GSBD}
        \H^0(J_u)\leq 
     \liminf_{n\to\infty}    \left(
        \frac{\varepsilon_n}{2} 
        \int_{\I} |v_n'|^2\,\dx + 
        \frac{1}{2\varepsilon_n}\int_\I (1-v_n)^2\,\dx 
        \right).
    \end{align}
\end{proposition}
\begin{proof}
    It is not  restrictive \EEE to assume  
    \begin{align}
        \label{eq:ass_proof_liminf}
        \liminf_{n\EEE\to\infty}  \Big(  \int_{\I} \EEE
        (\eta_{\varepsilon_n}+v_n^2)|  u'_n \EEE |^2\,\dx 
        + 
            \frac{\varepsilon_n}{2} 
            \int_{\I} |v_n'|^2\,\dx + 
            \frac{1}{2\varepsilon_n}\int_\I (1-v_n)^2\,\dx 
             \Big) =:C  < + \infty, \EEE
    \end{align}
    $u= 0$ on $B^\infty_u$. In this case, we have $v_n\to 1$ a.e.  After passing to a subsequence (not relabeled), we may assume that \eqref{eq:ass_proof_liminf} is a limit.
    A standard lower semicontinuity argument 
    on $\mathcal{I} \setminus B_u^\infty$ 
    along with the fact that $u = 0$ 
    in $B_u^\infty$  and $ |u'_n \mathds{1}_{A_n}|\leq |u'_n|$ \EEE
    \EEE proves 
    \eqref{eq:Gamma_convergence_bulk_1D_GSBD}.
    Concerning \eqref{eq:Gamma_convergence_surface_1D_GSBD},
    we fix a subinterval $I\subset \I$ containing 
    exactly one jump of $u$. If $I\cap B^\infty_u= 
    \emptyset$, we get
    \begin{align*}
        \H^0(J_u\cap I)\leq 
       \liminf_{n\to\infty}   \left( \EEE
        \frac{\varepsilon_n}{2} 
        \int_{I} |v_n'|^2\,\dx + 
        \frac{1}{2\varepsilon_n}\int_I (1-v_n)^2\,\dx 
        \right)
    \end{align*}
     following the classical arguments for the   Ambrosio--Tortorelli \EEE functional  \EEE   
    \cite{AmbrosioTortorelli1990}. Moving to the  
    case $ I\cap B^\infty_u\neq
    \emptyset$, we want to show that 
    $m = 0 $, where 
     $m:= \liminf_{n \to \infty}\inf_{s\in I}
    (\eta_{\varepsilon_n}+ 
    v_n^2(s))$.
    For that, let us assume   by contradiction \EEE that $m  > \EEE  0$. 
    We first note that $I  \not\subset \EEE 
     B^\infty_u $ as otherwise 
    $u=0$ in $I$. We set $a$ to be a point with   
    $a\in I\cap B^\infty_u$. As $u_n\to u$ in measure  on  $\I\setminus B^\infty_u$, \EEE we can also find a point $b
     \in I \setminus \EEE B^\infty_u$ with $ u_n(b)
    \to u(b)$.  Without restriction we assume that $b>a$  and $  u_n(a) \to + \infty$.  \EEE Now, let us choose 
    $ n$ such that
    \begin{align*}
        \inf_{s\in I} \big(\eta_{\varepsilon_n}+ 
    v_n^2(s)\big) \geq \frac{3m}{4},
    \quad 
  u_n(a) \geq  u(b) + 1 + 
    \sqrt{\frac{2C  (b-a) \EEE}{ \EEE m}}, 
    \quad 
    u_n(b)\leq u(b) + 1.
    \end{align*} 
    Then, we would get  by Jensen's inequality and the fundamental theorem of calculus \EEE 
    \begin{align*}
        \int_I |u_n'|^2\,\ds 
        \geq  
       \int_a^b |u_n'|^2\,\ds 
        \geq 
        (b-a)^{-1} \EEE \left(u(b)+1 + 
        \sqrt{\frac{2C  (b-a) \EEE }{  \EEE m}} 
        -(u(b)+1)\right)^2 
        = \frac{2C}{m}.
    \end{align*}
    But   due to \eqref{eq:ass_proof_liminf} we get
    \begin{align*}
        \frac{4C}{3m}\geq
        \frac{4}{3m}\int_I (\eta\en + v_n(s)^2) 
        |u_n'|^2\,\ds 
        \geq 
        \frac{4}{3m}\int_I \frac{3}{4}m 
        |u_n'|^2\,\ds 
        = 
        \int_I 
        |u_n'|^2\,\ds. 
    \end{align*}
This is a contradiction. Therefore, we have 
    $m=0$,  and thus the classical argument can be repeated, e.g. we can apply 
    \cite[Remark 3.12]{Braides1998} twice \EEE to obtain 
    \begin{align*}
        \liminf_{n\to \infty} \Big( \frac{\varepsilon_n}{2} 
            \int_{I} |v_n'|^2\,\dx + 
            \frac{1}{2\varepsilon_n}\int_I (1-v_n)^2\,\dx  \Big)
             \ge \EEE 1  = \H^0(J_u \cap I). \EEE
    \end{align*}
    Summing over all disjoint intervals containing 
    jumps concludes the proof. 
\end{proof}

\begin{theorem}[Liminf-inequality for modifications in 
    2D]
    \label{theorem:liminf_modifications_2D}
    Let  \EEE 
    $(u_n, v_n)_{n}\EEE \subset H^1(\Omega';  \R^2 \EEE )\times H^1(\Omega')$ 
    with $0\leq v_n\leq 1$.  
    Suppose  that  there exists a sequence of sets $ (A_n)_{n}$ of finite perimeter such that  $\mathds{1}_{A_n}  \to  \mathds{1}_{\Omega' }$  in measure \EEE and that 
    \EEE there exists a function
    $u\in GSBD^2(\Omega')$ such that    
    $u_n\mathds{1}_{A_n}\EEE\to (u, B_u^\infty)$ in    
    $GSBD^2_\infty(\Omega')$  with 
    $u= \mathrm{const}$ in $B^\infty_u$ 
    (cf.~\eqref{eq:gsbd_set_convergence}). \EEE
    Additionally,  suppose that \EEE
    \begin{align*}
         F_{\eps_n} \EEE (u_n, v_n)\leq C
    \end{align*}   
    with $C>0$  independently \EEE of $n$.
    Then, we have 
    \begin{align}
        \label{eq:liminf_bulk_2D}
        \int_{\Omega}
        Q(e (u))\,\dx \leq \liminf_{n\to\infty}
        \int_{\Omega}
        (\eta_{\varepsilon_n}+v^2_n)\,Q(e (u_n))\,\dx 
    \end{align}
    as well as,  for all open sets $U \subset \Omega'$, \EEE 
    \begin{align}
        \label{eq:liminf_surface_2D}
        \H^1(J_u \cap U)\leq 
        \liminf_{n\to\infty}  \Big(
        \frac{\varepsilon_n}{2} 
        \int_{U} |\nabla v_n|^2\,\dx + 
        \frac{1}{2\varepsilon_n}
        \int_{U}
        (1-v_n)^2\,\dx\Big).
    \end{align}
\end{theorem}
\begin{proof}
We first observe that the set $B_u^\infty$ defined in \eqref{Binfty} is the same for the sequences $(u_n)_n$ and $(u_n\mathds{1}_{A_n})_n$ since $\mathds{1}_{A_n} \to \mathds{1}_{\Omega'}$. \EEE    Inequality  \EEE \eqref{eq:liminf_bulk_2D} 
   follows  since by assumption  
     $ \mathds{1}_{A_n} \EEE  e (u_n)\weakly e (u)$ in 
    $L^2(\Omega'
    \setminus B^\infty_u;  \R^{2 \times 2}_{\rm sym} \EEE )$, 
    $e(u)= 0$ in $ B^\infty_u$,  and  the fact that \EEE  by the energy bound we get 
    $v_n\to 1$ a.e. 
    Concerning \eqref{eq:liminf_surface_2D}, we 
     perform \EEE a 
    slicing argument as   in
    \cite{AmbrosioTortorelli1990, ChambolleCrismale2019, dMasoIurlano2013, 
    Iurlano2014}.  
    Let us choose a (not relabeled) subsequence such that the liminf on the right-hand side of \eqref{eq:liminf_surface_2D} is a limit and such that for $\H^1$-a.e. $\xi\in \S^1$ we get that   $|u_n(x)\cdot \xi|\to \infty$ for $\mathcal{L}^2$-a.e.\ $x\in B^\infty_u$  (see Lemma \ref{lem:slicing_blowup}).    Fix such a  $\xi\in \S^1 $  additionally satisfying \EEE  
    $\H^1(J_u\setminus J^\xi_u)=0$,  which holds true for 
    a.e.\ direction. \EEE    For a.e.\ $y\in \Pi^\xi$, 
    \EEE we have 
    \begin{align*}
        \liminf_{n\to\infty} \int_{\Omega\xiy}
      (\eta\en+   ((v_n)^\xi_y)^2 ) \EEE
        |(e (u_n))^\xi_y|^2\,\dt + 
        \frac{\varepsilon_n}{2}\int_{(\Omega')^\xi_y}
        |\nabla (v_n)\xiy|^2\,\dt 
        + 
        \frac{1}{2\varepsilon_n}\int_{(\Omega')\xiy} 
        (1-(v_n)\xiy)^2\,\dt <\infty   
    \end{align*}
    due to  Fubini's theorem, 
    Fatou's lemma, \EEE and the bound on $Q$. In this case, 
    we can use the one-dimensional result
     \eqref{eq:Gamma_convergence_surface_1D_GSBD} 
    (note that for this the weak convergence of $\nabla (u_n)\xiy$ is not needed) \EEE to obtain 
    \begin{align*}
        \H^0(J_{u\xiy})\leq 
        \liminf_{n\to\infty} \Big(
        \frac{\varepsilon_n}{2}\int_{(\Omega')\xiy}
        |\nabla (v_n)\xiy|^2\,\dt 
        +
        \frac{1}{2\varepsilon_n} 
        \int_{(\Omega')\xiy} (1-(v_n)\xiy)^2\,\dt\Big).   
    \end{align*}
    Integrating over $ \Pi^\xi$ and 
     using Fatou's lemma, we get 
    \begin{align*}
        \int_{\Pi^\xi}\H^0(J_{u\xiy})\,\di \H^1(y) 
        \leq  
        \liminf_{n\to\infty}  
        \int_{\Pi^\xi}
        \left(\frac{\varepsilon_n}{2}\int_{(\Omega')\xiy}
        |\nabla (v_n)\xiy|^2\,\dt 
        +\frac{1}{2\varepsilon_n} 
        \int_{(\Omega')\xiy} (1-(v_n)\xiy)^2\,\dt\right)\,
        \di\H^1(y).        
    \end{align*}
     Now we use the area formula \EEE 
    to obtain 
    \begin{align*}
 \int_{J_u}\EEE
        |\nu_u\cdot \xi\EEE|\,\di\H^1
        \leq 
        \liminf_{n\to\infty} \Big(
        \frac{\varepsilon_n}{2}\int_{\Omega'}
        |\nabla v_n|^2\,\dx + 
        \frac{1}{2\varepsilon_n}\int_{\Omega'}
        (1-v_n)^2\,\dx\Big). 
    \end{align*}
    From here, it is a standard  localization \EEE procedure to obtain the 
    desired result, see e.g.\  
  \cite[below (58)]{dMasoIurlano2013}. 
\end{proof}

The following corollary  is \EEE proven in the 
same way.

\begin{corollary}
    \label{cor:liminf_multiple_functions_GSBD}
 Let \EEE 
    $u^i_n\in H^1( \Omega'; \EEE  \R^2 \EEE )$ for $i=1, \dots, N$ and  
    $v_n\in H^1( \Omega' \EEE )$ with $0\leq v_n\leq 1$.  Suppose  that  there exist  sequences of sets $ (A^i_n)_{n}$ of finite perimeter such that   $\mathds{1}_{A^i_n}  \to  \mathds{1}_{\Omega' }$ in measure  for $i=1, \dots, N$, \EEE  that \EEE $\sum_{i=1}^N 
     F\en(u^i_n, v_n) \leq C$  independently \EEE 
    of $n$,  and that   $u^i_n \mathds{1}_{A^i_n}\EEE\to (u^i,B^\infty_{u^i})$ in 
    $GSBD^2_\infty(\Omega') $ with 
    $u^i= \mathrm{const}$ in $B^\infty_{u^i}$. \EEE   Then, we have  
    \begin{align}
        \label{eq:liminf_body_multiple_functions}
        \int_{\Omega}Q(e (u^i))\,\dx 
        \leq \liminf_{n\to\infty} 
        \int_{\Omega}
        (\eta_{\varepsilon_n}+v^2_n)\, Q(e ( u^i_n \EEE ))\,\dx \quad   \text{for $i \in \lbrace 1,\ldots,N \rbrace$} \EEE 
    \end{align}
    as well as 
    \begin{align}
        \label{eq:liminf_surface_multiple_functions}
        \H^1\left(\bigcup_{i=1}^N J_{u^i}\right)
        \leq 
        \liminf_{n\to\infty}  \Big(
        \frac{\varepsilon_n}{2}
        \int_{\Omega'}|\nabla v_n|^2\,\dx 
        + 
        \frac{1}{2\varepsilon_n}
        \int_{\Omega'} (1-v_n)^2\,\dx\Big).
    \end{align}
\end{corollary}
\begin{proof}
 Inequality  \EEE 
    \eqref{eq:liminf_body_multiple_functions} 
    follows immediately from
     the same arguments as in \EEE
    \eqref{eq:liminf_bulk_2D}.   Concerning  the proof of \eqref{eq:liminf_surface_multiple_functions},
     let  $\mu >0$. By a standard measure theory argument (see \cite[Lemma A.4]{FriedrichSteinkeStinson2025}) we find open, pairwise disjoint
 sets $U_1, \ldots, U_N \subset \Omega'$ such that
 $$  \H^1\left(\bigcup_{i=1}^N J_{u^i}\right) - \mu \le \sum_{i=1}^N \H^1( J_{u^i} \cap U_i).  $$
 Then, it suffices to apply Theorem \ref{theorem:liminf_modifications_2D} on each $(u_n^i,v_n)$ on the sets $U_i$ for all $i=1,\ldots, N$. \EEE
\end{proof}

\section{Main results}
\label{sec:main results}
 In this section we     present \EEE the  main results of the paper. We start with the existence of evolutions for the phase-field model introduced in Subsection \ref{sec:phasefield}, see   \eqref{eq:AT_energy_boundary}. Given  $g\in W^{1, 1}([0, 1];   W^{1,\infty} \EEE (\R^2;\R^2)
    \EEE)$,  \EEE  we let  $AD_\eps({g}) := \lbrace (u,v) \in H^1(\Omega';\R^2) \times H^1(\Omega';  [0,1] \EEE ) \colon u = g \text{ on } \Omega' \setminus \overline{\Omega}\rbrace.$ \EEE

\begin{proposition}[Quasi-static evolution of the 
  Ambrosio--Tortorelli \EEE approximation]
    \label{theorem:minimizer_AT}
Consider  a \EEE boundary datum  $g\in W^{1, 1}([0, 1];   W^{1,\infty} \EEE (\R^2;\R^2)
    \EEE)$.  
    For all $\varepsilon>0$ there exists an irreversible 
    quasi-static evolution for the
      Ambrosio--Tortorelli \EEE approximation, i.e.,   
     a mapping 
     $      t \mapsto (u_\varepsilon(t), 
     v_\varepsilon(t))  \in  AD_\eps(g(t) )$ \EEE 
     for $t \in [0,1]$   
     \EEE such that \EEE   the following 
     properties hold:  
    \begin{enumerate} 
    \item[\rm (a)] \emph{Initial condition:} 
     We have 
    \begin{align}
        \label{eq:minimality_in_AT_theorem_zero}
        F_\varepsilon(u_\varepsilon(0), v_\varepsilon(0))
        \leq F_\varepsilon(\bar{u}, \bar{v})
    \end{align} 
    for all   
    $ (\bar{u},\bar{v}) \EEE \in 
    H^1(\Omega'; \R^2 \EEE )\times H^1(\Omega';  [0,1] \EEE )$ 
    with   $\bar{u} = g(0)$ on $\Omega' \setminus \overline{\Omega}$. \EEE 
    \item[\rm (b)] \emph{Irreversibility:} 
    We have $v_\varepsilon(s)\geq v_\varepsilon(t)$ 
    \EEE for all $0\leq s\leq t\leq 1$.      
    \item[\rm (c)] \emph{Global stability:} 
    For all $t\in (0, 1]$ and for all 
    $(\bar{u}, \bar{v})  \in AD_\eps(g(t))\EEE $
 with \EEE $\bar{v}\leq v_\varepsilon(t)$ in $\Omega'$ 
      we have
        \begin{equation}
            \begin{aligned}
                \label{eq:global_stability_AT_in_th}
                F_\varepsilon(u_\varepsilon(t),
                 v_\varepsilon(t))
                 \leq 
                F_\varepsilon(\bar{u}, \bar{v}).
            \end{aligned}
        \end{equation}
       \item[\rm (d)] \emph{Energy balance:} 
       The function $t\to F_\varepsilon(u_\varepsilon(t), 
       v_\varepsilon(t))$
        is absolutely continuous and 
        \begin{align}
            \label{eq:energy_balance_AT_in_theorem}
         F_\varepsilon(u_\varepsilon(t), 
         v_\varepsilon(t))=
         F_\varepsilon(u_\varepsilon(0), 
         v_\varepsilon(0))
          + 2 \int_0^t\int_{\Omega}
            \left(\eta_\varepsilon + v_\varepsilon(s)^2
            \right)
            e (u_\varepsilon(s)) 
            \cdot \mathbb{C} \partial_t e( g(s))
            \,\dx\,\ds
        \end{align}
      for all $t\in [0, 1]$, where $\partial_t$ denotes the time derivative. 
    \end{enumerate} 
\end{proposition}

The proof of this result is essentially contained in \cite{Giacomini2005},  and we \EEE shortly address it in Section \ref{sec:proof_evolution_AT}. Note that  it is based on \EEE time-discretization and that one can also guarantee convergence of the time-discretized problem to the evolution in Proposition \ref{theorem:minimizer_AT}, see Lemmas \ref{lemma:properties_v_eps}--\ref{lemma:properties_u_eps} below for details. \EEE

 Next, we pass to a quasi-static crack  evolution for a Griffith model  in \EEE linearized elasticity, as introduced in  
\eqref{eq:Griffith_energy}. The  main \EEE result is formulated in $GSBD$,  and \EEE we refer the  reader interested only in the $SBD$-case to Theorem \ref{sbdcase} below which essentially consists in replacing $GSBD$ by $SBD$ at all points.  We  set \EEE $\partial_D  \Omega \EEE := \partial \Omega \cap \Omega'$.  \EEE  Given a rectifiable set 
$\Gamma \subset  \Omega \cup  \partial_D \Omega$, 
we define the energy   
  \begin{align}\label{eq: lim-en}
  {E}(u,\Gamma ):=   
  \int_{\Omega} Q( e (u)\EEE) \,{\rm d}x+  
  \kappa \mathcal{H}^{ 1}(\Gamma)
  \end{align}
  for each $u \in  GSBD^2 (\Omega') \EEE $,
   where the corresponding jump set $J_u$ is   
   subject to the constraint $J_u \, \tilde{\subset} 
   \,   \Gamma \EEE $. 
  By  $AD({g},{\Gamma})$ \EEE 
we denote all functions ${u}\in GSBD^2(\Omega') \EEE$ 
such that  the conditions \EEE  
\begin{equation*}
  {u}={g} \text{ on } 
  \Omega' \setminus \overline{\Omega}, 
  \quad J_{{u}} \,  
  \tilde{\subset} \,   {\Gamma} \EEE
  \end{equation*} 
  are satisfied. \EEE
 \begin{definition}\label{main def-lim}
  We define an 
  \emph{irreversible quasi-static crack evolution} 
  with respect to the boundary condition 
  $g  \in W^{1,1}([0,1];   W^{1,\infty} \EEE (\R^2;\R^2)\EEE)  $  
  as any  mapping  $t\to (u(t),\Gamma(t))$ with 
  $\Gamma(t) \subset \Omega \cup \partial_D \Omega$ 
  rectifiable and   $u(t) \in AD(g(t),\Gamma(t))$ 
  for all $t \in [0,1] \EEE $ such that the following  
  four \EEE conditions hold:
  
\begin{itemize}
   \item[\rm (a)] \emph{Initial condition}: 
   $u(0)$ minimizes $ E\EEE(u,J_u)$ given in 
   \eqref{eq: lim-en} among all 
   $v \in  GSBD^2\EEE (\Omega')$ with
$v = g(0)$ on $\Omega' \setminus \overline{\Omega}$. 
  \item[\rm (b)] \emph{Irreversibility}:   
  $\Gamma(s) \, \tilde{\subset} \,  \Gamma(t)$   
  for all $0\leq s\leq t\leq 1\EEE $.
  \item[\rm (c)] \emph{Global stability}:  
  For every $t \in (0,1] \EEE $,   
  for  every  $\Phi$ \EEE with 
  $\Gamma(t) \, \tilde{\subset} \, \Phi$, 
  and for   every $ v  \in AD(g(t),\Phi)$ it holds that 
      \begin{equation*} 
       {E}(u(t),\Gamma(t)) \leq 
       {E}( v ,\Phi)\,.
      \end{equation*}
      \item[\rm (d)]   \emph{Energy balance}:    
      The function $t\mapsto {E}\EEE(u(t),\Gamma(t))$ 
      is absolutely continuous and it holds that
      \begin{equation}\label{energybalance}
          \frac{\rm d}{{\rm d}t} \, 
          {E}\EEE(u(t),\Gamma(t)) =  2 \EEE 
          \int_{\Omega}   e(\EEE u(t)) \cdot \mathbb{C} 
          \EEE  e\EEE(\partial_{t}g(t))\, {\rm d}x  
          \quad \text{for a.e.\ $t \in [0,1] \EEE $}.
      \end{equation}  
\end{itemize}
\end{definition}  
 
The existence of such an evolution 
has been proven in 
\cite{FriedrichSolombrino2018}, 
which is a version of
 \cite{FrancfortLarsen2003}
 in linearized elasticity.  \EEE   
The \EEE main result 
of the paper shows that the evolutionary 
 Ambrosio--Tortorelli \EEE approximation converges to an 
evolution in the sense of Definition \ref{main def-lim}. 

 As a final preparation for   its \EEE
 formulation, we define sets on which
  convergence of displacement fields can 
  be guaranteed. For a crack set 
  $\Gamma(t)  \subset  \Omega   \cup \EEE \partial_D\Omega $
   with $\mathcal{H}^1(\Gamma(t) \EEE)<\infty$, 
   by $B(t) \subset \Omega$ we denote the largest set of 
   finite perimeter (with respect to set inclusion) 
   which satisfies $  \partial^* B(t)  \cap \Omega'
    \EEE \, \tilde{\subset} \,   \Gamma(t) \EEE  $. 
    \EEE This set represents the `broken off pieces', 
    and by $G(t) := \Omega' \setminus B(t)$ instead we
     denote the `good set', {which}   in particular 
     satisfies $\Omega' \setminus \overline{\Omega} 
     \subset G(t)$. Note that  convergence of the 
     displacements can only be expected on $G(t)$, 
     see  \cite[Subsection~2.4]{FriedrichSteinkeStinson2025} 
     for details.  We also refer to 
    \cite[Lemma~A.1]{FriedrichSteinkeStinson2025} 
    concerning the existence of such a set. \EEE

\begin{theorem}[Approximation of quasi-static crack growth]
    \label{theorem:griffithmin}
 For all $\varepsilon >0$, we let 
 $t\to(u_{\varepsilon}(t), 
 v_{\varepsilon}(t)) $ 
 be the   Ambrosio--Tortorelli \EEE evolutions 
 with boundary data 
$g\in W^{1, 1}([0, 1];   W^{1,\infty} \EEE (\R^2;\R^2)
    \EEE)$ given by   Proposition~\EEE\ref{theorem:minimizer_AT}. 
     
    Then, there exists a quasi-static evolution 
    $t\to (u(t), \Gamma(t))$ with boundary condition 
    $g$ in the sense of Definition \ref{main def-lim}
    and a sequence $\varepsilon_n\to 0$ 
    such that,
    setting $u_n := u_{\varepsilon_n }$ and
     $v_n:= v_{\varepsilon_n}$, the following hold:  
    \begin{enumerate}[label=(\roman*)]
 \item[{\rm (i)}]  \emph{Convergence of displacements:}   
 For all $t\in[0, 1]$ we have $u_n(t) \mathds{1}_{G(t)}  
 \to u(t)\mathds{1}_{G(t)} $ in  measure on $\Omega'$. \EEE  
        \item[{\rm (ii)}]  \emph{Energy convergence:} 
        For all $t\in[0, 1]$ we have 
        \begin{align*}
            F_{\varepsilon_n}(u_n(t), 
            v_n(t))\to  E\EEE(u(t), \Gamma(t)).
        \end{align*}
        \item[{\rm (iii)}] 
        \emph{Convergence of bulk and surface energy:} 
        For all $t\in [0, 1] $  we have 
        \begin{align*}
            & v_n(t)\,e (u_n(t)) \to e (u(t)) 
            \text{ strongly in } L^2( \Omega';  \R^{2 \times 2}_{\rm sym} \EEE )
        \end{align*}
        and 
        \begin{align*}
          \frac{\kappa\varepsilon_n}{2}
            \int_{\Omega'}|\nabla v_n(t)|^2\,\dx 
            + 
            \frac{\kappa}{2\varepsilon_n}
            \int_{\Omega'}\left(1-v_n(t)\right)^2\EEE   \,\dx 
          \to \EEE  \kappa \H^1(\Gamma(t)). 
        \end{align*}
\end{enumerate}
\end{theorem}    

 A corresponding result in the simpler scalar case has been obtained in \cite{Giacomini2005}. \EEE  The main novelty of   the present \EEE  paper is the 
proof of  the \EEE global stability as the method in 
\cite[Section  6]{Giacomini2005} is not compatible with 
the setting in linearized elasticity due to the lack of 
control on the  full \EEE gradient of $ u_\varepsilon(t)$. 
 Overcoming this issue is the core \EEE of our work and will be 
addressed in Sections \ref{sec:stability_result}--\ref{sec:proof_new_construction}. The other parts 
follow  more closely \EEE the strategy of \cite{Giacomini2005}  with the necessary adaptations for the setting \EEE 
in $(G)SBD$,  see Section \ref{sec:proof_convergence_to_Griffith}. \EEE

\begin{remark}[Time-discretized version]\label{discrete} 
Without details we mention the main convergence result in Theorem~\ref{theorem:griffithmin} also holds when starting from time-discretized solutions, which is closer to the approach by {\sc Francfort and Marigo} \cite{FrancfortMarigo1998} and  relevant \EEE for numerical implementation, see \cite{BourdinFrancfortMarigo2008} for an overview. More precisely, we introduce a 
time-discrete evolution as follows. We consider    an \EEE equidistant partition of the time interval 
$[0, 1]$, namely $I_m:= \left\{
    t^m_0, t^m_1, \dots, t^m_m
\right\}$, where we set $t^m_i:= \frac{i}{m}$ for every 
$0\leq i\leq m$. We set up a quasi-static evolutionary problem 
for fixed $\varepsilon$,  similarly to \EEE  the antiplane case in \cite{Giacomini2005}.   To this end, \EEE we  introduce \EEE $g^m_i:= g(t^m_i)$ for 
every $0\leq i\leq m$. The \textit{initial pair} 
$(u^m_0, v^m_0)$ is 
defined to be a solution to the minimization problem 
\begin{align}
    \label{eq:min_time_discrete_zero}
    \min\big\{F_\varepsilon(u, v)\colon \, (u, v)\in 
     H^1(\Omega';\R^2)
    \times  H^1(\Omega'; [0,1] \EEE ), 
    \  u= g(  0 \EEE )  \text{ on $\Omega'\setminus \overline{\Omega}$}\EEE
    \big\}.
\end{align}
 \EEE
Assuming that  the pairs $
(u^m_0, v^m_0), \dots, (u^m_i, v^m_i)$  have been found, \EEE 
 we define $(u^m_{i+1}, v^m_{i+1})$ to be a solution to the problem 
\begin{align}
    \label{eq:min_time_discrete_all_times}
    \min\big\{F_\varepsilon(u, v) \colon \, (u, v)\in  H^1(\Omega';\R^2)
    \times  H^1(\Omega'; [0,1] \EEE ),  \ 
    u= g(t^m_{i+1})
    \text{  on $\Omega' \setminus \overline{\Omega}$ \EEE  and } 0\leq v\leq v^m_i \text{ in }
    \Omega'\big\} 
\end{align}
for the time step $t^m_{i+1}$.  \EEE  With the solutions for the discrete
 time steps, we obtain functions defined on the entire time interval $[0, 1]$ via 
constant interpolation, i.e.,
\begin{align*}
    u^m_\varepsilon(t):= u^m_i, 
    \quad v^m_\varepsilon(t):= v^m_i, 
    \quad g^m(t):= g(t^m_i), 
    \quad \text{for } t^m_i\leq t < t^m_{i+1}.  
\end{align*}
 Then, in the simultaneous limit $m \to \infty$ and $\eps\to 0$, passing to  a \EEE suitable subsequence, the time-discrete   solutions \EEE $(u_\eps^m(t),v^m_\eps(t))$  converge to a quasi-static evolution  in the sense of Theorem \ref{theorem:griffithmin}.  \EEE 
\end{remark}

 We close the section with an $SBD$-version of our result. To this end, we change the set of admissible displacements by introducing an \emph{a priori constraint}. Given $g\in W^{1, 1}([0, 1];   W^{1,\infty}  (\R^2;\R^2)
    \EEE)$ and $C_\infty >0$, we set 
\begin{align*}
\widehat{AD}_\eps({g}) &  := \big\{ (u,v) \in H^1(\Omega';\R^2) \times H^1(\Omega';  [0,1] \EEE ) \colon u = g \text{ on } \Omega' \setminus \overline{\Omega}, \ \|u-g\|_{L^\infty(\Omega')} \le C_\infty \big\},\\
\widehat{AD}({g},{\Gamma}) & := \big\{  u \in SBD^2(\Omega') \cap L^\infty(\Omega'; \R^2 ) \colon \, u = g \text{ on } \Omega' \setminus \overline{\Omega}, \ \|u-g\|_{L^\infty(\Omega')} \le C_\infty, \     J_{{u}} \,  
  \tilde{\subset} \,  \Gamma \EEE \big\}.   
    \end{align*}

\begin{theorem}[$SBD$-case]\label{sbdcase}
Let $g\in W^{1, 1}([0, 1];   W^{1,\infty}  (\R^2;\R^2)    )$.  
  
  (i)  For all $\varepsilon>0$ there exists an irreversible 
    quasi-static evolution for the
      Ambrosio--Tortorelli \EEE approximation 
     $      t \mapsto (u_\varepsilon(t), 
     v_\varepsilon(t))  \in  \widehat{AD}_\eps(g(t) )$ 
     for $t \in [0,1]$   satisfying {\rm (a)}--{\rm (d)} of Proposition \ref{theorem:minimizer_AT}, where in {\rm (a)} the minimization is taken among functions $\bar{u}$ additionally satisfying $\|  \bar{u} \EEE -g(0)\|_{L^\infty(\Omega')} \le C_\infty $ and in {\rm (c)} the set $AD_\eps(g(t))$ is replaced by $\widehat{AD}_\eps(g(t))$.

     (ii)  There exists an  $SBD$-quasi-static evolution  
    $t\to (u(t), \Gamma(t))$ with boundary condition 
    $g$
    and a sequence $\varepsilon_n\to 0$ 
    such that,
    setting $u_n := u_{\varepsilon_n }$ and
     $v_n:= v_{\varepsilon_n}$, the  statement of Theorem \ref{theorem:griffithmin} holds true. Here, an $SBD$-quasi-static evolution   refers to the notion in Definition \ref{main def-lim}, where  $u(t) \in \widehat{AD}(g(t),\Gamma(t))$  for all $t \in [0,1]$, in {\rm (a)} $v \in GSBD^2(\Omega')$ is replaced by $v \in SBD^2(\Omega') \cap L^\infty(\Omega';\R^2)$  with  $\| v -g(0)\|_{L^\infty(\Omega')} \le C_\infty $, \EEE  and in {\rm (c)} the set of competitors $AD(g(t),\Phi)$ is replaced by  $\widehat{AD}(g(t),\Phi)$. \EEE  
\end{theorem}

    In Section \ref{sec:proof_evolution_AT} we briefly sketch the proof of Proposition \ref{theorem:minimizer_AT}, and Section \ref{sec:proof_convergence_to_Griffith} is devoted to the proof of Theorem \ref{theorem:griffithmin}. In these sections, we also briefly mention the adaptations necessary to obtain the version presented in Theorem \ref{sbdcase}.  Afterwards, we address the stability result in Sections \ref{sec:stability_result}--\ref{sec:proof_new_construction} which is the most original part of the present contribution.  \EEE For the sake of brevity   in the proof sections, \EEE from now on we assume $Q(F) = 
|F|^2$ as the proofs can be readily adapted for general 
$Q$.   Moreover, we set $\kappa =1$. \EEE

\section{Quasi-static crack evolution for the   Ambrosio--Tortorelli \EEE approximation} \label{sec:proof_evolution_AT}

In this section,   we \EEE briefly sketch some of the 
steps necessary for proving   Proposition
\ref{theorem:minimizer_AT}  which \EEE works 
in almost the exact way as in 
\cite[Section 4]{Giacomini2005}.   As usual, the proof is obtained by time discretization, see Remark \ref{discrete} for the setup. \EEE

\medskip

\paragraph{\textbf{Proof of Proposition
\ref{theorem:minimizer_AT}}}
 First, the  existence of solutions 
  to \EEE the problems \eqref{eq:min_time_discrete_zero}
and \eqref{eq:min_time_discrete_all_times} 
 is \EEE   standard
 relying on \EEE the direct method. Due to  the \EEE 
uniform bounds given by the boundary conditions as well as 
the regularization factor $\eta_\varepsilon$,  the problem is well-posed in $H^1(\Omega' ; \R^2) \times H^1(\Omega';[0,1])$. The only difference compared to \cite{Giacomini2005} is that we additionally employ Korn's inequality to obtain compactness. \EEE

  By testing  the minimality property \eqref{eq:min_time_discrete_all_times}  at time $t^m_{i+1}$  with the competitor $z:= u^m_{i}+g(t^m_{i+1})-g(t^m_i)$  and with $v^m_i$, \EEE  and summing over the steps, \EEE it can be shown that 
\begin{equation}
    \begin{aligned}
        \label{equation:energy_t_with_t_equal_0_timediscrete}
        F_\varepsilon(u^m_\varepsilon(t), v^m_\varepsilon(t)) 
        \leq\,& 
        F_\varepsilon(u^m_\varepsilon(0),
         v^m_\varepsilon(0))
        +
        2\int_{0}^{t^m_{i_t}}\int_{{\Omega}}
        (\eta_\varepsilon+ v^m_\varepsilon
        (s)^2)\, e(u^m_\varepsilon(s))  \colon \EEE
        \partial_t e(g(s))\,\dx\,\ds \\
        &+
         o\EEE(m)\int_{0}^{t^m_{i_t}}
        \|\partial_t  e(  g(s)\EEE)\|_{L^2(\Omega')}
        \,\ds
    \end{aligned}
\end{equation}
holds  with $o(m)\to 0$ for $m\to\infty$ and \EEE $i_t$ chosen such 
that $t^m_{i_t}\leq t < t^m_{i_t+1}$,  see \cite[(4.5)]{Giacomini2005}. This allows to show (see \cite[(4.8)]{Giacomini2005}) \EEE
\begin{align}
    \label{eq:estimate_u^m_eps_and_v^m_eps}
    \left\|u^m_\varepsilon(t)\right\|_{H^1(\Omega')}
    + 
    \left\|v^m_\varepsilon(t)\right\|_{H^1(\Omega')}
    \leq C
\end{align}
with $C$ independent of $t$ and $m$. 
With these bounds, we are able to pass  to \EEE the limit 
for $m\to\infty$  in both variables. \EEE 
\begin{lemma}[{\cite[Lemma 4.1]{Giacomini2005}}]
    \label{lemma:properties_v_eps}
    There exists a (not relabeled) subsequence $m\to\infty$
    and a strongly measurable mapping 
    $v_\varepsilon\colon [0, 1]\to H^1(\Omega')$ with 
    $v^m_\varepsilon(t)\weakly v_\varepsilon(t)$ weakly 
    in $H^1(\Omega')$ for all $t\in[0, 1]$. 
    Additionally, $v_\varepsilon$ is decreasing  in time \EEE  and we 
    have  $0\leq v_\varepsilon(t)\leq 1$ in 
    $\Omega'$ 
    for all $t\in[0, 1]$.  
\end{lemma}
\begin{proof}
    As $t\mapsto v^m_\varepsilon(t)$ is monotone decreasing, 
    we can use  a variant of 
    Helly's selection theorem \EEE 
    to obtain a subsequence $m\to\infty$ such that 
    $v^m_\varepsilon(t)\to v_\varepsilon(t)$ 
     strongly in 
    $L^2(\Omega')$ for every $t\in[0, 1]$
    for some $v_\varepsilon(t)\in L^2( \Omega' \EEE )$. Due to 
    \eqref{eq:estimate_u^m_eps_and_v^m_eps}, 
    we therefore also 
    know that $v^m_\varepsilon(t)\weakly v_\varepsilon(t)$
    in $H^1(\Omega')$. 
    With Pettis' theorem, we deduce strong measurability 
    of $v_\varepsilon$, which finishes the proof.
\end{proof}
\begin{lemma}[{\cite[Lemma 4.2]{Giacomini2005}}]\label{lemma:properties_u_eps}
    There exists a strongly measurable map 
    $u_\varepsilon\colon[0, 1]\to H^1(\Omega';  \R^2 \EEE )$ such that 
    $u^m_\varepsilon(t)\to u_\varepsilon(t)$ strongly 
    in $H^1( \Omega' \EEE )$ for all $t\in[0, 1]$.    In particular,  $u_\varepsilon = g(t) $ on $\Omega' \setminus \overline{\Omega}$ for all $t\in[0, 1]$. \EEE 
\end{lemma}

\begin{proof}
 We fix $t\in [0, 1]$.
  Due to 
    \eqref{eq:estimate_u^m_eps_and_v^m_eps} we get 
    that $u^m_\varepsilon(t)\weakly u_\varepsilon(t)$ 
    weakly in $H^1(\Omega';  \R^2 \EEE )$
    to some $ u_\varepsilon(t)\in H^1(\Omega';  \R^2 \EEE )$. 
    As we have $v^m_\varepsilon(t)\to v_\varepsilon(t)$
    strongly in $L^2(\Omega')$   by \EEE 
    Lemma \ref{lemma:properties_v_eps} and $g^m(t)
    \to g(t)$ strongly in $H^1(\Omega'; \EEE  \R^2 \EEE )$ thanks to the 
    regularity of $g$, we get by 
    the fundamental theorem of $\Gamma$-convergence that 
    \begin{align*}
        \lim_{m\to\infty}
        \int_{\Omega}(\eta_\varepsilon+v^m_\varepsilon(t)^2)
        \,|e(u^m_\varepsilon(t))|^2\,\dx = 
        \int_{\Omega}(\eta_\varepsilon+v_\varepsilon(t)^2)
        \,|e(u_\varepsilon(t))|^2\EEE\,\dx,
    \end{align*}
     where we use $\Gamma$-convergence of the problems
     \begin{align*}
        \min\big\{F_\varepsilon(u, v^m_\varepsilon(t)) \colon u \in H^1(\Omega';\R^2), \  u = g^m(t)   \text{ on }\Omega'\setminus\bar{\Omega}\big\}
    \end{align*}
    to  
    \begin{align*}
        \min\big\{F_\varepsilon(u, v_\varepsilon(t)) \colon \, u \in H^1(\Omega';\R^2), \  u = g(t) 
        \text{ on }\Omega'\setminus\bar{\Omega}\big\}.
    \end{align*}
\EEE
     The identity 
    $e(u^m_\varepsilon(t)) = 
    e(g^m(t)) $ 
    on $\Omega'\setminus\bar{\Omega}$ 
     and \EEE
    lower semicontinuity of norms applied to       $e(u^m_\varepsilon(t))$  and \EEE 
    $v^m_\varepsilon(t)\,e(u^m_\varepsilon(t))$ 
    therefore leads to 
    convergence of norms 
    $\|e(u^m_\varepsilon(t))\|_{L^2(\Omega')}\to  
    \| e(u_\varepsilon(t))\|_{L^2(\Omega')}$. 
    This 
     together with 
     \EEE Korn's inequality then  gives \EEE $u^m_\varepsilon(t)\to u_\varepsilon(t)$ 
    strongly in $H^1(\Omega'; \R^2)$. 
    The rest of the lemma follows immediately. 
\end{proof}
The following two lemmas are   proven 
\EEE in  
\cite[Propositions 4.3--4.4]{Giacomini2005}.
\begin{lemma}[Minimality]
    \label{lem:min_space_discrete}
    If $t\in(0, 1]$ and $(u, v)\in H^1(\Omega';  \R^2 \EEE )
    \times H^1(\Omega';  [0,1] \EEE )$ with 
    $0\leq v\leq v_\varepsilon(t)$ in 
    $\Omega'$ and   $u=g(t)$  on $\Omega' \setminus \overline{\Omega}$, \EEE 
    we have 
    \begin{align*}
        F_\varepsilon(u_\varepsilon(t), v_\varepsilon(t))
        \leq  F_\varepsilon\EEE     (u, v). 
    \end{align*}
\end{lemma}

\begin{lemma}\label{letzteslemma}
    For all $0\leq t_1\leq t_2\leq 1$, we have 
    the inequality 
    \begin{align*}
        &F_\varepsilon(u_\varepsilon(t_2), 
        v_\varepsilon(t_2))-
        F_\varepsilon(u_\varepsilon(t_1), 
        v_\varepsilon(t_1))
        \\
        \geq\,&
        2\int_{\Omega}  
        (\eta_\varepsilon+ v_\varepsilon(t_2)^2)
         e(u_\varepsilon(t_2))  \colon \EEE (e(g(t_2))-e(g(t_1)))\,\dx 
        - \sigma (t_2-t_1)\int_{t_1}^{t_2}
        \|\partial_t e(g(s))\|_{L^2(\Omega)}\,\ds, 
    \end{align*}
    with $\sigma$ being an increasing function  with \EEE 
    $\sigma(r)\to 0$ for $r\to 0^+$. 
\end{lemma}

The idea in Lemma \ref{lem:min_space_discrete} is to consider the pair $u_m := u + g^m(t) - g(t)$ and $v_m:= \min \lbrace v^m_\varepsilon(t), v\rbrace $ as a competitor for the  time-discrete  \EEE  problem and using the minimality property $F_\eps(u_\eps^m(t), v_\eps^m(t)) \le F_\eps(u_m,v_m)$. Then, for Lemma \ref{letzteslemma} one uses  Lemma \ref{lem:min_space_discrete} to find $F_\eps (u_\eps(  t_1 \EEE ),v_\eps(  t_1 \EEE )) \le F_\eps(u_\eps(  t_2 \EEE ) - g(  t_2 \EEE ) + g(  t_1 \EEE ),v_\eps(  t_2 \EEE ))$ and expands the energy.  \EEE

 These are the main ingredients for the proof of  Proposition
\ref{theorem:minimizer_AT}. In particular, one combines  \eqref{equation:energy_t_with_t_equal_0_timediscrete} and Lemma \ref{letzteslemma} to obtain the energy balance \eqref{eq:energy_balance_AT_in_theorem}, see   
\cite[Proof of Theorem 3.1]{Giacomini2005} for details. \EEE

\medskip

\paragraph{\textbf{Proof of  Theorem \ref{sbdcase}(i)}}   
We close this section with the necessary adaptations for the proof of  Theorem~\ref{sbdcase}(i).
To construct the discrete solutions we replace the minimization problems  in \eqref{eq:min_time_discrete_zero} and \eqref{eq:min_time_discrete_all_times}: \EEE for time step $t^m_0 = 0$, we define 
$(\tilde{u}^{m}_0, \tilde{v}^{m}_0) $
to be the solution to the minimization problem 
\begin{align*}
    \min\Big\{& F_\varepsilon(u, v)\colon \, (u, v)\in   \widehat{AD}_\eps({g}(0)) \Big\},
\end{align*}
whereas for the time step $t^m_{i+1}$, we set 
$(\tilde{u}^{m}_{i+1}, \tilde{v}^{m}_{i+1}) $ 
to be the solution of 
\begin{align*}
    \min\Big\{&F_\varepsilon(u, v)\colon \, (u, v)\in 
   \widehat{AD}_\eps(g(t^m_{i+1})),  \ \ 0\leq v\leq   \tilde{v}^m_{i} \EEE \text{ in }
    \Omega' \Big\}.
\end{align*}
With this reformulated problem,  in a similar fashion as described above, \EEE we obtain 
a mapping 
\begin{align*}
    [0, 1]&\to  H^1 \EEE (\Omega';  \R^2 \EEE )\times H^1(\Omega';  [0,1] \EEE ), \quad \quad 
    t  \mapsto (\tilde{u}_\varepsilon(t), 
    \tilde{v}_\varepsilon(t))    
\end{align*}
satisfying 
the same properties as the pair in  Proposition~\ref{theorem:minimizer_AT}, \EEE with an additional 
$L^\infty$-bound independent of $\varepsilon$ and 
$t$.  We emphasize that the only difference lies in the fact that one needs to check the admissibility of the competitors.  In fact, for  \eqref{equation:energy_t_with_t_equal_0_timediscrete} the competitor $z:= u^m_{i}+g(t^m_{i+1})-g(t^m_i)$ is used which \EEE  satisfies the 
necessary $L^\infty$-bound  for time $t^m_{i+1}$ as 
$
\|z-g(t^m_{i+1})\|_{L^\infty(\Omega')}=
\|u^m_{i}+g(t^m_{i+1})-g(t^m_i)-
g(t^m_{i+1})\|_{L^\infty(\Omega')}\leq C_\infty. 
$
 In a similar fashion, in the proofs of Lemmas   \ref{lem:min_space_discrete} and  \ref{letzteslemma}  the competitors $u_m := u + g^m(t) - g(t)$ and $z := u_\eps( t_2 \EEE) - g( t_2 \EEE ) + g( t_1 \EEE )$ are employed, respectively, which satisfy $\|u_m - g^m(t)\|_{L^\infty(\Omega')} = \|u - g(t)\|_{L^\infty(\Omega')}  \leq C_\infty $ and  $\|z - g( t_1 \EEE )\|_{L^\infty(\Omega')} = \|u_\eps( t_2\EEE) - g( t_2 \EEE)\|_{L^\infty(\Omega')}  \leq C_\infty$. \EEE

\section{Approximation of quasi-static crack growth}
\label{sec:proof_convergence_to_Griffith}

 This section is devoted to the proof of Theorem \ref{theorem:griffithmin}. \EEE
We first \EEE 
 find \EEE a uniform bound for 
the energy. 

\begin{lemma}
    There exists a constant $C_1>0$ independent of $t$ and 
    $\varepsilon$ such that 
    \begin{align}
        \label{equation:uniform_energy_estimate}
        F_\varepsilon(u_\varepsilon(t), v_\varepsilon(t))
        \leq C_1.
    \end{align}
\end{lemma}

\begin{proof}
     Due to
    \eqref{eq:minimality_in_AT_theorem_zero},
    \EEE 
    we have 
    $ F_\varepsilon(u_\varepsilon(0), v_\varepsilon(0))
    \leq F_\varepsilon(g(0), 1)
    \leq C \|g(0)\|^2_{H^1(\Omega')}\EEE $, which is a bound 
    independent of $\varepsilon$. Additionally, we have 
    \begin{align*}
        \left|\int_{\Omega}(\eta_\varepsilon
        +v_\varepsilon(s)^2)\, e (u_\varepsilon(s))\cdot 
        \partial_t e (g(s))\,\dx 
        \right|\leq C \left(
            \int_{\Omega}(\eta_\varepsilon + 
            v_\varepsilon(s)^2)\, 
            |e (u_\varepsilon(s))|^2\,\dx 
        \right)^\frac{1}{2} 
        \|\partial_t e(g(s))\|_{L^2(\Omega)},  
    \end{align*}
    where we have used Hölder's inequality as well as 
    the fact that $\eta_\varepsilon + v_\varepsilon(s)^{2}
    \leq 2$ for $\varepsilon  > 0 \EEE $ and $s\in[0, 1]$. 
     Using \eqref{eq:global_stability_AT_in_th} 
     for the competitor \EEE  $ (g(s), v_\varepsilon(s))$, 
    we \EEE obtain 
    \begin{align*}
        \int_{\Omega} (\eta_\varepsilon + v_\varepsilon(s)^2)
        \, |e(u_\varepsilon(s))|^2\,\dx \leq 
        \int_{\Omega} (\eta_\varepsilon+ v_\varepsilon(s)^2)
        \, |e(g(s))|^2\,\dx \leq 
        C\int_{\Omega}|e (g(s))|^2\,\dx. 
    \end{align*}  \EEE
    These two inequalities together with     $ F_\varepsilon(u_\varepsilon(0), v_\varepsilon(0))
    \leq   C\|g(0)\|^2_{H^1(\Omega')}\EEE$, \EEE
    \eqref{eq:energy_balance_AT_in_theorem}, 
     and the regularity of $g$ \EEE
    prove the lemma. 
\end{proof}

From now on,  for the phase-field \EEE variable 
 $ v\in H^1(\Omega';  [0,1] \EEE )$, we  always  consider \EEE   the 
precise representative, which  with abuse 
of notation  is also denoted by $v$.   \EEE
 We now choose  \EEE   suitable level sets
of $v_\varepsilon(t)$, on which we 
will cut off the function $u_\varepsilon(t)$. 
For that matter, we define the auxiliary function 
$w_\varepsilon(t):= (1-v_\varepsilon(t))^2$. 
 We observe \EEE $\nabla w_\varepsilon(t)= 
-2(1-v_\varepsilon(t))\nabla v_\varepsilon(t)$ and 
estimate 
\begin{align*}
    \int_{\Omega'}|\nabla w_\varepsilon(t)|\,\dx 
    = 
    \int_{\Omega'}2(1-v_\varepsilon(t))
    |\nabla v_\varepsilon(t)|\,\dx 
    \leq 
    \frac{1}{\varepsilon}
    \int_{\Omega'} \EEE(1-v_\varepsilon(t))^2 \,\dx 
    + \varepsilon \EEE\int_{\Omega'} 
    |\nabla v_\varepsilon(t)|^2\,\dx 
    \leq 2 \EEE C_1,
\end{align*}
where we have used Young's inequality as well as 
\eqref{equation:uniform_energy_estimate}. 
By the coarea formula, we therefore have 
\begin{align*}
    \int_0^1 \H^1(\partial^*\{w_\varepsilon(t)<s\})\,\ds 
    = \int_{\Omega'} 2 \EEE(1-v_\varepsilon(t))
    |\nabla  v_\varepsilon\EEE(t)|
    \,\dx \leq  2 \EEE C_1. 
\end{align*}
 Fix \EEE $j\in\N$.  Using \EEE 
the mean value theorem, we 
can find a level $d^j_\varepsilon(t)\in 
[(1-\frac{1}{2^{j}})^2, (1-\frac{1}{2^{j+1}})^2]$ such that 
\begin{align*}
    \left({ \left(1-\frac{1}{2^{j+1}}\right)^2- 
    \left(1-\frac{1}{2^{j}}\right)^2}
    \right)    
    \H^1(\partial^* 
    \{w_\varepsilon(t)< d^j_\varepsilon(t)\})
    \leq 
    \int_{(1-\frac{1}{2^{j}})^2}^{(1-\frac{1}{2^{j+1}})^2} 
    \H^1(\partial^*\{w_\varepsilon(t)< s \})\,\ds 
    \leq 2 C_1,
\end{align*}
 and  $\H^1(\partial^* 
    \{w_\varepsilon(t)< d^j_\varepsilon(t)\} \triangle \{w_\varepsilon(t)= d^j_\varepsilon(t)\}) = 0$. The latter is possible since  taking the precise representative of
$v_\varepsilon(t)$, this property holds for a.e.\ level set, see e.g.  \cite[Theorem 4.5.9]{Federer1996}. \EEE
Now, we define 
\begin{align}
    \label{eq:definition_b^j_eps}
    b^j_\varepsilon(t):= 
    1-d^j_\varepsilon(t)^\frac{1}{2}  \in   [\tfrac{1}{2^{j+1}}, \tfrac{1}{2^{j}}]. \EEE    
\end{align}
We also observe 
\begin{align*}
    \{w_\varepsilon(t)< d^j_\varepsilon(t)\} = 
    \{(1-v_\varepsilon(t))^2< d^j_\varepsilon(t)\} = 
    \{v_\varepsilon(t)> 1-d^j_\varepsilon(t)^\frac{1}{2}\}
    = \{v_\varepsilon(t)>b^j_\varepsilon(t)\}, 
\end{align*}
which means that,  by a simple estimate, \EEE
\begin{align}
 \label{equation:estimate_boundary_level_set}
    \H^1\big(\partial^* 
    \{v_\varepsilon(t)> b^j_\varepsilon(t)\}\big)
    \leq   2^{j+3} \EEE C_1, \quad \quad      \mathcal{H}^1\big(\partial^*\{v_\varepsilon(t)  > \EEE b^j_\varepsilon(t)\} \triangle \{v_\varepsilon(t)= b^j_\varepsilon(t)\}\big) = 0. \EEE
\end{align}
 Note that this
\EEE is an estimate independent of $\varepsilon$ and $t$.  
\EEE
We set $I_\infty$ as a  countable and \EEE 
 dense set in $[0, 1]$ with 
$0\in  I_\infty$. 
Let us also fix a sequence $\varepsilon_n\to 0$. The  next \EEE
step is to obtain a (not relabeled) subsequence 
$n\to \infty$ such that the sequence 
\begin{align}\label{lambdandef}
    \lambda_n(t):= \frac{\varepsilon_n}{2}
    \int_{\Omega'}|\nabla v\en (t)|^2\,\dx +
    \frac{1}{2\varepsilon_n}
    \int_{\Omega'}(1-v\en(t))^2\,\dx 
\end{align}
converges. 
To  this end, \EEE 
we first observe that $\lambda_n(t)$ is 
monotone increasing. In fact, if $s\leq t$, we have
$F\en(u\en(s), v\en(s))
\leq F\en(u\en(s), v\en(t))$ 
due to  \eqref{eq:global_stability_AT_in_th} 
    \begin{align*}
            \lambda_n(t)-\lambda_{ n}(s) \geq \,&
        \lambda_n(t)-\lambda_{ n}(s) 
        + \int_{\Omega}\EEE (\eta\en+v\en(t)^2)
        |e (u\en(s))|^2 \EEE\,\dx 
        - \int_{\Omega}\EEE (\eta\en+v\en(s)^2)\,
        |e (u\en(s))|^2
        \EEE\,\dx
        \\
        =\,& F\en(u\en(s), v\en(t))-F\en(u\en(s), v\en(s)) 
        \geq 0,
    \end{align*}
 where we used $v_{\varepsilon_n}(s)\geq 
v\en(t)$ in the first inequality. \EEE
This means that we can apply Helly's selection 
theorem to obtain a subsequence $n\to\infty$ such that 
$\lambda_n(t)$ converges for every $t\in[0, 1]$. 
Let us call this pointwise limit 
$\lambda_0(t):= \lim_{n\to\infty}\lambda_n(t)$, 
and define $I_0$ to be the 
discontinuity points of $\lambda_0(\cdot)$. By properties 
of monotone functions, we know that $I_0$ is countable and  thus \EEE $I_{\infty, 0}:= I_\infty\cup I_0$ is countable 
as well.  
For brevity, we now set   $\eta_n := \eta_{\eps_n}$ and \EEE 
$$ u_n(t):= u\en(t), \quad 
v_n(t):= v\en(t), \quad b^j_n(t):= b^j\en(t) \text{ for $j\in\N$.}
$$
We   employ \EEE 
the compactness Theorem 
\ref{th:Vito_Chambolle} for $GSBD$  (or Theorem \ref{th:compactness_GSBD_dal_Maso} in the $SBD$-case), \EEE   and obtain a lemma analog to the ones in \cite[Lemmas~5.3--5.5]{Giacomini2005}. Recall \EEE  the notion   introduced in \EEE
    \eqref{eq:gsbd_set_convergence}.

\begin{lemma}
    \label{lem:all_truncations}
    There exists a sequence $\varepsilon_n\to 0$
     such that for all $t\in I_{\infty, 0}$
     there exists a function $u(t)
     \in GSBD^2(\Omega')$ such that, 
    setting
    \begin{align*}
        B^\infty_{u(t)}:= 
        \{x\in\Omega'\colon \,  |u_n(t)
        \mathds{1}_{\{v_n(t)>b^1_n(t)\}}|\to \infty\}  \subset \Omega, \EEE
    \end{align*}
     we have $u(t)=  {\rm const} \EEE$ in $B^\infty_{u(t)}$ and,  for all $ s \in [0,1]$ 
     with $s \ge t$  \EEE
     and for all $j \in \N$, \EEE 
    \begin{equation}
       \begin{aligned}
        \label{eq:structure_first_truncation}
        u_n(t)\mathds{1}_{\{v_n(  s\EEE)>b^j_n(s)\}}
        \to (u(t), B^\infty_{u(t)})
        \quad 
        \emph{in } GSBD^2_{\infty}(\Omega').
       \end{aligned}
    \end{equation} 
       Additionally,  $u(t) = g(t)$ on $\Omega' \setminus \overline{\Omega}$, and \EEE  there exists a constant $C>0$ 
    such that  
    \begin{align}
        \label{equation:estimate_first_truncation}
        \int_{\Omega'} |e(u(t))|^2 \, \dx + 
        \H^1(J_{u(t)})
        \leq C
    \end{align}
 for every $t\in I_{\infty, 0}$. 
\end{lemma}

\begin{proof}[Proof of Lemma \ref{lem:all_truncations}]
    We begin with the proof for the case $ j=1$ and 
    $  s=t$. 
    We apply 
    Theorem \ref{th:Vito_Chambolle} to the 
    function $z_n(t):= u_{n}(t)\mathds{1}_
    {\{v_{n}(t)> 
    b^{1}_{n}(t)\}}$. 
   To this end, we note that \EEE
    $e (z_n)$ is uniformly bounded in $L^2(\Omega'; \R^{2 \times 2}_{\rm sym})$ due to 
    \eqref{equation:uniform_energy_estimate}  and \eqref{eq:definition_b^j_eps}. \EEE 
    \EEE
    Additionally,
    \eqref{equation:estimate_boundary_level_set} and 
    $J_{z_n}\subset \partial^*\{ v_n(t)>  b^{1}_n
    (t)\EEE\}$ 
     lead to \EEE
    $\H^1(J_{z_n})\leq C$ independently of $n$. 
    Therefore, we 
    find a (not relabeled) subsequence $\varepsilon_n$ to 
    apply Theorem  \ref{th:Vito_Chambolle}. \EEE  
    By a diagonal argument, this subsequence can be chosen 
    independently of $t\in I_{\infty, 0}$, 
    which shows  \eqref{eq:structure_first_truncation}
    for the case $ j=1$ and 
    $ s=t$.  Given that $u_n(t) = g(t)$ on $\Omega' \setminus \overline{\Omega}$, we also get $u(t) = g(t)$ on $\Omega' \setminus \overline{\Omega}$, and $B^\infty_{u(t)} \subset \Omega$.  Finally, 
    \eqref{equation:estimate_first_truncation} follows from \EEE  
    lower semicontinuity  
    given by 
    \eqref{eq:convergence_vito}, 
    \eqref{equation:uniform_energy_estimate}, 
    \eqref{equation:estimate_boundary_level_set},
    and the fact that 
    $B^\infty_{u(t)}$ has finite perimeter.
    
    Moving to the case of general $j\in\N$   and  
    $ s\in [0, 1]$ with $s \ge t$, \EEE we apply Theorem \ref{th:Vito_Chambolle} 
    again, this time to the sequence 
    $ u_n(t) \mathds{1}_{\{v_n( s\EEE)>b^j_n( s\EEE)\}}$,  for which \EEE  the same bounds as before hold,  for a constant additionally depending on $j$.  Here, we use  $\{v_n(s)>b^j_n(s)\}\subset\{v_n(t)>b^j_n(s)\}$
for $s\ge t$ by the monotonicity of $v_n$. \EEE We obtain 
     a pair $(z,   B^j_{ s} \EEE )$ with 
     $ z\in GSBD^2(\Omega')$ and  $  B^j_s \EEE \subset \Omega'$ 
     being a set of finite perimeter such that 
    $u_n(t) \mathds{1}_{\{v_n( s \EEE)>b^j_n( s\EEE)\}}
    \to (z,   B^j_{s} \EEE \EEE )$ in $GSBD^2_\infty(\Omega')$,  potentially up to a further subsequence (not relabeled).  \EEE
    As 
    \begin{align*}
    \left\{u_n(t)\mathds{1}_{\{v_n( s\EEE)>b^{j}_n(s\EEE)\}}
    \neq u_n  (t) \EEE \mathds{1}_{\{v_n(t)>b^1_n(t)\}} 
    \right\}    \subset
    \{v_n(t)>b^1_n(t)\}
    \triangle \EEE
    \{v_n( s\EEE)>b^j_n( s\EEE)\}    
    \end{align*}
    and $ v_n(s)\to 1, \EEE v_n(t)\to 1$ a.e., we get  
    $   B^j_{s} \EEE \EEE =B^\infty_{u(t)}$ up to  an \EEE 
    $\L^2$-negligible set.   As \EEE 
    $ u_n(t)  \mathds{1}_{\{v_n( t\EEE)>b^1_n(t)\}} \EEE \to u$   in measure  on $\Omega'\setminus B^\infty_{u(t)}$, \EEE  we  also obtain \EEE  
    $ z= u(t)$.  As this is independent of the further chosen subsequence, by  Urysohn's principle this \EEE shows 
    \eqref{eq:structure_first_truncation} for 
    the case $ j\in\N, s \geq t$,   which finishes the proof.
\end{proof} 
\EEE
The next lemma  establishes
\EEE the  minimality \EEE of the limit 
$u(t)$ for  times \EEE  $t\in I_{\infty, 0}$. To ease 
notation, we define $I^t_{\infty, 0}:= 
I_{\infty, 0}\cap [0, t]$
 as well as 
\begin{align}
    \label{eq:Gammadefinition}
   \Gamma(t):= 
    \bigcup_{\tau\in I^t_{\infty, 0}} J_{u(\tau)}.
\end{align}
\EEE
\begin{proposition}
    \label{lemma:stability_of_limit}
    Suppose $t\in I_{\infty, 0}$.  For every competitor 
    \EEE 
    $\psi\EEE\in GSBD^2(\Omega')$ 
    with $\psi\EEE=g(t)$ in 
    $\Omega'\setminus\overline{\Omega}$  we have \EEE
    the inequality 
    \begin{align*}
        \int_{\Omega} |e (u(t))|^2\,\dx 
        \leq \int_{\Omega}
        |e(\psi)\EEE|^2\,\dx  + 
        \H^1\left( J_\psi \EEE \setminus 
       \Gamma\EEE(t)\EEE\right). 
    \end{align*}
\end{proposition}

The proof of this  property \EEE is the 
main novelty of this paper as the arguments of   the scalar case \EEE  
\cite[Section 6]{Giacomini2005} 
 cannot be reproduced in this setting due to 
the missing control on the full gradients of 
$(u_n)_{n}$.  
Some  \EEE slight adaptations are necessary for the setting in Theorem \ref{sbdcase}, which \EEE will be discussed at the end of Section \ref{sec:stability_result}. \EEE
The construction in the proof of Proposition
\ref{lemma:stability_of_limit} actually provides 
convergence of the strains on the entire 
domain~$\Omega'$. 
\begin{corollary}
    \label{cor:weak_conv_strain_everywhere}
    For every $t\in I_{\infty, 0}$, 
    every $s\in [0, 1]$ with 
    $ t\leq s$, 
    and 
    every $ j\in\N$,  it holds that \EEE
    \begin{align}\label{eq:structure_first_truncation-neu}
        e(u_n(t))\mathds{1}_{\{
            v_n( s \EEE )>b^j_n(s)
        \}}
        \weakly e(u(t)) \quad 
        \emph{ weakly in } L^2(\Omega'; 
        \R^{2\times 2}_\mathrm{sym}). 
    \end{align}
\end{corollary} 
The proof of Proposition \ref{lemma:stability_of_limit} 
and Corollary \ref{cor:weak_conv_strain_everywhere} 
will be deferred to the next section  (note that in the $SBD$-case  property \eqref{eq:structure_first_truncation-neu} follows directly from \eqref{eq:structure_first_truncation}  as there is no set $B^\infty_{u(t)}$ necessary in that setting). \EEE
 Having identified the \EEE limit function $u(t)$,
we continue by analyzing the relation of
the limit $\lambda_0(t)$ and  the set \EEE $\Gamma(t)$  defined in \eqref{eq:Gammadefinition}. \EEE 
\begin{lemma}
    \label{lemma:lambda_0}
For every $t\in[0, 1]$      we have  the inequality 
    \begin{align}
        \label{equation:estimate_lambda_0}
        \lambda_0(t)\geq \H^1(\Gamma(t)). 
    \end{align}
\end{lemma}
\begin{proof}
    We fix $\rho>0$  and \EEE take a finite subset
    $(s_i)_{i=1}^N
    \subset I^t\inftyzero$ such that 
    \begin{align}
        \label{eq:first_rho}
        \H^1\left(
            \Gamma(t)
        \right)
        \leq 
        \H^1\left(\bigcup_{i=1}^N J_{u(s_i)}\right)
        +\rho.
    \end{align}
We apply Corollary 
    \ref{cor:liminf_multiple_functions_GSBD}
  with $u^i_n= u_n(s_i)$, $v_n=v_n(t)$, 
    $u^i= u(s_i),$  and $A^i_n=\{v_n(s_i)>b^1_n(s_i)\}$ \EEE to obtain  
    \begin{align*}
        \H^1\left(\bigcup_{i=1}^N 
        J_{u(s_i)}\right)
        \leq \liminf_{n\to\infty} \lambda_n(t),
    \end{align*}
    thanks to 
    \eqref{eq:liminf_surface_multiple_functions},  where we also recall the definition in \eqref{lambdandef}. \EEE
    Together with 
    \eqref{eq:first_rho}, 
       we obtain the estimate \EEE $
        \H^1(\Gamma(t))\leq \liminf_{n\to\infty}\lambda_n(t)
               +\rho$.    We conclude the result by taking 
    $\rho\to 0$
    (and thus  exhausting 
     $I^t_{\infty, 0}$
    by taking $N\to\infty$).      
\end{proof}

Next, we concern ourselves with the extension 
of the displacement fields onto the entire time interval. 
This is achieved by a limit from below, namely 
for each $t \notin I_{\infty,0}$ 
we choose a sequence $(t_k)_{k\in\N}
\EEE \subset I_{\infty,0}$ 
with $ t_k\nearrow t$. 
 Thanks to 
\eqref{equation:estimate_first_truncation}, we  
can apply Theorem  \ref{th:compactness_GSBD} 
to the 
sequence $ u(t_k)$ and obtain 
a sequence $(z_k)_k$ with 
\EEE 
\begin{align*}
    u(t):= \lim_{k\to \infty}  z_k \EEE
\end{align*}
for some function $ u(t) \EEE \in GSBD^2(\Omega')$, \EEE  
where the limit is understood  
in  the sense described in Theorem~\ref{th:compactness_GSBD}(i)--(v).  \EEE  Note that by Theorem \ref{th:compactness_GSBD}(ii)
we get $e(u(t_k))\weakly e(u(t))$ weakly in 
$L^2(\Omega'; \R^{2\times 2}_\mathrm{sym})$.  
 We  prefer to define the limit 
here via Theorem~\ref{th:compactness_GSBD} instead of Theorem \ref{th:Vito_Chambolle} as for \EEE this type of extension
 it has been 
  shown  
   that the following properties hold   (see  
 \cite[Theorem~7.5; Proof of Theorem~3.1]{FriedrichSolombrino2018}). \EEE
\begin{theorem}
    \label{theorem:continuationtheorem}
    For every $t\in [0, 1]$, we have $u(t)\in GSBD^2(\Omega')$
     with $u(t) = g(t) $ on $\Omega' \setminus 
     \overline{\Omega}$ such that 
     $ e (u(t))\EEE\in L^\infty([0, 1]; L^2(\Omega'; 
      \R^{2\times 2}_\mathrm{sym}\EEE))$ 
     and \EEE $ e (u(t))\EEE$ is left continuous in 
     $[0, 1]\setminus I_{\infty,0}$ 
     with respect to the strong 
     $L^2(\Omega'; \R^{2\times 2}_\mathrm{sym}\EEE)$-topology. 
     Additionally, with $\Gamma$ as defined as in 
     (\ref{eq:Gammadefinition}), the following properties
      hold: 
    \begin{enumerate}[label=(\roman*)]
        \item[\rm (i)] for all $t\in [0, 1]$,
        \begin{align*}
            J_{u(t)}   \,\tilde{{\subset}} \,\EEE \Gamma(t)
        \end{align*}
        and for $\lambda_0$ as in Lemma \ref{lemma:lambda_0}
         we have 
        \begin{align*}
           \lambda_0\EEE(t)\geq 
           \mathcal{H}^{1}(\Gamma(t)).
        \end{align*}
        \item[\rm (ii)] for all $\bar{u} \in 
        GSBD^2(\Omega')$ with $\bar{u}=g(0)$ on 
        $\Omega'\setminus \overline{\Omega}$
        \begin{align*}
            \int_{\Omega}|e(u(0))|^2\,\dx + 
            \mathcal{H}^{1}(J_{u(0)})\leq 
            \int_{\Omega}|e (\bar{u})|^2\,\dx + 
            \mathcal{H}^{1}(J_{\bar{u}}). 
        \end{align*}
        \item[\rm (iii)] for all $t\in (0, 1]$
         and for all $\bar{u}\in GSBD^2(\Omega')$ 
         with $\bar{u}\EEE=g(t)$ on $\Omega' 
         \setminus \overline{\Omega}$
        \begin{align*}
            \int_{\Omega}|e (u(t))|^2
            \,\dx \leq \int_{\Omega}|e(\bar{u})|^2\,\dx+
             \mathcal{H}^{1}(J_{\bar{u}}\setminus\Gamma(t)).
        \end{align*}
    \end{enumerate}
    Finally,  
    \begin{align*}
        \mathcal{E}(t)   
        \ge  
        \mathcal{E}(0) + 
        2\int_0^t\int_{\Omega}
        e(u(s))  \colon \EEE e(\partial_t  g(s))\,\dx\,\ds,
    \end{align*}
    where 
    \begin{align*}
        \mathcal{E}(t):= \int_{\Omega}
        |e (u(t))|^2\,\dx+ \mathcal{H}^{1}(\Gamma(t)). 
    \end{align*}
\end{theorem}

We continue with a lemma concerning
 the \EEE convergence 
 for every $t\in[0, 1]$. \EEE

\begin{lemma}
    \label{lemma:convergence_everywhere}
    For every $t\in[0, 1]$ and every $j\in\N$, 
    we have 
    \begin{align}
        \label{eq:convergence_everywhere}
        e (u_n(t))\mathds{1}_{\{v_n(t)> 
        b^{j}_n(t)\}}
        \weakly
        e (u(t)) 
        \quad\emph{ weakly in }L^2(  \Omega'; \EEE 
        \R^{2\times 2}_\mathrm{sym}\EEE)  
    \end{align}
     as $n\to\infty$. \EEE
\end{lemma}
This type of convergence 
for the extension has been proven in various works, 
e.g.\ in \cite[ Lemma 5.10]{Giacomini2005} 
 for 
a.e.\ $t\in[0, 1]$, in 
\cite[ Lemma 4.7]{DuongFriedrich2026} 
for every $t\in[0, 1]$ in the $SBV$-case,
and in 
\cite[Theorem 7.5]{FriedrichSolombrino2018} 
for a.e.\ 
$t\in[0, 1]$ in the $GSBD$-case.
We just remark that the proof relies 
on  Corollary \ref{cor:weak_conv_strain_everywhere}, 
the continuity of $\lambda_0\EEE(t)$ for every $t\notin 
I_{\infty, 0}$,  and   the left continuity of $\lbrace \tau \mapsto e(u(\tau))\rbrace$ at $[0,1] \setminus I_{\infty,0}$. We  \EEE  refer the 
interested reader to the  above \EEE literature for details. 
\EEE
 It remains \EEE to prove 
Theorem \ref{theorem:griffithmin}, 
 which follows   by proceeding as in \EEE
\cite[Proof of Theorem 3.2]{Giacomini2005}.  

\begin{proof}[Proof of Theorem 
    \ref{theorem:griffithmin}]
     We split the proof into two steps. 
    \smallskip
    
    \noindent \emph{Step 1: Fracture evolution.} \EEE 
    As the function given in 
   Theorem 
    \ref{theorem:continuationtheorem} 
    satisfies every property of Definition 
    \ref{main def-lim} except for
    \EEE \eqref{energybalance}, 
    we only need to 
    prove 
    \begin{align}
        \label{equation:inequality_to_prove}
         E (u(t), \Gamma(t))\leq E(u(0), 
        \Gamma(0))+ 2\int_0^t \int_{\Omega} 
        e (u(s)) \colon \EEE e(\partial_t g(s))\,\dx\,\ds
    \end{align}
 in order \EEE     to show that $(u(t), \Gamma(t))$ is a quasi-static 
    crack evolution. 
   Recalling the shorthand $\eta_n = \eta_{\eps_n}$, \EEE we have
    \begin{align*}
        \int_{
        {\{v_n(t)>b^j_n(t)\}}} 
        (\eta_n+v_n(t)^2)|e(u_n(t))|^2\,\dx
        \leq
        \int_{\Omega} 
        (\eta_n+v_n(t)^2)|e(u_n(t))|^2\,\dx  
    \end{align*}
    for every $j, n\in\N$ and every $t\in [0, 1]$. 
    This together with 
    $ v_n(t)\to 1$ a.e.,  $\eta_n \to 0$  by \eqref{eta},   \EEE
 \eqref{equation:estimate_lambda_0}, and    \eqref{eq:convergence_everywhere}
     leads to 
    \begin{align}
        \label{eq:liminf_energy_in_proof}
        E(u(t), \Gamma(t)) \leq 
        \liminf_{n\to\infty}
        F_n(u_n(t), v_n(t))
    \end{align}
    for every $t\in[0, 1]$, where we recall 
    $ \lambda_0(t) = \lim_{n\to\infty}\lambda_n(t)$. 
    \EEE We  continue by  proving   
    \begin{align}
        \label{eq:time_zero_to_prove}
        \lim_{n\to\infty}F_n(u_n(0), v_n(0))
        =
         E(u(0), J_{u(0)}). \EEE
    \end{align}
    Due to 
    the $\Gamma$-convergence result 
    \cite[Theorem 5.1]{ChambolleCrismale2019}, 
    we can find a recovery sequence 
    $(\overline{u}_n, 
    \overline{v}_n)$ satisfying \EEE \\
    $\limsup_{n\to\infty}F_n( \overline{u}_n, 
    \overline{v}_n) \leq\EEE F(u(0))$,  with $F$ as defined in \eqref{eq:Griffith_energy}. \EEE Thus, we can use 
    the minimality 
    \eqref{eq:minimality_in_AT_theorem_zero} \EEE
    to find 
    \begin{align*}
        \liminf_{n\to\infty}
        F_n(u_n(0), v_n(0)) \EEE       
        \leq 
        \limsup_{n\to\infty}
                F_n(\overline{u}_n, \overline{v}_n)
        \EEE
        \leq  F(u(0)) = \EEE  E(u(0), J_{u(0)}). \EEE
    \end{align*}
    The previous estimate and 
     \eqref{eq:liminf_energy_in_proof}
    then   give \EEE \eqref{eq:time_zero_to_prove}. \EEE 
    For every $s\in[0, 1]$ and every $j\in\N$, we can 
    split 
    \begin{equation*}
        \begin{aligned}
            \int_{\Omega} 
            (\eta_n + v_n(s)^2
            )\, e (u_n(s))  \colon \EEE
            \partial_t e (g(s))\,\dx  
            =\,& 
            \int_{\{v_n(s)>b^j_n(s)\}}
            (\eta_n + v_n(s)^2
            )\,e (u_n(s))  \colon \EEE \partial_t e (g(s))\dx \\
            &+ 
            \int_{\{v_n(s)\leq b^j_n(s)\}}
            (\eta_n + v_n(s)^2
            )\, e (u_n(s))  \colon \EEE \partial_t e(g(s))\dx
            .\EEE
        \end{aligned}
    \end{equation*}
For the first term,  
\eqref{eq:convergence_everywhere}\EEE,
  \eqref{eta}, \EEE and $v_n\to 1$  a.e.\ 
 lead to \EEE
\begin{align*}
    \lim_{j\to\infty}\lim_{n\to\infty} 
    \int_{\{v_n(s)>b^{j}_n(s)\}}
            (\eta_n + v_n(s)^2
            )\,e (u_n(s))  \colon \EEE \partial_t e (g(s))\,\dx 
    = \int_{\Omega} e (u(s)) \colon \EEE \partial_t e (g(s))\,\dx. 
\end{align*}
 Concerning the second term,  we estimate \EEE 
\begin{align*}
    &\limsup_{j\to\infty}\limsup_{n\to\infty} 
    \EEE
    \left|
        \int_{\{v_n(s)\leq b^{j}_n(s)\}}
            (\eta_n + v_n(s)^2
            )\, e (u_n(s))  \colon  \EEE \partial_t e (g(s))\,\dx
    \right| \\
    \leq \,&
    \limsup_{j\to\infty}
    \limsup_{n\to\infty} 
    \EEE 
    C\sqrt{\eta_n + \frac{1}{2^{2j}}}
    \left(\int_{\Omega}(\eta_n+v_n(s)^2)\, 
    |e (u_n(s))|^2\,\dx 
    \right)^\frac{1}{2}\|\partial_t e (g(s))\|
    _{L^2(\Omega)} 
    \leq \lim_{j\to\infty}\frac{C}{ 2^{j}}=0,
\end{align*}
where we have used Hölder's inequality \EEE
 as well as \eqref{eq:definition_b^j_eps} for the first 
step and 
\EEE
\eqref{equation:uniform_energy_estimate} for the second one. 
Adding the two estimates  and omitting the now unnecessary limit $\lim_{j\to\infty}$ \EEE leads to 
\begin{align*}
    \lim_{n\to\infty} \int_{\Omega} 
            (\eta_n + v_n(s)^2
            )\,e (u_n(s)) \colon \partial_t e(g(s))\,\dx
    = \int_{\Omega}  e(u(s))\colon\partial_t  e(g(s))\,\dx 
\end{align*}
for every $s\in[0, 1]$. 
By dominated convergence, we 
therefore get 
\begin{align*}
    \lim_{n\to\infty}\int_0^t \int_{\Omega} 
     (\eta_n + v_n(s)^2)\, \EEE 
    e (u_n(s))\colon e(\partial_t  g(s))\,\dx\,\ds 
    = 
    \int_0^t \int_{\Omega} e (u(s))\colon e(\partial_t g(s))
    \,\dx\,\ds 
\end{align*}
for every $t\in[0, 1]$. With 
\eqref{eq:energy_balance_AT_in_theorem} and 
\eqref{eq:time_zero_to_prove}, 
we get 
\begin{align}
    \label{equation:F_n_converges_with_sum}
    \lim_{n\to\infty} F_n(u_n(t), v_n(t))
    = 
    F\EEE 
    (u(0)) + 2 \int_0^t\int_{\Omega} e(u(s))\colon
    \partial_t
     e(g(s))\,\dx\,\ds 
\end{align}
for all $t\in[0, 1]$.
 In conclusion, \EEE \eqref{equation:F_n_converges_with_sum}
and \eqref{eq:liminf_energy_in_proof} show
\eqref{equation:inequality_to_prove}. 

    \smallskip
\noindent \noindent \emph{Step 2: Convergence properties.}  \EEE  We continue with the convergence properties 
in Theorem \ref{theorem:griffithmin}.
 The energy convergence stated in 
(ii) follows from  (the integrated form of) \EEE 
\eqref{energybalance} and 
\eqref{equation:F_n_converges_with_sum}. 
For (iii), we 
can write 
\begin{align*}
    v_n(t)\,e(u_n(t)) = v_n(t)\,e(u_n(t))
    \mathds{1}_{\{v_n(t)>b^j_n(t)\}}+ 
    v_n(t)\,e(u_n(t))
    \mathds{1}_{\{v_n(t)\leq b^j_n(t)\}}
\end{align*}
for every $t\in[0, 1]$, $j\in\N$, \EEE and  repeat \EEE the 
arguments  before  leading to \EEE the proof 
of \eqref{equation:inequality_to_prove} to obtain 
$
v_n(t)\, e (u_n(t)) \weakly e (u(t))
$
weakly in $L^2(\Omega'; \R^{2\times 2}_\mathrm{sym}
\EEE)$.  
Concerning strong convergence, we first see
\begin{align}\label{eine huebsche gleichung}
    \liminf_{n\to\infty} \int_{\{
        v_n(t)>b^{j}_n(t)
    \}} (\eta_n+v_n(t)^2)\,
    |e(u_n(t))|^2\,\dx 
    \geq 
    \int_{\Omega} |e(u(t))|^2\,\dx 
\end{align}
 due to  $v_n(t)\, e (u_n(t)) \weakly e (u(t))$ \EEE 
 and 
$v_n(t)\to 1$ a.e.
\EEE Secondly, we 
use \eqref{equation:estimate_lambda_0} to obtain 
\begin{align*}
    \liminf_{n\to\infty}\lambda_n(t)\geq \H^1(\Gamma(t)). 
\end{align*}
Due to (ii),  both \EEE 
inequalities are in fact equalities, which shows (iii) 
for all $t\in[0, 1]$.  As a consequence, \EEE due to $ \lambda_0(t)=\lim_{n\to\infty}\lambda_n(t)$ and the continuity of  $\lambda_0(\cdot)$ for $t\notin I_{\infty, 0}$ we also get continuity of $\H^1(\Gamma(\cdot))$ for $ t\notin I_{\infty, 0}$. \EEE

Lastly, we need to prove (i). 
    For that matter,   we first consider the case $t\in I_{\infty, 0}$. By \eqref{eq:structure_first_truncation} we find 
$u_n(t) \to u(t)$ in measure on $\Omega' \setminus B^\infty_{u(t)}$. As $\partial^* B^\infty_{u(t)} \subset J_{u(t)} \subset \Gamma(t)$ by the definition before \eqref{eq:gsbd_set_convergence} and by \eqref{eq:Gammadefinition}, we deduce from the definition of $G(t)$ that $\mathcal{L}^2(G(t) \cap B^\infty_{u(t)}) = 0$. This shows the statement in the case   $t\in I_{\infty, 0}$. 

 We now move to the case     $t\notin I_{\infty, 0}$. \EEE   We apply Theorem \ref{th:compactness_GSBD} to
    the sequence 
    $ u_n(t)\mathds{1}_{\{ v_n(t)>b^1_n(t)\}}$
    to find 
    modifications $(y_n(t))_n$ and a function \EEE
    $\hat{u}(t) \in GSBD^2(\Omega')$  such that 
    $ y_n(t) \EEE \to \hat{u}(t)$ 
     in measure on $\Omega'$, and \EEE    
    $
    e(u_n(t)\mathds{1}_{\{v_n(t)> b^1_n(t)\}})
        \weakly  
        e(\hat{u}(t))$ 
        weakly in $L^2(\Omega'; 
        \R^{2\times 2}_\mathrm{sym})
        $ 
    \EEE along a not relabeled 
    subsequence depending on $t$.
    Note that $\hat{u}(t) = g(t)$ 
    a.e.\ \EEE on 
    $\Omega' \setminus \overline{\Omega}$. 
    Additionally, we can repeat the reasoning in 
    Lemma \ref{lemma:lambda_0} \EEE 
    to obtain $\H^1(\Gamma(\tau)\cup 
    J_{\hat{u}(t)})\leq \liminf_{n\to\infty}
    \lambda_n(\tau) $ for every $\tau\in I_{\infty, 0}$ 
    with $\tau> t$. This together with (iii) and
    the continuity of $\H^1(\Gamma(\cdot))$ at $t$ (see above) leads to 
    $J_{\hat{u}} \,\tilde{\subset}\, \Gamma(t)$. 
     
    It now \EEE  
suffices to show that $u(t)= \hat{u}(t)$ on $G(t)$ 
as then the statement follows from Urysohn's principle. 
To see this, we observe that by Lemma 
\ref{lemma:convergence_everywhere}
we have  $e (u_n(t))\mathds{1}_{\{v_n(t)>b^1_n(t)\}}
 \rightharpoonup e(u(t))$ 
weakly in $L^2( \Omega'; \EEE  \R^{2 \times 2}_{\rm sym}\EEE)$ which \EEE along with 
 $
    e(u_n(t)\mathds{1}_{\{v_n(t)> b^1_n(t)\}})
        \weakly  
        e(\hat{u}(t))$ 
        weakly in $L^2(\Omega', 
        \R^{2\times 2}_\mathrm{sym})
        $ \EEE
shows that $ e(u(t)) = e(\hat{u}(t))$ on 
$\Omega'$. This yields that $u(t) - \hat{u}(t)$
 is a piecewise  rigid \EEE function whose jump set 
 is contained in   $\Gamma(t)$   since $J_u \cup   J_{\hat{u}} \,\tilde{\subset}\, \Gamma(t)$. 
As $u(t) - \hat{u}(t) = 0$    on 
 $\Omega' \setminus \overline{\Omega}$, 
 we get $u(t) - \hat{u}(t) = 0$    on $G(t)$ 
 by the definition
  of $G(t)$, see 
  \cite[Proof of Theorem 2.2, Step 2]
  {FriedrichSteinkeStinson2025} for the 
  precise argument.  This concludes the proof.  \EEE 
\end{proof}

 We close this section by briefly describing the adaptations in the $SBD$-case.

\begin{proof}[Proof of Theorem \ref{sbdcase}(ii)]
First, the application of Theorem \ref{th:Vito_Chambolle} 
in  Lemma \ref{lem:all_truncations} and the application 
of Theorem \ref{th:compactness_GSBD} in Theorem 
\ref{theorem:continuationtheorem} and in the proof of 
Theorem \ref{theorem:griffithmin} can simply be replaced 
by the $SBD$-compactness result in Theorem 
\ref{th:compactness_GSBD_dal_Maso}. Instead of using 
 Corollary \ref{cor:liminf_multiple_functions_GSBD} 
 in the proof of Lemma \ref{lemma:lambda_0}, we can 
 resort to the  standard \EEE lower semicontinuity 
 results 
 proved in \cite{Iurlano2014,ChambolleCrismale2019}. \EEE
\end{proof}

 \EEE

\section{The stability result}
\label{sec:stability_result}
In this section we address the proof of Proposition 
\ref{lemma:stability_of_limit} and Corollary \ref{cor:weak_conv_strain_everywhere}.   The key technique is 
a \textit{jump set transfer} in the spirit of 
\cite{FrancfortLarsen2003, FriedrichSolombrino2018, 
Giacomini2005}.  For $Z \subset \Omega'$, we \EEE  introduce  
\begin{align*}
    \EEE\mathsf{M}\EEE_n(v, Z)=
    \frac{\varepsilon_n}{2}\int_{Z} 
    |\nabla v|^2\,\dx + \frac{1}{2\varepsilon_n}\int_Z 
    (1-v)^2\,\dx
\end{align*}
as a notation for a localized version of 
the Modica-Mortola-type energy, and \EEE for brevity \EEE we  set  $\mathsf{M}_n(v):= \mathsf{M}_n(v, \Omega')$.
\EEE The goal is to show the following result.

\begin{proposition}\label{importantpor}
For all  $ t\in I_{\infty, 0}$ and  for all $\psi\in GSBD^2(\Omega')$ with $\psi=g(t)$ on  
    $\EEE\Omega'\setminus\overline{\Omega}$  it holds that 
\begin{align}\label{simplerpro}
  \limsup_{n\to\infty}
        \int_{\Omega}
        (\eta_n+v_n(t)^2)|e(u_n(t))|^2  \, \dx
               \leq 
        \int_\Omega |e(\psi)|^2\,\dx 
        + 
        \H^1(J_\psi\setminus \Gamma(t)).  
        \end{align}
        \end{proposition}
The desired statements readily follow herefrom.

\begin{proof}[Proof of Proposition \ref{lemma:stability_of_limit}]
We use  
\begin{align}
    \label{eq:lsc_u(t)}
    \int_{\Omega} |e(u(t))|^2 \, \dx  
    \leq \liminf_{n\to\infty}    \int_{\Omega}
    (\eta_n+v_n^2  (t) \EEE ) |e(u_n(t))|^2\,\dx
\end{align}
by \eqref{eq:structure_first_truncation} (see    \eqref{eine huebsche gleichung} for the same argument), \EEE 
    which together with \eqref{simplerpro} shows 
    Proposition \ref{lemma:stability_of_limit}. \EEE
\end{proof}        
\begin{proof}[Proof of Corollary \ref{cor:weak_conv_strain_everywhere}]
Applying 
Proposition \ref{importantpor} \EEE
for $\psi = u(t) \in  GSBD^2 \EEE (\Omega')$, we get 
$${\liminf_{n\to\infty}
    \int_{\Omega  \setminus B^\infty_{u(t)}}
(\eta_n+v_n(t)^2)|e(u_n(t))|^2  \, \dx   +   \limsup_{n\to\infty}  \int_{B^\infty_{u(t)}}
(\eta_n+v_n(t)^2)|e(u_n(t))|^2  \, \dx \le 
 \int_{\Omega} \EEE |e(u(t))|^2 \, \dx, } $$
  where we also employed \eqref{eq:Gammadefinition}. \EEE 
This along with 
  \eqref{eq:lsc_u(t)}  (applied on $\Omega \setminus B^\infty_{u(t)}$) \EEE  and  the fact that  $u(t)$  is constant \EEE on $B^\infty_{u(t)}$
 shows 
\begin{align}
\label{eq:e_to_zero_in_bad_set}
 \lim_{n\to\infty}  \int_{B^\infty_{u(t)}}
(\eta_n+v_n(t)^2)|e(u_n(t))|^2  \, \dx = 0.   
\end{align}
As 
$$\int_{B^\infty_{u(t)} \cap \{
            v_n( s \EEE )>b^j_n(s)
        \}} |e(u_n(t))|^2  \, \dx   \le C \int_{B^\infty_{u(t)}}
        (\eta_n+v_n(t)^2)|e(u_n(t))|^2  \, \dx  $$
holds for $C>0$ depending only on $j$, 
\eqref{eq:e_to_zero_in_bad_set}  along with \eqref{eq:structure_first_truncation} shows the statement. \EEE  
\end{proof}        
    \EEE We first discuss the reduction of 
    Proposition \ref{importantpor} \EEE 
    to a simpler problem. \EEE 
\medskip    
    
\paragraph{\textbf{Reduction to
 a \EEE dense subset}} 
We start by observing that it suffices to 
prove the statement for functions $ \psi$   
\EEE with more regularity, employing a suitable 
density argument. Let 
$\mathcal{W}(\Omega')\subset  SBV^2(\Omega'; \EEE \R^2 \EEE )$
 be the set of functions $ \EEE \Phi \EEE$ with closed
  jump set $J_{ \Phi}$, which is included in a finite
   union of closed and connected pieces of 
   $C^1$-curves, \EEE and with 
   ${ \Phi}\in   W^{1, \infty}\EEE( 
   \Omega' \EEE \setminus J_\Phi; 
   \R^2)\EEE$.   
    For each ${ \Phi} \in GSBD^{2}(\Omega')$ with 
    ${ \Phi} = g(t)$ on $\Omega'\setminus 
    \overline{\Omega}$,  by 
    \cite[Theorem 3.2]{FriedrichSteinkeStinson2025} \EEE
    we can choose a sequence 
    $({ \Phi}_k)_k \subset\mathcal{W}(\Omega') $ 
    with   ${\Phi}_k = g(t)$  on \EEE 
     $\Omega'  \setminus \overline{\Omega}$  
      such that 
    \begin{equation}\begin{aligned}
            \label{eq:density}
            &{ \Phi}_k\to \Phi\EEE 
            \text{ in measure on }
            \Omega',  \\
            & e({ \Phi}_k)\to e ({ \Phi}) 
            \text{ strongly in }
            L^2(\Omega'; \R^{2\times 2}_\mathrm{sym}), \\
            & \limsup_{k\to\infty} 
            \mathcal{H}^{1}(J_{{ \Phi}_k}
            \triangle J_{ \Phi})=0.
    \end{aligned}
    \end{equation}
 \EEE Based on this result,  it clearly  suffices to show \eqref{simplerpro}   for   $\psi  \in \mathcal{W}(\Omega')$ with $\psi = g(t)$ on $\Omega'\setminus      \overline{\Omega}$.

 \medskip

\EEE \paragraph{\textbf{Reduction to a single jump set}} \EEE  The main \EEE ingredient \EEE for the proof then   consists in   the 
following intermediate lemma, \EEE where 
$\Gamma(t)$ is replaced by a single  jump set 
and  we \EEE ask for the 
existence of a recovery sequence.  
\begin{lemma}
    \label{lem:intermediate_lemma}
    For $ t\in I_{\infty, 0}$, 
    $\tau\in I^t_{\infty, 0}$, and \EEE 
    $\psi\in \mathcal{W}(\Omega')$ with 
    $\psi=g(t)$ on 
    $\Omega'\setminus \overline{\Omega}$ we find a sequence of functions 
$({ \psi}_n, w_n)\in H^1(\Omega';  \R^2 \EEE )\times 
 H^1(\Omega';  [0,1] \EEE )\EEE$   with  $\psi_n = g(t)$ on $\Omega' \setminus \overline{\Omega}$ and    $w_n\leq v_n(t)$ \EEE
satisfying  
\begin{align*}
  \limsup_{n\to\infty}  \int_{\Omega} \EEE 
    (\eta_n+w_n^2)\,|e({ \psi}_n)|^2\dx \EEE + \big(  \mathsf{M}_n(w_n) -  \mathsf{M}_n(v_n(t))  \big)    \le  \int_{\Omega}  |e({ \psi})|^2\,\dx + \H^1(J_{{ \psi}}\setminus  J_{u(\tau)}).
    \end{align*}    
 \end{lemma}
\EEE Once Lemma \ref{lem:intermediate_lemma} is proved, 
the proof of 
\eqref{simplerpro} \EEE follows. In fact, \EEE it is  
straightforward to extend Lemma~\ref{lem:intermediate_lemma} 
to finitely many time steps, i.e., 
\begin{align*}
  \limsup_{n\to\infty}  \int_{\Omega}\EEE 
    (\eta_n+w_n^2)\,|e({ \psi}_n)|^2\dx \EEE + \big(  \mathsf{M}_n(w_n) -  \mathsf{M}_n(v_n(t))  \big)  
    \leq \int_{\Omega} |e(\psi)|^2\,\dx 
    + 
    \H^1\left(J_{\psi}\setminus 
    \bigcup_{k=1}^l   J_{u(\tau_k)} \EEE \right)
\end{align*}
for  $\tau_1, \dots, \tau_l\in I_{\infty, 0}^t $, \EEE see 
\cite[Theorem 2.8]{FrancfortLarsen2003} for details.   \EEE 
We then get 
\begin{align*}
  \limsup_{n\to\infty}  \int_{\Omega} \EEE 
    (\eta_n+w_n^2)\,|e({ \psi}_n)|^2\dx \EEE + \big(  \mathsf{M}_n(w_n) -  \mathsf{M}_n(v_n(t))  \big)    \leq \int_{\Omega} |e(\psi)|^2\,\dx 
    + 
    \H^1(J_{\psi}\setminus 
   \EEE  \Gamma \EEE (t)) 
\end{align*}
by exhausting $ \EEE \Gamma \EEE (t)$. 
Since \EEE  $({ \psi}_n, w_n)$
 is admissible for the 
problem \eqref{eq:global_stability_AT_in_th},  
 $F_n (u_n(t), v_n(t)) \le ~ F_n({ \psi}_n, w_n)$   holds \EEE and thus  
estimating further leads to
\begin{align*}
 \limsup_{n\to\infty}    \int_{\Omega}
    (\eta_n+v_n^2) |e(u_n(t))|^2\,\dx    \leq      \limsup_{n\to\infty} \big( F_n({ \psi}_n, w_n) -  \mathsf{M}_n(v_n(t)) \big)
    \leq 
    \int_{\Omega}|e({ \psi})|^2  \, \EEE \dx \EEE  + 
    \H^1(J_{{ \psi}}\setminus
    \EEE \Gamma(t)). \EEE  
\end{align*}
 \EEE The rest of the section is 
  therefore \EEE 
 devoted to the proof of Lemma \ref{lem:intermediate_lemma}. \EEE

\medskip
\EEE \paragraph{\textbf{Auxiliary function}} \EEE To prove Lemma \ref{lem:intermediate_lemma},   let \EEE
$t\in I_{\infty, 0}$, $\tau\in I^t_{\infty, 0}$,  and      $\psi\in \mathcal{W}(\Omega')$ with 
    $\psi=g(t)$ on 
    $\Omega'\setminus \overline{\Omega}$. We    \EEE   
consider $j_1>j_2+1, j_2> j_3 + 1 >1$. Then we define 
(with abuse of notation) 
\begin{align}
    \label{eq:definition_level_sets_b_j_n}
    b^0_n:= b^{ j_1+8}_n(t), \quad     b^1_n:= b^{j_1}_n(t), 
    \quad 
    b^2_n:= b^{j_2}_n(t), 
    \quad 
    b^3_n:= b^{ j_3}_n(t).
\end{align} 
For brevity, we  \EEE omit \EEE $t$ in \EEE the \EEE notation 
as it is fixed \EEE throughout the proof. 
We consider the function 
\begin{align}
    \label{eq:definition_z_n}
    \hat{z}_n \EEE := u_n(\tau)  \mathds{1}_{\{v_n > 
    b^0_n\}}. \EEE
\end{align}
Note that by definition,  by the Federer–Vol’pert theorem,  and   by \EEE \eqref{equation:estimate_boundary_level_set} \EEE we have   
 $ J_{\hat{z}_n}  \, \tilde{\subset} \, \EEE \{v_n=\EEE b^0_n\EEE\}$, \EEE where we recall that $v_n$ always denotes the precise representative. \EEE  For \EEE the construction of $(\psi_n)_n$, 
the idea is  \EEE to transfer the jump set of 
$\psi$ onto the one of $ \hat{z}_n$.

  Our \EEE
goal is to apply the jump transfer of \cite{FriedrichSolombrino2018} on  $\hat{z}_n$. \EEE For this, it is essential to guarantee that $ \hat{z}_n \EEE$ converges in measure which  in general \EEE can only be achieved after a modification.  (This technicality can be omitted in the $SBD$-case.) \EEE More precisely, by using Theorem~\ref{th:compactness_GSBD}   we can find a modification of $\hat{z}_n$, denoted by ${z}_n$, such that $ {z}_n \EEE $ converges in measure to $z \in GSBD^2(\Omega')$ as $n \to \infty$ and 
\begin{align}\label{allesz}
 \lim_{n\to\infty} \Vert e(\hat{z}_n)-e(z_n) \Vert_{L^2(\Omega')} = 0,\EEE\quad  \quad \lim_{n \to \infty}  \mathcal{H}^1(J_{{z}_n} \setminus J_{\hat{z}_n})  \EEE = 0, \quad  \quad J_z  \, \tilde{\supset} \, \EEE J_{u(\tau)},
\end{align}
 where for the third property we used Remark~\ref{remark-compactness}.

\medskip

\paragraph{\textbf{Besicovitch covering}} 
 We fix  $\theta \in (0,\frac{1}{2})$. \EEE 
\EEE Following the methods
in \cite[Section 2]{FrancfortLarsen2003}, 
we   introduce a \EEE  Besicovitch 
covering of the jump set of $z$. 
We can choose a subset 
 $G_j\subset J_z$ like in 
 \cite[Equation (2.2)]{FrancfortLarsen2003},  
 consisting of the points with jump height larger
  than $1/j$, \EEE such that 
\begin{align}
    \label{eq:GohneGj}
    \H^{1}(J_z\setminus G_j)\leq \theta^2. \EEE
\end{align}
For every $x\in  J_\psi \EEE$, 
we consider closed squares $Q_r(x)$ 
with sidelength $2r$ and  two faces normal
 to the unit normal vector $\nu_\psi(x)$ at 
 $J_\psi$.    For $r$ 
 sufficiently small \EEE it holds that \EEE
\begin{equation}
    \begin{aligned}
        \label{eq:globalestimateJucapQrinGphijwithoutJu}
         \H^{1}\big((J_z \triangle J_\psi)\cap Q_r(x)) &\leq \theta r \text{ for }\H^{1}\text{-a.e.\ }
     x\in J_\psi\cap J_z, \\
\H^{1}(J_z\cap Q_r(x)) &\leq \theta r \text{ for }\H^{1}\text{-a.e.\ }
     x\in J_\psi\setminus J_z, 
    \end{aligned}
\end{equation}
 where  we use that  $J_z$ has 
 $\mathcal{H}^{1}$-density 
  zero  $\H^{1}$-a.e.\ \EEE 
  in $J_\psi\setminus J_z$. Since $J_\psi$ 
  is contained in a finite union of closed 
  $C^1$-curves, for  $\H^{1}$-a.e.\ 
  \EEE $x\in J_\psi$ we can choose the   above squares
   \EEE such that, possibly upon  passing 
   \EEE to a smaller $r$,  we have \EEE
\begin{align}
    \label{eq:propertiesforcubesforu}
 \EEE &  2r (1-\theta) \EEE \leq    \H^{1} (J_\psi\cap Q_r(x)) \EEE \le   2r (1+\theta), \EEE \\
    \label{eq:continuityofnormal}
   & J_\psi\cap Q_{ r}(x)\subset \{y \in  
    \R^2 \colon \, \EEE |(y-x)\cdot 
    \nu_\psi(x)|\leq\theta r\},\\
  & \EEE  \text{If $x \in \Omega$,  then $Q_{ r}(x) \subset \Omega$. If $x \in \partial \Omega$,  then $Q_{ r}(x) \cap \partial \Omega \subset \{y \in  
    \R^2 \colon \, \EEE |(y-x)\cdot 
    \nu_\Omega(x)|\leq\theta r/2\}  $.}     
    \label{eq:continuityofnormal-new} \EEE
\end{align}
\EEE For the last property, we also used 
that $\partial \Omega$ is    Lipschitz, \EEE 
with 
corresponding normal $\nu_\Omega$ (which is well-defined a.e.).  \EEE 
With this construction, we obtain a fine cover of 
$\Xi:= (G_j\cap J_\psi)\cup (J_\psi\setminus J_z)$, 
to which we can apply the Besicovitch covering theorem 
with respect to the Radon measure 
$\L^2+ \H^{1}|_{J_\psi} \EEE $.  We \EEE  can therefore find a finite and disjoint 
subcollection 
of $I_\theta\in\N$ many squares \EEE
$\mathcal{Q}:= (Q_{r_i}(x_i))^{I_\theta}_{i=1}$, 
or short $(Q_i)_i$, such that the squares satisfy 
the above conditions, as well as 
\begin{align}
    \label{eq:propertiesforcubes}
    \L^2\left( {\bigcup}_{Q_{i}\in 
\mathcal{Q}}Q_i\EEE\right)
    \leq  \theta^2, \EEE \quad 
    \H^{1}\left(\Xi\setminus 
    {\bigcup}_{Q_i\in 
\mathcal{Q}}Q_i\EEE\right)\leq 
   \theta^2. \EEE  
\end{align}
We use   
\eqref{eq:GohneGj} and \eqref{eq:propertiesforcubes}  
to obtain
\begin{align}
        \label{eq:propertiesbesicovitchcovering}
     \H^{1}\left(J_\psi\setminus 
    {\bigcup}_{Q_i\in \mathcal{Q}}Q_i\EEE\right)\leq 2 \EEE \theta^2. \EEE 
\end{align}
Without further notice, we will 
\EEE frequently use the fact that the 
 squares \EEE are pairwise disjoint.
  By $\mathcal{Q}_{\text{good}}\subset \mathcal{Q}$
   we denote the collection of squares 
   \EEE $Q_i$ with $x_i\in J_\psi\setminus J_z$. All squares  $Q_i \in \mathcal{Q} \setminus \mathcal{Q}_{\rm good}$ with 
\begin{align}\label{def:acc}
\liminf_{n \to \infty} \mathcal{H}^1\big(J_{z_n} \cap Q_i \big) > \theta^{-1} r_i 
\end{align}
   are denoted by $\mathcal{Q}_{\rm acc}$. We use this notation since in such squares the jump \emph{accumulates}. Eventually, we let $\mathcal{Q}_{\rm bad} := \mathcal{Q} \setminus (\mathcal{Q}_{\rm good} \cup \mathcal{Q}_{\rm acc} ) $.   

We  \EEE let \EEE  $H_i(s):= \{y\in Q_{i}: (y-x_i)\cdot 
\nu_\psi(x_i)=  s \EEE \}$  for $s \in \R$. \EEE 
We further denote the intersection points of $H_i(0)$ 
with $\partial Q_i$ \EEE by \EEE
$v_i^1$ and $v_i^2$, \EEE and \EEE define  $V_i^j := 
 \bigcup_{\lambda\in [-\theta, \theta]}\EEE
v_i^j + \lambda r_i \nu_\psi(x_i) $ 
for $j\in\{1, 2\}$ and $V_i := 
V_i^1\cup V_i^2$.  By construction, 
particularly by \eqref{eq:propertiesforcubesforu}, \EEE 
we have 
\begin{align}
    \label{eq:estimate_V_i}
   \EEE  \sum\nolimits_{i=1}^{I_\theta} \EEE \H^1(V_i)\leq  C\theta
\end{align}
for $C$  depending on $\psi$, but \EEE independent of $n$.

\medskip
 
\paragraph{\textbf{Good squares}} 
On the good squares,  
by \eqref{eq:globalestimateJucapQrinGphijwithoutJu}--\eqref{eq:propertiesforcubesforu} 
 we get \EEE 
\begin{align}
    \label{eq:goodcubesestimate}
{\sum}_{ Q_i \EEE  \in 
    \mathcal{Q}_\text{good}}\EEE\mathcal{H}^{1}
    (J_z\cap Q_i)\leq \theta \mathcal{H}^{1}
    (J_\psi)\leq C\theta. 
\end{align}
Inside of the good squares, \EEE our goal is to \EEE  apply the 
construction of recovery sequences used in 
\cite{Focardi2001}, which requires us to straighten 
the jump set. We follow the 
procedure in \cite[\EEE (5.14)--(5.15)\EEE]
{FriedrichSeutter2025}: based on property \eqref{eq:continuityofnormal}, we can use a reflection argument \EEE to obtain a function 
$\phi\in   W^{1, \infty}\EEE(\Omega'\setminus J_\phi; \EEE \R^2 \EEE )$ with 
$\phi = \psi $ in $ \Omega\setminus {\bigcup}_{ Q_i    \in 
    \mathcal{Q}_\text{good}} Q_i$ and 
$ J_\phi \cap \EEE \overline{Q_i}  \EEE \subset  V_i 
 \cup H_i(s_i)$ \EEE for some 
 $ s_i \EEE \in (-\theta r_i, \theta r_i)$ 
 in each square
$ Q_i\in \mathcal{Q}_\mathrm{good}$. 
Additionally, \EEE by \eqref{eq:propertiesforcubesforu} 
and  the first property in \eqref{eq:propertiesforcubes},  \EEE
$   \phi \EEE $ satisfies 
\begin{align}
    \label{eq:e(phi)}
  \EEE  \int_{\Omega'} \EEE |e(\phi)|^2\,\dx \leq 
   \EEE  \int_{\Omega'} \EEE |e(\psi)|^2\,\dx + C\theta
\end{align}  
and 
\begin{align}
    \label{eq:J(phi)}
    \H^1(J_\phi)\leq 
    \H^1(J_\psi) + C\theta, 
\end{align}
where $C$ depends on $\psi$. \EEE Note that  we can also ensure that 
\begin{align}\label{boundarygoodc}
\phi = g(t) \quad \text{ on } 
\Omega' \setminus \overline{\Omega}.
\end{align}
To see this,
a careful construction  for $x_i \in \partial \Omega$ is 
required   taking \EEE  \eqref{eq:continuityofnormal-new} into account. \EEE 
For a  proper  choice of  $ s_i\EEE$ we can ensure that  
$H_i( s_i\EEE) \cap Q_i \subset \Omega$.  
Then, on the connected component of 
$Q_i \setminus H_i( s_i\EEE)$ intersecting 
$\Omega' \setminus \overline{\Omega}$, we simply set 
$\phi = g(t)$ instead of using a reflection. \EEE   

 \medskip

\paragraph{\textbf{Accumulation squares}}  
Concerning the squares in $\mathcal{Q}_{\rm acc}$, we find by  \eqref{equation:estimate_boundary_level_set},   \eqref{eq:definition_z_n},  \eqref{allesz},  \eqref{eq:globalestimateJucapQrinGphijwithoutJu},  \EEE
\eqref{eq:propertiesforcubesforu}, and  \eqref{def:acc}
\begin{align}\label{accusquare}
\sum_{Q_i \in \mathcal{Q}_{\rm acc}} 
\mathcal{H}^1(J_z \cap Q_i) \le  
\sum_{Q_i \in \mathcal{Q}_{\rm acc}} 
2(1+ 2\EEE \theta)r_i \le   \liminf_{n \to \infty} \EEE  2(1+ 2 \EEE \theta)\theta 
\mathcal{H}^1(J_{z_n})  \le C\theta
\end{align}
 for $C$ also depending on $j_1$. \EEE  Thus, \EEE the jump inside of the accumulation squares 
can  essentially be neglected.

\medskip
 
\paragraph{\textbf{Bad squares}} 
We denote the rectangle enclosed by 
$H_i(\theta r_i) $ and $H_i(-\theta r_i)$ by 
$ R_{i}$.  Additionally, we let $D^+_i$ and 
$D^-_i$ be the two connected components of 
$Q_i\setminus R_i$. \EEE Recalling \eqref{allesz} and the fact that $( {z}_n \EEE )_{n}$ converges in measure,  
\cite[Proof of Theorem 5.1]{FriedrichSolombrino2018} (for $\theta^2$ in place of $\theta$)
 \EEE shows the existence of a continuous curve $ \Gamma^n_i$ for 
 each bad square $Q_i$ and every $n\in\N$ such that 
$\Gamma^n_i \subset R_i$, 
$\Gamma^n_i$ separates $Q_i$, 
\EEE and   
\begin{align}
    \label{equation:intermediate_theta}
 \sum_{Q_i \in \mathcal{Q}_{\rm bad}} \EEE \H^1(\Gamma^n_i\setminus  J_{{z}_n} \EEE )
    \leq C\theta^2.
\end{align}
In this context, we say that 
a curve $\Gamma$  \textit{separates} \EEE the square $Q_i$ if 
  $Q_i\setminus\Gamma$ consists of two 
connected components and $ D^+_i$ and $D^-_i$ are contained in different ones. Here, we note that the construction in \cite[Proof of Theorem~ 5.1]{FriedrichSolombrino2018}  is applicable due to the definition of the bad squares below \eqref{def:acc}, see also \cite[(48)]{FriedrichSolombrino2018}. We also note that the construction in \cite{FriedrichSolombrino2018} (or  \cite{FrancfortLarsen2003}) does not state explicitly that $\Gamma^n_i$ is a continuous curve that separates, but it can always be chosen in that way, as explained in \cite[below (5.17)]{FriedrichSeutter2025}. \EEE From this argument one can also deduce that $\Gamma^n_i \subset \Omega$  (which is only nontrivial in the case that $x_i \in \partial \Omega$). 

\begin{center}
    \begin{figure}
    \includegraphics{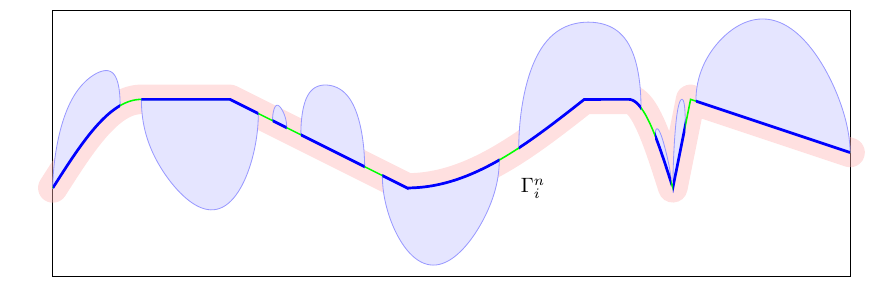}
    \caption{ $R_i$  \EEE with the separating curve $\Gamma^n_i$. The blue parts of the curve correspond to $\Gamma^n_i\cap \{v_n=b^0_n\}$, whereas the green parts represent $\Gamma^n_i\setminus \{v_n=b^0_n\}$. The areas shaded in blue are $\{v_n\leq b^0_n\}$ and the set shaded in red is $U_{\varepsilon_n\theta/2}\EEE(\Gamma^n_i)$.}
    \label{fig:possible_Q_i}
    \end{figure}
\end{center}

\EEE Now, the fact that $\limsup_{n \to \infty}  \mathcal{H}^1(J_{{z}_n} \setminus J_{\hat{z}_n}) \EEE = 0$,   
\eqref{eq:definition_z_n}, \eqref{equation:estimate_boundary_level_set},  and 
\eqref{equation:intermediate_theta} \EEE  imply that, for $n$ sufficiently large, \EEE 
\begin{align}
    \label{equation:Francfort_Larsen_estimate_theta}
  \sum_{Q_i\in \mathcal{Q}_\mathrm{bad}}\EEE\H^1(\Gamma^n_i\setminus \{v_n=\EEE b^0_n \EEE \})
    \leq  \sum_{Q_i\in \mathcal{Q}_\mathrm{bad}}\EEE\H^1(\Gamma^n_i\setminus  J_{\hat{z}_n} \EEE )  
    \leq C\theta^2.
\end{align}
We refer to  Figure \ref{fig:possible_Q_i}  for a  \EEE  sketch of a possible separating curve $\Gamma^n_i$, where for the sake of  simplicity \EEE we only included $R_i$ instead of the entire square $Q_i$.  

   For $A \subset \R^2$, by $ U_r(A):= 
     \{x\in \R^2\colon \,  \dist(x, A)\leq 
     r\}$ we denote the $r$-neighborhood of $A$.  \EEE 
The next lemma will be key to our construction.
\begin{lemma}
    \label{lem:new_construction}
    There exists a function $\tilde{v}_n\leq 
     v_n\EEE$ such that,  
    for every  $Q_i \in \mathcal{Q}_{\rm bad}$, we have 
    $ U_{\varepsilon_n\theta/2}\EEE(\Gamma^n_i)\subset 
    \{\tilde{v}_n\leq  b^1_n \EEE \}$  and \EEE  $\tilde{v}_n$ satisfies
    \begin{align}
        \label{eq:estimate_M_n_tilde_v}
        \mathsf{M}_n(\tilde{v}_n)-
        \mathsf{M}_n(v_n)\leq \frac{C}{|\ln\theta|}, 
    \end{align} 
    where $C>0$ depends \EEE only on $j_1$.  \EEE 
\end{lemma}
Similarly as the set $\Gamma^n_i \setminus J_{z_n}$ can be understood as the set which `fills the holes' of $J_{z_n}$, we can understand the set $\{\tilde{v}_n\leq   b^1_n  \EEE \} \setminus \{ {v}_n\leq  b^0_n  \}$ as a set which `fills holes' in $\{ {v}_n\leq  b^0_n  \}$ in the sense that $\{\tilde{v}_n\leq   b^1_n  \EEE \}$ contains a whole neighborhood of the separating curve $\Gamma^n_i$.   In Figure \ref{fig:possible_Q_i} this would  correspond to \EEE  the parts of $ U_{\varepsilon_n\theta/2}\EEE(\Gamma^n_i)$ (shaded in red) not intersecting the parts   filled in  light \EEE  blue.    The proof of the lemma will be deferred to the next   section.  
Given $ \tilde{v}_n$, we apply  
\cite[Lemma 6.2]{Giacomini2005} which we slightly reformulate for our purposes. 
  \EEE For this, \EEE we recall the notation given in 
\eqref{eq:definition_level_sets_b_j_n}. 
\begin{lemma}
    \label{lem:Giacomini_lemma_to_new_v}  
    Suppose that 
    $k_n:=  {b^3_n}/{b^2_n} > 1$ 
    and let $k, b$ be such that 
    $1< k\leq k_n, b^3_n\leq b$ 
    for all $n$.
    Then, setting  
    \begin{align*}
        \tilde{w}_n(y):=
        \begin{cases}
            \frac{k_n}{k_n-1}
            (\tilde{v}_n-b^3_n)+b^3_n,
             &  
             y\in \{b^2_n\leq \tilde{v}_n\leq 
             b^3_n\}, \\
            0, & y\in
            \{\tilde{v}_n\leq b^2_n\}, \\
            \tilde{v}_n, &y\in 
            \{\tilde{v}_n\geq b^3_n\},
        \end{cases}
    \end{align*}
    we have that $\tilde{w}_n\in H^1(\Omega')$ with 
    $0\leq \tilde{w}_n\leq \tilde{v}_n \leq v_n$ in $\Omega'$ and 
    \begin{align}
        \label{eq:MM(w_n)-MM(v_n)}
        \limsup_{\EEE n\to\infty} 
        \big( \mathsf{M}\EEE_n(\tilde{w}_n)-
         \mathsf{M}\EEE_n( \tilde{v}_n \EEE )\big)\leq 
        \frac{2C_1 k}{(k-1)^2}+\frac{C_1}{(k-1)(1-b)^2}
        +\frac{C_1b}{(1-b)^2}. 
    \end{align}
    Moreover, there exists 
    a cut-off function $\tilde{\varphi}_n\in H^1(\Omega')$ 
    with $\tilde{\varphi}_n=0$ in $\{  \tilde{v}_n\EEE\leq b^1_n\}$  and \EEE $ 
    \tilde{\varphi}_n=1$ on $\{  \tilde{v}_n\EEE\geq b^2_n\}$ 
    such that 
    \begin{align}
        \label{eq:energy_varphi}
      \EEE\lim_{n\to \infty} \EEE \eta_n\int_{\Omega'} 
        |\nabla \tilde{\varphi}_n|^2\,  \dx \EEE = 0.
    \end{align}
\end{lemma}
\begin{proof}
    The proof of \eqref{eq:MM(w_n)-MM(v_n)} is exactly 
    the same as the proof \EEE of \EEE \cite[(6.11)]{Giacomini2005}
    and will therefore be omitted here. The proof 
    of \eqref{eq:energy_varphi} is a slight modification 
    of \cite[(6.12)]{Giacomini2005}. \EEE  We note  that, due to \EEE $j_1>j_2+1$, 
    there exists $l>0$ such that $0<l\leq b^2_n-b^1_n$ 
    for all $n$.  We set 
    \begin{align*}
        \tilde{\varphi}_n(y):= 
        \begin{cases}
            0, & y\in \{\tilde{v}_n \le  b^1_n\}, \\
            \frac{1}{b^2_n-b^1_n}(  \tilde{v}_n\EEE(y)-b^1_n), 
            & y\in \{b^1_n<  \tilde{v}_n 
            < b^2_n\}, \\
            1, & y\in \{b^2_n \le  \tilde{v}_n\}.
        \end{cases}
    \end{align*} 
    By construction we get $\tilde{\varphi}_n\in H^1(\Omega')$, 
    $\tilde{\varphi}_n= 0$ in $ \{\tilde{v}_n\leq b^1_n\}$, and 
    $ \tilde{\varphi}_n=1$ in $ \{b^2_n\leq \tilde{v}_n\}$.  
       Therefore, we can estimate 
    \begin{align*}
        &\eta_n\int_{\Omega'}|\nabla \tilde{\varphi}_n|^2\,\dx 
        = 
        \eta_n \int_{\{b^1_n\leq  \tilde{v}_n 
            \leq  b^2_n\}} 
            \frac{1}{(b^2_n-b^1_n)^2}|\nabla  \tilde{v}_n\EEE|^2\,\dx 
         \leq \EEE
        \frac{2\eta_n}{\varepsilon_n  l^2\EEE}
        \frac{\varepsilon_n}{2}\int_{
            \{b^1_n\leq\tilde{v}_n\leq  b^2_n\}}
            |\nabla   \tilde{v}_n \EEE |^2\,\dx \le   
            \frac{  C \EEE \eta_n}{l^2  \eps_n \EEE }, \EEE
    \end{align*}
    where we use \eqref{equation:uniform_energy_estimate}, 
     \eqref{eq:estimate_M_n_tilde_v},   and  $\theta \in (0,\frac{1}{2})$  \EEE in the last step. Recalling 
    $\frac{\eta_n}{\varepsilon_n}\to 0$ for 
    $n\to\infty$  by \eqref{eta}, \EEE this finishes the proof. 
\end{proof}
\EEE

  Eventually, at the end of the proof we will pass to the limits $k \to \infty$ and $b \to 0$ such that the error term in \eqref{eq:MM(w_n)-MM(v_n)} vanishes. 
\EEE From Lemma \ref{lem:new_construction} and the definitions of $\tilde{w}_n$ and $\tilde{\varphi}_n$ we get \EEE   
\begin{align}
    \label{eq:J_phi_n_in_w_n_also_nabla_phi}
    \Gamma^n_i\subset \{\tilde{\varphi}_n=0\},   \quad \quad \mathrm{supp}(\nabla \tilde{\varphi}_n) \subset  \{\tilde{\varphi}_n\neq 1\}\subset\{\tilde{w}_n=0\}.
\end{align}
This construction, in particular the properties in \eqref{eq:J_phi_n_in_w_n_also_nabla_phi}, is at the core of the   type of \EEE arguments in \cite{Giacomini2005}. 
Indeed, the cut-off function $\tilde{\varphi}_n$ will be needed to construct the competitor sequence where we will use that  $\{v_n= b^0_n \EEE \}$ is contained in $\lbrace \tilde{\varphi}_n= 0\rbrace$.  The fact that  $ \mathrm{supp}(\nabla \tilde{\varphi}_n)\subset 
    \{\tilde{w}_n=0\}$  for the phase  variable \EEE  $\tilde{w}_n$ will guarantee that the elastic energy in \eqref{eq:AT_energy_boundary} of the competitor sequence can be controlled.  A similar construction as the one in Lemma \ref{lem:Giacomini_lemma_to_new_v}   will be given in Lemma \ref{lem:w^fix}
  below which allows us to control parts of the jump outside of $J_{z_n}$, in particular the behavior on the sets  $V_i$ introduced before \eqref{eq:estimate_V_i}.

The next lemma will be used to find a construction controlling \EEE the possible jump along the lateral \EEE boundary \EEE 
$V_i$, and will be also instrumental for the jump outside of the bad and good squares.  
\begin{figure}
    \includegraphics[scale=0.9]{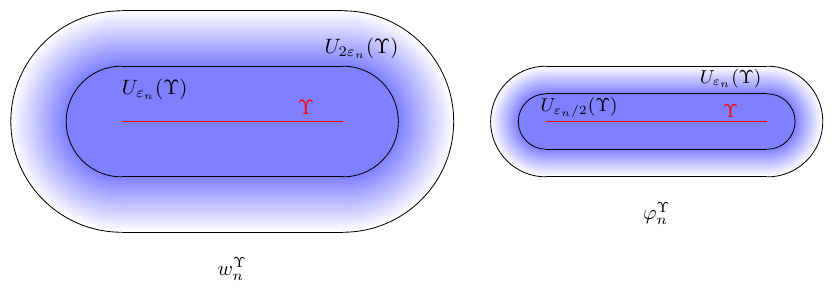}
    \caption{First figure: A sketch of $w_n^\Upsilon$  and the sets \EEE $\Upsilon, U_\varepsilon(\Upsilon), $ and 
    $ U_{2\varepsilon_n}(\Upsilon)$, where blue stands for 0, white stands for 1, and the shading in between symbolizes the descent from 1 to 0. Second figure: An analogous sketch for $\varphi_n^\Upsilon$, with $U_{\varepsilon_n/2}(\Upsilon)$ and $U_{\varepsilon_n}(\Upsilon)$.}
    \label{fig:upsilon_fixing}
\end{figure}
\begin{lemma}[Competitor \EEE along line segments]
    \label{lemma:manual_fixing}
    Let $  \Upsilon $ be a line segment 
    with length $l\ge 0$, where $l =0$ corresponds to $\Upsilon$ being a single point.  We define 
    \begin{align*}
       \EEE  w^n_\Upsilon \EEE (y):= 
        \begin{cases}
            0, & y\in U_{\EEE \varepsilon_n \EEE}( \Upsilon\EEE),\\
              \varepsilon_n^{-1}\EEE(\dist(y, \EEE \Upsilon \EEE)
            -\EEE \varepsilon_n \EEE), 
            & y\in U_{2\EEE \varepsilon_n \EEE}
            ( \Upsilon\EEE)\setminus
            U_{\EEE \varepsilon_n \EEE}( \Upsilon\EEE),\\
            1, & y\notin U_{2\EEE \varepsilon_n \EEE}( \Upsilon\EEE).
        \end{cases}
    \end{align*}  
Then, $ w^n_\Upsilon$ satisfies \EEE
    \begin{align}\label{circ1}
                \mathsf{M}\EEE_n(w^n_{ \Upsilon\EEE}(y))\leq 
         \frac{7\pi\EEE \varepsilon_n \EEE}{2}+3l.
    \end{align}
    Additionally, the function 
    \begin{align*}
      \EEE   \varphi^n_\Upsilon \EEE (y):= 
        \begin{cases}
                0, & y\in U_{\EEE \varepsilon_n \EEE/2
                }( \Upsilon\EEE), \\
               \EEE 2 \EEE  \varepsilon_n^{-1}
                (\mathrm{dist}(y,  \Upsilon\EEE)
                -\frac{\EEE \varepsilon_n \EEE}{2}), 
                & y\in U_{\EEE \varepsilon_n \EEE}( \Upsilon\EEE)
                \setminus 
                U_{\EEE \varepsilon_n \EEE/2}
                ( \Upsilon\EEE), \\
                1,& y\notin U_{\EEE \varepsilon_n \EEE}
                ( \Upsilon\EEE)
        \end{cases}
    \end{align*}
    satisfies  
    \begin{align}\label{circ2}
        \eta_n\int_{\Omega'}
        |\nabla \varphi^n_\Upsilon|^2\,\dx =
        3\pi\eta_n+\frac{ 4\EEE l\eta_n}{\varepsilon_n}. 
    \end{align}
      Lastly, \EEE we have \EEE
    \begin{align}
        \label{eq:nabla_varphi_circ_in_w_n_null}
        U_{\EEE \varepsilon_n/2 \EEE}(\Upsilon)\subset 
        \{\varphi^{n}_\Upsilon=0\} \quad \text{and} \quad  
        \emph{supp}(\nabla \varphi^{n}_\Upsilon)   \subset \EEE \{\varphi^n_\Upsilon\neq 1\}\subset\{w^n_\Upsilon=0\}. 
    \end{align}
\end{lemma}
\begin{proof}
        We first note that $U_{2\EEE \varepsilon_n \EEE}( \Upsilon\EEE )$ consists 
    of 2 semi-circles and a rectangle in between 
    containing $\Upsilon$,  see Figure~\ref{fig:upsilon_fixing}. \EEE
        Using polar coordinates, 
    \EEE
    we calculate
    \begin{align*}
        \frac{\varepsilon_n}{2}\int_{\Omega'}
        |\nabla w^n_\Upsilon|^2\,\dx
        &= 
        \frac{\varepsilon_n}{2}\left(
             2\EEE\int_{\varepsilon_n}^{2\varepsilon_n} 
        \int_0^{\pi\EEE} r
        \left(\frac{1}{\varepsilon_n}\right)^2\,
        \di \alpha \,\di r + 
        2\int_{\varepsilon_n}^{2 \varepsilon_n}
        \int_0^l 
        \left(\frac{1}{\EEE \varepsilon_n \EEE}\right)^2\,
        \di z \, \di r
        \right) 
        = 
        \frac{3\pi\EEE \varepsilon_n \EEE}{2}
        + l
    \end{align*}
    and 
    \begin{align*}
        \frac{1}{2\varepsilon_n}
        \int_{\Omega'}(1-w^n_\Upsilon)^2\,\dx
        \leq 
        \frac{1}{2\varepsilon_n}
         \L^2(U_{2\EEE \varepsilon_n \EEE}(\Upsilon)) 
        \leq \frac{1}{2\EEE \varepsilon_n \EEE}(4\pi\EEE \varepsilon_n^2 + 
        4\EEE \varepsilon_n \EEE l)
        = 2 \pi\EEE \varepsilon_n \EEE + 2l, 
        \EEE 
    \end{align*}
    which proves 
 \eqref{circ1}. \EEE
    Concerning 
  \eqref{circ2}, \EEE we calculate 
    \begin{align*}
        \eta_n \int_{\Omega'} 
        |\nabla \varphi^n_\Upsilon|^2\,\dx 
        = 
        \eta_n
        \left(
         2 \EEE    
        \int_{\varepsilon_n/2}
        ^{\varepsilon_n}\EEE
        \int_0^{\pi\EEE} 
        r\left(\frac{2}{\varepsilon_n}\right)^2
        \,\di\alpha\,\di r 
        + 
        2\int_{\varepsilon_n/2}^{\varepsilon_n}\EEE
        \int_0^l \left(\frac{\EEE 2 \EEE }{  \EEE
        \varepsilon_n}\right)^2\,
        \di z\,\di r\right) 
        = 3\pi  \eta_n+
        \frac{ 4\EEE l\eta_n}{\varepsilon_n}.
    \end{align*}
 Finally, \eqref{eq:nabla_varphi_circ_in_w_n_null} follows directly by construction. \EEE
\end{proof}
We use \eqref{eq:estimate_V_i} in conjunction with 
Lemma \ref{lemma:manual_fixing} to take care of the lateral 
\EEE boundaries. \EEE
\begin{lemma}[Construction of $w^\mathrm{lat}_n$]
    \label{lem:w^fix}
    There exists a function $w^\mathrm{lat}_n$ satisfying 
    $    \bigcup_{Q_i\in \mathcal{Q}_\mathrm{bad}} \EEE V_i\subset\{w^\mathrm{lat}_n= 0\}$
    and 
    \begin{align}
        \label{eq:energy_w^fix}
        \limsup_{n\to\infty}\mathsf{M}_n(w^\mathrm{lat}_n)
        \leq C\theta.
    \end{align}
    Additionally, there exists a cut-off function 
    $\varphi^\mathrm{lat}_n$ that satisfies  
    \begin{align}
    \label{eq:lat_inclusions}
     \bigcup_{Q_i\in \mathcal{Q}_\mathrm{bad}}
        \EEE V_i \EEE \subset
     \{\varphi^\mathrm{lat}_n=0\}, \quad \quad   \mathrm{supp}
    (\nabla \varphi^\mathrm{lat}_n)\subset  \{\varphi^\mathrm{lat}_n\neq 1\}  \subset \EEE
    \{w^\mathrm{lat}_n=0\} ,   
    \end{align} 
    and
    \begin{align*}
   \lim_{n \to \infty} \EEE \eta_n\int_{\Omega'}
        |\nabla \varphi_n^{\mathrm{lat}}|^2\,\dx = 0.
    \end{align*}
\end{lemma} 
\begin{proof}
\EEE We first observe that \EEE     $   \bigcup_{Q_i\in \mathcal{Q}_\mathrm{bad}} \EEE V_i$ consists of 
  at most  $2I_\theta$ many line 
    segments, see the definition of $V_i$. 
    For each $Q_i\in \mathcal{Q}_\mathrm{bad}$    \EEE we apply 
    Lemma \ref{lemma:manual_fixing} with 
    $\Upsilon = V_i^j$, \EEE $j \in \lbrace 1,2 \rbrace$, \EEE to obtain a function 
    $ w^n_{V_i^j}$ that satisfies 
    $w^n_{V_i^j}=0$ on $V_i^j$ 
    and 
    \begin{align*}
    \mathsf{M}_n(w^n_{V_i^j})\leq 
    \frac{7\pi\EEE \varepsilon_n \EEE}{2}+3\H^1({V_i^j}),    
    \end{align*}
     as well as
    a function $\varphi^n_{V_i^j}$ that satisfies \EEE    $\varphi^n_{V_i^j}=0$ on $V_i^j$, \EEE 
    $\text{supp}(\nabla \varphi^n_{V_i^j})
    \subset \{\varphi^n_{{V_i^j}}\neq 1\}  \subset \EEE \{w^n_{V_i^j}=0\}$, and 
    \begin{align*}
        \eta_n\int_{\Omega'}
        |\nabla \varphi^n_{V_i^j}|^2\,\dx 
    = 3\pi\eta_n+\frac{4\H^1({V_i^j})\eta_n}{\EEE \varepsilon_n \EEE}.   
    \end{align*} 
\EEE We then \EEE  define 
    \begin{align*}
             w^{\mathrm{lat}}_n:= 
            \min_i\min_{j\in\{1, 2\}}
            w^n_{\EEE V^j_i}, \quad \quad \EEE  \varphi^{\mathrm{lat}}_n:= 
            \min_i\min_{j\in\{1, 2\}}
            \varphi^n_{V^j_i},  \EEE
         \end{align*}
 where the  minimum \EEE runs over $Q_i\in \mathcal{Q}_\mathrm{bad}$. \EEE We  estimate 
    \begin{align*}
        \mathsf{M}_n(w^\mathrm{lat}_n) 
        \leq 
        \sum_{i}
        \big(\mathsf{M}_n\big( w^n_{V^1_i}\big) + \mathsf{M}_n\big( w^n_{V^2_i}\big) \big) \EEE \leq 
        \sum_{i}
        \left(\frac{7\pi\EEE \varepsilon_n \EEE}{2}+
        3\H^1(V_i^1)+\frac{7\pi\EEE \varepsilon_n \EEE}{2}+
        3\H^1(V_i^2) \right)
        \leq 
        C \EEE \varepsilon_n \EEE I_\theta + 
        C\theta,
    \end{align*}
    where we use \eqref{eq:estimate_V_i} in the 
    last step. 
    Passing to the limsup, we then obtain 
    \eqref{eq:energy_w^fix}. 
    We proceed 
    analogously for $\varphi^\mathrm{lat}_n$ to obtain 
    \begin{align*}
        \lim_{n\to\infty}\eta_n\int_{\Omega'}
        |\nabla \varphi^\mathrm{lat}_n|^2\,\dx 
        \leq \lim_{n\to\infty}  \big(
        C \EEE \eta_n \EEE  I_\theta+ 
        \frac{C\theta \EEE\eta_n \EEE }{\EEE \varepsilon_n \EEE} \big) = 0,
    \end{align*}
    where we recall $\frac{\EEE \eta_n}{\EEE \varepsilon_n \EEE}\to 0$.  Finally, we observe that \eqref{eq:lat_inclusions} follows directly from the construction. \EEE
\end{proof}
We summarize the previous results. 
\begin{corollary}[Construction of $w^\mathrm{bad}_n$]
    \label{cor:w^new_n}
    The function $w^\mathrm{bad}_n:= 
    \min\{\tilde{w}_n, w^\mathrm{lat}_n\}$  
    satisfies 
    \begin{align}
        \label{eq:MM(w^new)-MM(w_n)}  
        \limsup_{n\to\infty} 
      \left(\EEE\mathsf{M}\EEE_n(w^\mathrm{bad}_n)- \mathsf{M}
        \EEE_n(\tilde{w}_n) \right)\EEE\leq 
        C\theta
    \end{align}
     and 
    \begin{align}
        \label{eq:w_new_leq_v_n}
        w^\mathrm{bad}_n\leq v_n.
    \end{align}
   Moreover, the cut-off function 
    $\varphi^\mathrm{bad}_n:= 
    \min\{\tilde{\varphi}_n, \varphi^\mathrm{lat}_n\}$
     satisfies 
    \begin{align}
        \label{eq:energy_phi^new}
      \EEE   \lim_{n \to \infty} \EEE  \eta_n \int_{\Omega'}|\nabla 
        \varphi^\mathrm{bad}_n|^2\,\dx =0. 
    \end{align}
    Lastly, we have the inclusions 
    \begin{align}
        \label{eq:inclusion_Gamma^new}
        \bigcup_{Q_i \in \mathcal{Q}_{\rm bad}} \big( \Gamma^n_i\EEE\cup V_i \big)
        \subset \{\varphi^\mathrm{bad}_n=0\} \quad  \quad \text{and} \quad \quad 
    \mathrm{supp}(\nabla \varphi^\mathrm{bad}_n)
    \subset \{\varphi^\mathrm{bad}_n\neq 1\}  \subset \EEE \{w^\mathrm{bad}_n = 0\},
    \end{align}
    where $\Gamma^n_i\subset 
    R_i$ separates $Q_i$ 
    for every $i$.
\end{corollary}
\begin{proof}
    The energy estimates follow from Lemma 
    \ref{lem:w^fix}, 
     whereas
    \eqref{eq:w_new_leq_v_n} 
    follows from \EEE the fact that $\tilde{w}_n\leq v_n$ (see \EEE Lemma 
    \ref{lem:Giacomini_lemma_to_new_v}).  Finally, \EEE 
    \eqref{eq:inclusion_Gamma^new}  \EEE follows \EEE
    from  \eqref{eq:J_phi_n_in_w_n_also_nabla_phi}
    and  \eqref{eq:lat_inclusions}. \EEE
\end{proof}

\medskip

\paragraph{\textbf{Proof of Lemma 
    \ref{lem:intermediate_lemma}}} 
We  continue \EEE with  the proof of Lemma \ref{lem:intermediate_lemma}.

\begin{proof}[Proof of Lemma 
    \ref{lem:intermediate_lemma}]
The proof of Lemma \ref{lem:intermediate_lemma}
consists of three steps. In Step 1,  we  introduce \EEE
a function $\phi_n\in GSBD^2(\Omega')$ such that 
the jump set of $\phi_n$ is contained in the union of  
$ J_{\phi}\setminus J_z \EEE $ and 
$\bigcup_{Q_i\in\EEE \mathcal{Q}_\mathrm{bad}}
\Gamma^n_i\cup V_i$ up to a small set.   (Recall the definition of $\phi$ in \eqref{eq:e(phi)}--\eqref{eq:J(phi)}.) \EEE   Step 2 
establishes a suitable phase function $w_n$ and 
a cut-off function $ \varphi_n$ to transform 
$ \phi_n$ into an admissible pair 
$(\psi_n, w_n) $ for 
\eqref{eq:global_stability_AT_in_th}. Finally, we 
estimate $ F_n(\psi_n, w_n)$ in Step 3. \EEE

   \smallskip
 \noindent \emph{Step 1: Definition of the   competitors  with jumps.}    
  We begin by defining  the functions 
which lay 
the foundation for our competitors. 
Let $Q_i$ be a bad square. As stated before, 
$\Gamma^n_i$ separates $Q_i$ and therefore splits 
the square into  two components.
We call the two sets $L^\pm_{n, i}$, where 
$L^+_{n, i}$ contains $ D^+_{i}$
and $ L^-_{n, i}$ contains $D^-_{i}$. 

 Suppose first that $x_i \in \Omega$. \EEE We define 
$\EEE \phi^-_{ i} \EEE := \phi \mathds{1}_{Q^-_{i}\setminus
 R_{i}}$, 
extended to $R_{i}$ by reflection,  where 
$Q^-_{i} = \{y\in Q_i\colon \, (y-x_i)\cdot \nu_\psi\EEE(x_i) \le 0\}$. 
We proceed similarly for $\EEE \phi^+_{ i} \EEE $. With this, 
we set 
\begin{align*}
    \phi_{n, i}:= 
    \begin{cases}
        \phi^-_{i} &\text{on } L^-_{n, i}, \\
        \phi^+_{i} &\text{on } L^+_{n, i}. \\
    \end{cases}
\end{align*}
\EEE In the case that $x_i \in \partial \Omega$, we perform a slightly  different construction: since $\Gamma^n_i \subset \Omega$, see  before \EEE \eqref{equation:Francfort_Larsen_estimate_theta}, exactly one of the components $L^\pm_{n,i}$ intersects $\Omega' \setminus \overline{\Omega}$. We assume without restriction that this is $L^+_{n, i}$. We then  set $  \phi_{n, i} =  g(t) \EEE $ on $L^+_{n, i}$ and $  \phi_{n, i} = \phi^-_{i}$ on $L^-_{n, i}$. \EEE 
We particularly get  
\begin{align}
\label{eq:phi'_i_sym_gradient}
\Vert e  (\phi_{n,i})\Vert_{L^\infty(Q_i)} 
& \le C\Vert \nabla  
\phi \Vert_{L^\infty(Q_i)},\\
\label{eq:jump_set_phi'_i}
J_{\phi_{n,i}} & \subset \Gamma_{i}^n, \quad \lbrace {\rm tr}(\phi_{n,i}) \neq {\rm tr}(\phi)\rbrace \subset  
V_i, \EEE
\end{align}
where ${\rm tr}(\cdot)$ denotes the trace on $\partial Q_i$. 
Repeating this procedure for every bad square, we 
define  
\begin{align*}
    \phi_n:=
    \phi +  
     \sum\nolimits_{Q_i \in \mathcal{Q}_{\rm bad}} \EEE (\phi_{n, i}-\phi)\mathds{1}_{Q_i},
\end{align*}
i.e., $\phi_n=\phi_{n, i}$ in every bad square $Q_i$ and
$\phi_n=\phi$ everywhere else. \EEE In view of \eqref{boundarygoodc}  and $  \phi_{n, i} =  g(t) \EEE $  on $Q_i \setminus \overline{\Omega}$, \EEE we also get $\phi_n = g(t)$ on $\Omega' \setminus \overline{\Omega}$. \EEE  Taking 
\eqref{eq:jump_set_phi'_i} into account,   we get 
\begin{align}
    \label{eq:J_phi'_n}
    J_{\phi_n} \subset\EEE 
    \left(J_{\phi}\setminus 
    {\bigcup}_{Q_i \in \mathcal{Q}_{\rm bad}} Q_i\right) 
    \cup {\bigcup}_{Q_i \in \mathcal{Q}_{\rm bad}} 
    \left(V_i \cup \Gamma_{i}^n\right).
\end{align} 
 Moreover, \EEE we get 
\begin{align}
    \label{eq:e(phi')}
    \|e(\phi_n)-e(\phi)\|_{L^2(\Omega')}  \leq C\theta, \quad \quad   \Vert \phi_n \Vert_\infty \le C\Vert \phi \Vert_\infty \EEE
\end{align}
due to  \eqref{eq:propertiesforcubes}  
and \eqref{eq:phi'_i_sym_gradient}, where 
$C$ depends on $\psi$. 

   \smallskip
\noindent \emph{Step 2: Construction of  admissible $(\psi_n, w_n)$.} 
The next step  consists in  constructing 
a suitable competitor 
phase $w_n$ and cut-off function
$\varphi_n$ such that 
$J_{\phi_n}\subset 
    \{\varphi_n=0\}$ and $    \text{supp}(\nabla \varphi_n)\subset\{  \varphi_n \neq 1\} \subset     \{w_n=0\}$.  
Concerning the jump inside the bad squares, 
we use the functions $
(w_n^{\rm bad}, \varphi_n^\mathrm{bad})$ 
defined in  Corollary 
\ref{cor:w^new_n}.   In the good squares, we recall that, 
due to 
the construction of $\phi$,  
the jump set inside of those squares is a straight 
line.  More precisely, we can construct a function 
$\phi^\mathrm{jump}_\mathrm{good}\in SBV(\Omega';\R^2)$ with 
$J_{\phi^\mathrm{jump}_\mathrm{good}}  \subset 
\Gamma^\mathrm{good}$, 
where  
\begin{align}
    \label{eq:definition_Gamma_good}
    \Gamma^\mathrm{good}:=
\Big( J_{\phi}\cap 
\bigcup_{Q_i\in\mathcal{Q}_\mathrm{good}}Q_i \Big) \cup \bigcup_{Q_i\in\mathcal{Q}_\mathrm{good}} V_i. 
\end{align}
\EEE
Applying the construction in 
\cite[Proof of Lemma 3.4]{Focardi2001} on $\phi^\mathrm{jump}_\mathrm{good}$,
we get  functions 
$ w^\mathrm{good}_n
\in H^1(\Omega')$ (see \cite[(3.31)]{Focardi2001}) and $\varphi^\mathrm{good}_n \in H^1(\Omega')$ (see \cite[(3.42)]{Focardi2001}) such that 
\begin{align}
    \label{eq:M_n_w^good}
    &\limsup_{n\to\infty}\mathsf{M}_n(w^\mathrm{good}_n) \leq  
\H^1 (\Gamma^\mathrm{good}), \\
    \label{eq:M_n_varphi^good}
    &\lim_{n\to\infty}\eta_n \int_{\Omega'}
    |\nabla \varphi^\mathrm{good}_n|^2\,\dx =0,   
\end{align}
and 
\begin{align}
    \label{eq:inclusion_w_good}
    \Gamma^\mathrm{good}\subset 
    \{\varphi^\mathrm{good}_n=0\},
     \quad    \quad 
    \text{supp}(\nabla \varphi^\mathrm{good}_n) \subset \{\varphi^\mathrm{good}_n\neq 1\} 
    \subset \EEE \{w^\mathrm{good}_n=0\}.
\end{align}
 Finally, \EEE we need to deal with the part of $J_\phi$ outside of the good and bad squares.   For brevity we set
$\Gamma^\mathrm{rest}:= J_\phi
\setminus {\bigcup}_{Q_i \in ( \mathcal{Q}_{\rm good} \cup \mathcal{Q}_{\rm bad} )}\,   {Q_i} \EEE$ 
 and recall 
\begin{align}
    \label{eq:Gamma^out}
    \H^1(\Gamma^\mathrm{rest})\leq 2 \EEE \theta^2 + C\theta \le C\theta\EEE 
\end{align}
 by   \eqref{eq:globalestimateJucapQrinGphijwithoutJu}, \EEE
\eqref{eq:propertiesbesicovitchcovering},   and \eqref{accusquare}.   
We note that, due to 
the  properties  of \EEE $J_\phi$, \EEE  $\Gamma^\mathrm{rest}$ consists 
of finitely many $C^1$-curves. Therefore,
 it is not 
  restrictive to assume 
that $\EEE \varepsilon_n \EEE$ is (significantly) 
smaller than the diameter
of every connected component of $\Gamma^\mathrm{rest}$. 
We proceed 
by covering $ \Gamma^\mathrm{rest}$ with  circles  
 of radius 
$\frac{\EEE \varepsilon_n \EEE}{2}$ and centers 
$x\in \Gamma^\mathrm{rest}$. 
Since we assumed $\EEE \varepsilon_n \EEE$ to be sufficiently small, in 
every such circle $ B_{ \varepsilon_n/{2}}(x)$,  \EEE it  must  \EEE hold \EEE 
$\H^1(\Gamma^\mathrm{rest}\cap   B_{{\EEE \varepsilon_n \EEE}/{2}}\EEE(x))
\geq \frac{\EEE \varepsilon_n \EEE}{2}$. 
With a Besicovitch covering argument, 
it is possible to find a collection of circles as above, 
denoted by 
$ \bigcup_{m \in\mathcal{Q}^\mathrm{rest}} B_m$, 
 such that $ \Gamma^\mathrm{rest}\subset 
 \bigcup_{m \in\mathcal{Q}^\mathrm{rest}} B_m$ and, 
taking 
\eqref{eq:Gamma^out} into account,    
\begin{align}
    \label{eq:amount_B_out}
    \# \mathcal{Q}^\mathrm{rest}\leq \frac{C\theta}
    {\EEE \varepsilon_n \EEE}.
\end{align}
For every $\EEE m \EEE \in \mathcal{Q}^\mathrm{rest}$, we  
denote by $x_m$ the center of $B_m$. \EEE We \EEE set 
\begin{align*}
    w_m^n:= w_{\lbrace x_m \rbrace}^n, \quad 
    \varphi_m^n:= \varphi_{\lbrace x_m\rbrace}^n, 
\end{align*}
following the notation in Lemma \ref{lemma:manual_fixing}, 
and define 
\begin{align*}
    w^\mathrm{rest}_n:= \min_{m\in\mathcal{Q}^\mathrm{rest}}
    \{w_m^n\}, \quad \quad 
     \varphi^\mathrm{rest}_n \EEE := \min_{m\in\mathcal{Q}^\mathrm{rest}}
    \{\varphi_m^n\}.
\end{align*}
Concerning the energies, using \eqref{circ1}, \eqref{circ2}, and  \eqref{eq:amount_B_out} we get  
\begin{align}
    \label{eq:M_n_w^out}
    &\limsup_{n\to\infty} \mathsf{M}_n (w^\mathrm{rest}_n)
    \leq {C\theta}, \\
    \label{eq:energy_phi^out}
    &\lim_{n\to\infty} \eta_n \int_{\Omega'}
    |\nabla \varphi^\mathrm{rest}_n|^2\,\dx = 0, 
\end{align}
 where we again recall 
that $\frac{\eta_n}{\varepsilon_n}\to 0$ \EEE as $n \to \infty$. \EEE  Concerning the supports,  \EEE by \eqref{eq:nabla_varphi_circ_in_w_n_null} \EEE 
we get 
\begin{align}
    \label{eq:inclusions_out}
    \Gamma^\mathrm{rest}\subset
    \{\varphi^\mathrm{rest}_n=0\}, \quad  \quad 
    \text{supp}(\nabla \varphi^\mathrm{rest}_n) 
    \subset  \{\varphi^\mathrm{rest}_n\neq 1\}  \subset \EEE 
    \{w^\mathrm{rest}_n=0\}.
\end{align} 
After having discussed the three cases,   we define the competitor  
\begin{align*}
    w_n:= \min\{{w}^\mathrm{good}_n,
    w^\mathrm{rest}_n,  
    w^\mathrm{bad}_n\}, \quad  {\varphi}_n:= 
    \min\{{\varphi}^\mathrm{good}_n,
    \varphi^\mathrm{rest}_n,  
    \varphi^\mathrm{bad}_n\}. 
\end{align*}
We recall
\eqref{eq:J_phi'_n}, 
which in conjunction with 
\eqref{eq:inclusion_Gamma^new}, 
\eqref{eq:inclusion_w_good}, and 
\eqref{eq:inclusions_out} results in 
\begin{align}
    \label{eq:inclusions_comp}
    J_{\phi_n}\subset 
    \{\varphi_n=0\}, 
    \quad \quad 
    \text{supp}(\nabla \varphi_n)
    \subset   \{  \varphi_n \EEE \neq 1\}  \subset \EEE    \{w_n=0\}.
\end{align}
\EEE We also define  $ \psi_n := \varphi_n 
\phi_n + (1-\varphi_n ) g(t)$, \EEE and note that 
$\psi_n  = g(t)$ on $\Omega' \setminus \overline{\Omega}$ 
by the fact that $\phi_n = g(t)$ on 
$\Omega' \setminus \overline{\Omega}$.    
  Moreover,  \EEE 
 $\psi_n \EEE \in H^1(\Omega'; \EEE \R^2 \EEE )$ \EEE   due to 
$J_{\phi_n}\subset \{\varphi_n=0\}$, see \eqref{eq:inclusions_comp}.   
Lastly, \EEE we have 
\begin{align}
\label{eq:w_n_leq}
0\leq w_n\leq w^\mathrm{bad}_n\leq v_n    
\end{align}
 due to \eqref{eq:w_new_leq_v_n}.  
 
    \smallskip
\EEE \noindent \emph{Step 3: Energy  bound.} \EEE 
 To conclude the proof, \EEE we compute the energy
of the pair $(\psi_n, w_n)$. \EEE 
We \EEE  
begin with  an estimate for \EEE $\varphi_n$. 
By construction, we have 
\begin{align*}
    \eta_n \int_{\Omega'}|\nabla \varphi_n|^2\,\dx 
    \leq  
    \eta_n \int_{\Omega'}|\nabla \varphi^\mathrm{bad}_n|^2\,\dx 
    + 
    \eta_n \int_{\Omega'}|\nabla \varphi^\mathrm{good}_n|^2\,\dx
    + 
    \eta_n \int_{\Omega'}|\nabla \varphi^\mathrm{rest}_n|^2\,\dx.
\end{align*}
Using \eqref{eq:energy_phi^new}, 
\eqref{eq:M_n_varphi^good}, and \eqref{eq:energy_phi^out}, we 
therefore get 
\begin{align}
    \label{eq:energy_phi^comp}
    \lim_{n\to\infty} \eta_n \int_{\Omega'} |\nabla 
    \varphi_n|^2\,\dx = 0. 
\end{align}
Moving to $w_n$, we   observe,  
similarly to $\varphi_n$,  that \EEE 
  \begin{align*}
    \mathsf{M}_n(w_n) 
    \leq  
    \mathsf{M}_n(w^\mathrm{bad}_n)
    +
    \mathsf{M}_n(w^\mathrm{good}_n)
    +
    \mathsf{M}_n(w^\mathrm{rest}_n).
\end{align*}
We use  
\eqref{eq:MM(w^new)-MM(w_n)}, 
\eqref{eq:M_n_w^good}, and \eqref{eq:M_n_w^out}  
to obtain 
\begin{align*}
    \limsup_{n\to \infty} \big(\mathsf{M}_n(w_n)
    - \mathsf{M}_n(\tilde{w}_n) \big)
    \leq 
    \H^1(\Gamma^\mathrm{good}) + C\theta. 
\end{align*}
Recalling the definition of $\Gamma^\mathrm{good}$
in \eqref{eq:definition_Gamma_good}, and using \eqref{eq:estimate_V_i},   \eqref{eq:goodcubesestimate}, and \eqref{eq:J(phi)}
we obtain  
\begin{align}
    \label{eq:M_n_w_comp}
    \limsup_{n\to \infty} \big(\mathsf{M}_n(w_n)
    - \mathsf{M}_n(\tilde{w}_n) \big)
    \leq 
    \H^1(J_{\psi}\setminus  J_{z} \EEE ) + C\theta. 
\end{align}
We split \EEE  $\int_{\Omega} (\eta_n + (w_n)^2) 
        |e(\psi_n)|^2\,\dx$ into the integrals over ${\{w_n=0\}}$ and ${\{w_n\neq 0\}}$,  \EEE 
and \EEE first \EEE estimate
\begin{align*}
    \int_{\{w_n=0\}}
    (\eta_n + (w_n)^2) 
    |e(\psi_n)|^2\,\dx \leq 
    \eta_n\int_{\Omega'} 
    \big|e\big(\varphi_n \phi_n  + (1-\varphi_n ) g(t) \EEE \big)\big|^2\,\dx
    \leq 
    C\eta_n \int_{\Omega'} 
    |\nabla \varphi_n |^2\,\dx + C\eta_n
\end{align*}
using Hölder's inequality, \eqref{eq:e(phi')},  
and 
$\phi\in
  W^{1, \infty}\EEE(\Omega'\setminus J_\phi;\EEE \EEE \R^2 \EEE )$, 
 \EEE where the constant depends on $\phi$ and $g(t)$. 
With \eqref{eq:energy_phi^comp}  we get 
\begin{align}
    \label{eq:w_comp=0}
    \lim_{n\to\infty}\int_{\{w_n=0\}}
    (\eta_n + (w_n)^2) 
    |e(\psi_n)|^2\,\dx 
    = 0. 
\end{align}
For the second term, we use $\{\varphi_n\neq 1\}\subset  
\{w_n=0\}$ by 
\eqref{eq:inclusions_comp} and 
$ 0\leq \EEE w_n \EEE \leq 1$ 
 by \eqref{eq:w_n_leq} \EEE to obtain 
\begin{equation}
    \begin{aligned}
        \label{eq:w_comp_not_equal_0}
        \limsup_{n\to\infty}
        \int_{\{w_n\neq 0\}  \cap \Omega \EEE } 
        (\eta_n + (w_n)^2) 
        |e(\psi_n)|^2\,\dx 
        &\leq 
        \limsup_{n\to\infty}
        \int_{\Omega} 
        (\eta_n + (w_n)^2) 
        |e(\phi_n)|^2\,\dx \\
        &\leq\EEE 
        \int_{\Omega} |e(\phi)|^2\,\dx + C\theta \le  \int_{\Omega} |e(\psi)|^2\,\dx + C\theta, 
    \end{aligned}
\end{equation}
where   we also used  \eqref{eq:e(phi)} and 
\eqref{eq:e(phi')}. 
\EEE With \eqref{eq:estimate_M_n_tilde_v}, 
\eqref{eq:MM(w_n)-MM(v_n)}, and \eqref{eq:M_n_w_comp}, 
we obtain 
\begin{align}
    \label{eq:summary_MM_term}
    \limsup_{n\to\infty}  \big(\mathsf{M}_n(w_n)-\mathsf{M}_n(v_n)\big)
    \leq 
    \H^1(J_\psi\setminus J_z) 
    + 
    \frac{2C_1 k}{(k-1)^2}+\frac{C_1}{(k-1)(1-b)^2}
        +\frac{C_1b}{(1-b)^2} \EEE +  \frac{C}{|\ln\theta|} \EEE 
        + C\theta. \EEE 
\end{align}
Therefore, we can combine \EEE
\eqref{eq:w_comp=0}, \eqref{eq:w_comp_not_equal_0}, 
and \eqref{eq:summary_MM_term}  to get \EEE
\begin{align*}
    &  \limsup_{n\to\infty}\int_{\Omega}
    (\eta_n + (w_n)^2) 
    |e(\psi_n)|^2\,\dx +   \limsup_{n\to \infty} \big(\mathsf{M}_n(w_n)
    - \mathsf{M}_n(v_n) \big)
   \le  \int_{\Omega} |e( \psi \EEE )|^2\,\dx
    +
    \H^1(J_\psi\setminus   J_z  ) \\ & \ \ \ \  + 
    \frac{2C_1 k}{(k-1)^2}+\frac{C_1}{(k-1)(1-b)^2}
        +\frac{C_1b}{(1-b)^2}  +  \frac{C}{|\ln\theta|} \EEE 
        + C\theta,
\end{align*}
 where we recall that the generic $C$ constant depends on  $\phi$, $g(t)$, and the choice of $j_1$ in \eqref{eq:definition_level_sets_b_j_n}. We now conclude by a diagonal argument: \EEE  using \EEE \eqref{allesz}   and  \EEE
taking \EEE first \EEE the limit $\theta\to 0$ and then 
$b\to 0, k\to\infty$ we get 
Lemma \ref{lem:intermediate_lemma}.  \EEE 
Indeed, we observe that, due to the freedom to choose 
$j_1,j_2,j_3$ in \eqref{eq:definition_level_sets_b_j_n}, 
 in  Lemma \ref{lem:new_construction}  
 we can choose $k_n$ arbitrarily large and 
 $b_n^3$ arbitrarily small. 
 This in turn allows us to take $k$  arbitrarily 
 large and $b$ arbitrarily small. This finishes the proof of the lemma. \EEE 
\end{proof}
  \paragraph{\textbf{Adaptations to the setting in $SBD^2\cap L^\infty$}} We close the section with a sketch of the adaptations for the setting in Theorem \ref{sbdcase}.  First, we note that the density in 
\eqref{eq:density} has to be replaced with a version in $SBD^2\cap L^\infty$ preserving $L^\infty$-norms, which can be found in \cite[Theorem 2]{Chambolle2004}.  \EEE

Second, we note that the reflections used in the good squares to obtain $\phi $ with straight jump set as well as the ones used in the bad squares to obtain $\phi_{n, i}$ might produce additional $L^\infty$-error in the rectangle $R_i$. This defect is controlled by a constant $ \mu$ depending on $\left\|\nabla g\right\|_{L^\infty}, \theta, $ and 
the sidelength of the biggest square in the covering $(Q_i)_i$ such that it satisfies $\mu\to 0$ for $\theta\to 0$. Therefore, for $ \psi\in \mathcal{W}(\Omega')$ and $\mu<1$ we define 
\begin{align*}
    \psi_\mu:= g(t)+(1-\mu)(\psi-g(t))  
\end{align*} 
and prove Lemma \ref{lem:intermediate_lemma} with $ \psi_\mu$ in place of $\psi$. With this construction, we ensure to compensate the additional $L^\infty$-error such that our competitors are still admissible for  \eqref{eq:global_stability_AT_in_th} \EEE with the additional $L^\infty$-bounds. As we have $e(\psi_\mu)\to e(\psi)$ for $ \mu\to 0$ and $J_{\psi_\mu}=J_\psi$, we then get Lemma \ref{lem:intermediate_lemma} by letting $\theta\to 0$ and therefore $\mu\to 0$.  \EEE

\section{Proof of Lemma \ref{lem:new_construction}}
\label{sec:proof_new_construction}
In this section, we prove Lemma \ref{lem:new_construction}  
by a careful slicing  argument \EEE 
performed on small 
 squares covering $\Gamma^n_i$. \EEE  
  We start by fixing $n \in \N$ and defining  
\begin{align}
    \label{eq:definition_level_sets_l_j_n}
    l^1_n:= b^{j_1+8}_n(t), \quad
    l^2_n:= b^{ j_1+6}_n(t), \quad
    l^3_n:= b^{ j_1+4}_n(t), \quad
    l^4_n:= b^{ j_1+2}_n(t),
\end{align}
recalling the definition of 
$b^j_n(t) $ in \eqref{eq:definition_b^j_eps}. 
 As before, \EEE we omit $t$ in the notation
since the time is fixed throughout the entire proof. 
By definition of the level sets, we get   
\begin{align}
    \label{eq:easy_lvl_set_estimate}
    l^{r+1}_n-l^{r}_n
    \geq   2^{-j_1-10+2r} \EEE \text{ for $ r\in\{1, 2, 3\}$}, \quad  \quad 
    l^{r+2}_n-l^{r+1}_n\geq l^{r+1}_n-l^{r}_n   \text{ for $ r\in\{1, 2\}$}. \EEE
\end{align} 
\EEE
We observe that  $l^1_n = b^0_n$, see 
\eqref{eq:definition_level_sets_b_j_n}. 
 Since \EEE eventually $ \theta\to 0$, 
it is not restrictive to  assume  that 
\begin{align}
        \label{eq:theta_is_small}
\EEE       \theta|\ln\theta| \le     \theta^{1/2}
        \leq   \EEE
        \frac{1}{|\ln\theta|}
        \leq \frac{1}{160 \EEE \pi 2^{2j_1+16}}
        \leq \frac{1}{8}.
    \end{align}
 We note that, for every $v\leq v_n$,
    \begin{align*}
        \int_{\Omega}(\eta_n+  v^2\EEE)\,|e(u_n)|^2\,\dx 
        \leq \int_{\Omega}(\eta_n+  v_n^2\EEE)\,
        |e(u_n)|^2\,\dx 
    \end{align*}
    and therefore, by  \eqref{eq:global_stability_AT_in_th}, 
    \begin{align}
        \label{eq:minimality_of_v_n}
       \mathsf{M}\EEE_n(v_n)\leq 
               \mathsf{M}\EEE_n(v).
    \end{align}

\begin{figure}
    \includegraphics{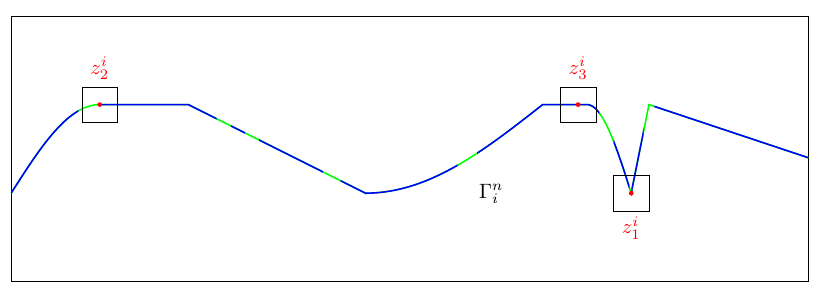}
    \caption{Based on the curve in Figure \ref{fig:possible_Q_i},  we depict some of the squares forming the \EEE covering of $ U_{\varepsilon_n\theta/2}\EEE(\Gamma^n_i)$.}
    \label{fig:covering_squares}
\end{figure}

We cover a neighborhood of $ \Gamma^n_i$ suitably with  squares. To this end, let \EEE us first
cover $ \Gamma^n_i$ 
with squares 
having centers $z\in\Gamma^n_i$, side length 
$\eps_n\theta$, and  faces oriented 
in the coordinate directions. \EEE  By a Besicovitch
argument, we can find finitely many  \EEE
subcollections  $\mathcal{C}_1,\ldots,\mathcal{C}_N$ 
of pairwise disjoint squares \EEE covering 
$\Gamma^n_i$,  where \EEE
$N$ is a dimensional constant.  We gather all the squares 
in a single   collection
 $ \bigcup_m Z^i_m$ and emphasize that each point is only contained in at most $N$ squares. For each $Z^i_m$, we denote by $z^i_m$ its center, and \EEE we consider the square $Q^i_m$ with the same center $z^i_m$ and orientation, and twice the side length, and analogously   
$S^i_m$  with four times \EEE the side length. We denote the corresponding collections by $\mathcal{Q}^i$ and   
$\mathcal{S}^i$, respectively,  see Figure \ref{fig:covering_squares} for a depiction of some of the squares. It is elementary to check \EEE    that $ \bigcup_{m\in\mathcal{Q}_i} Q^i_m\supset U_{\varepsilon_n\theta/2}(\Gamma^n_i)$. \EEE

We show that each point $p\in\mathbb{R}^2$ is contained in at most
$25N$ squares of $\mathcal{S}^i$. If $p\in S^i_l$, then
$\|p-z^i_l\|_{L^\infty}\le2\varepsilon_n\theta$, and therefore $Z^i_l$ is
contained in the square with center $p$, faces oriented in the coordinate
directions, and side length $5\varepsilon_n\theta$. Since
$\mathcal{L}^2(Z^i_l)=\varepsilon_n^2\theta^2$ and the squares of each
subcollection $\mathcal{C}_k$ have pairwise disjoint interiors, at most
$25$ squares $S^i_l$ with $Z^i_l\in\mathcal{C}_k$ contain $p$. Summing over
$k=1,\ldots,N$ yields that each point $p\in\mathbb{R}^2$ is contained in at most
$25N$ squares of $\mathcal{S}^i$. \EEE

\begin{figure}

    \includegraphics{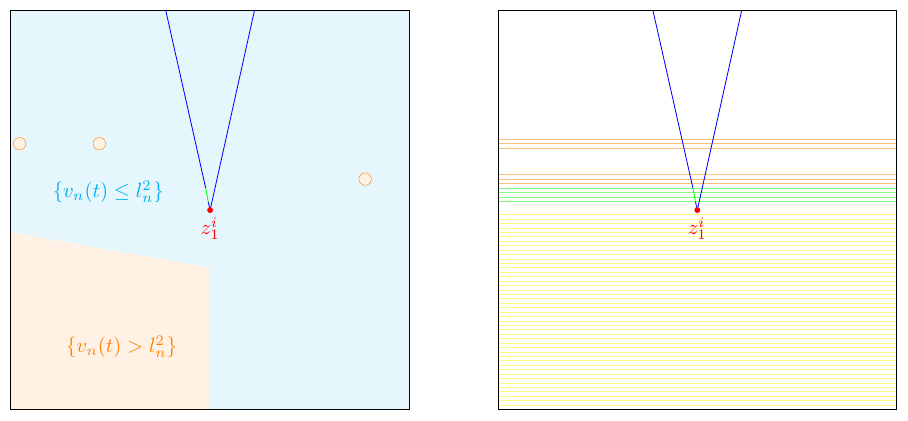}
    
    \caption{ Continuing \EEE Figure \ref{fig:covering_squares},  we consider \EEE the square $S^i_1$ with center $z^i_1$,  with its \EEE horizontal slices. First figure: 
    cyan areas: $\{v_n(t)\leq l^2_n(t)\}$, orange 
    areas (mind the little circles!): 
    $\{v_n(t)> l^2_n(t)\}$. 
    Second figure: 
    bad slices in orange, 
    hole slices in green 
    and empty slices 
    in yellow.  Empty slices do not meet $\Gamma^n_i$ and hole slices intersect the 
 green part of the curve  $\Gamma^n_i\setminus\{v_n=b^0_n\}$. Some of the bad slices are denoted in orange: in the orange area we have $v_n(t)>l^2_n$ and in the blue parts of the curve we have $v_n(t)=l^1_n$, which implies that  the slices are  bad. \EEE  
    }
    \label{fig:Cube_with_center_A}
\end{figure}

 For convenience we define   
\begin{align}\label{Dndef}
    \EEE D_n \EEE := \frac{80\pi}{( \EEE l_n^2-l_n^1 \EEE )^2|\ln\theta|}.       
\end{align}
  We note that  by  \eqref{eq:easy_lvl_set_estimate}--\eqref{eq:theta_is_small} \EEE we have $D_n\leq 1/2 \EEE $. 
We   partition the squares 
into two types, \EEE namely \emph{hole and good squares},  respectively, by defining 
\begin{figure}
    \includegraphics{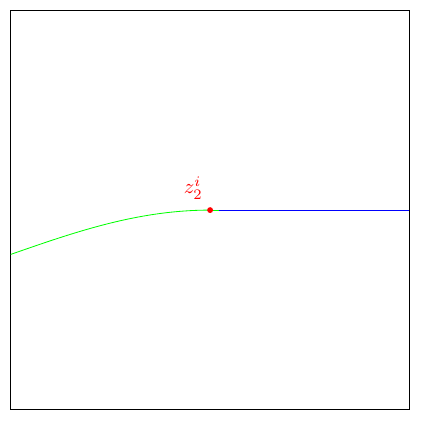}
    \caption{
    An example of a hole square $S^i_2$,  
    where we recall by Figure \ref{fig:possible_Q_i} and 
    \eqref{eq:definition_level_sets_l_j_n} that the green part of the curve represents $\Gamma^n_i\setminus\{v_n=b^0_n\}=\Gamma^n_i\setminus\{v_n=l^1_n\}.$ 
    }
    \label{fig:removed_square}
\end{figure}
\begin{align*}
    &\mathcal{S}^i_\mathrm{h}:= 
\big\{m\in \mathcal{S}^i\colon \H^1\big(
    (\Gamma^n_i \cap S^i_m) \setminus\{v_n= l^1_n\}
        \big)
        \geq 
       D_n \EEE\eps_n\theta  
\big\}, \quad \quad \mathcal{S}^i_\mathrm{g}:= \mathcal{S}^i \setminus \mathcal{S}^i_{\rm h},
\end{align*}
see Figure \ref{fig:removed_square} and Figure \ref{fig:Cube_with_center_A} for a sketch of a hole and a good square, respectively. We set 
\begin{align*}
  B^i_\mathrm{h}:= 
    \bigcup_{m\in \mathcal{S}^i_\mathrm{h}}
    S^i_m, \quad \quad 
    B^i_\mathrm{g}:= 
    \bigcup_{m\in \mathcal{S}^i_\mathrm{g}}
    S^i_m.
\end{align*}
\EEE Here, the set $\Gamma^n_i\setminus \{v_n= l^1_n\}$ 
corresponds to the part of $\Gamma^n_i$ where 
$\Gamma^n_i$ `fills the holes of $\{v_n \le  l^1_n\}$', 
see the discussion below  Lemma \ref{lem:new_construction}.  
In this sense, hole squares correspond to the squares 
including at least a specific length of holes, 
where the role of the constant $D_n$ will become apparent 
in Lemma \ref{lem:good_slice_almost_everywhere} below.

\EEE We argue that the number of hole  squares \EEE 
 is suitably \EEE  controlled: \EEE as every point $x\in\Omega'$ 
is only  \EEE contained in a bounded number 
\EEE of  squares $S^i_m$, we use 
\eqref{equation:Francfort_Larsen_estimate_theta} \EEE and the fact that $l^1_n = b^0_n$ \EEE to 
find
\begin{align}
    \label{eq:amount_holey_squares}
    \sum_{Q_i\in \mathcal{Q}_\mathrm{bad}}\EEE \# \mathcal{S}^i_{\rm h}
     \leq \EEE
    \frac{C 
    \theta}{D_n \eps_n} \le   \frac{C
    \theta|\ln\theta|}{\eps_n}
\end{align} 
 for  \EEE $C>0$ only depending on $j_1$, 
\EEE where in the second step  
we also employed 
 \eqref{eq:easy_lvl_set_estimate} and 
\eqref{Dndef}.   \EEE

\EEE A key ingredient is the following lemma  on a competitor  
  interpolating between a square 
of radius $\eps_n\theta$ and one 
of radius $2\eps_n\theta$ which in good squares 
 is accompanied by only a small amount 
of additional Modica--Mortola energy. \EEE 
\begin{figure}
    \includegraphics{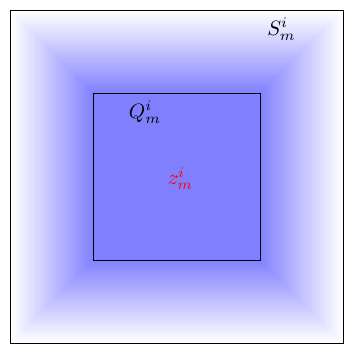}
    \caption{A sketch of  $v^{z^i_m}_n$. \EEE The blue shading again represents the descent from 1 to 0.}
    \label{fig:competitor}
\end{figure}
\begin{lemma}[Explicit competitor\EEE ]
    \label{lem:square_fixing}
    For $z\in\R^2$ we define the function 
    \begin{align}\label{vnzdef}
        v^z_n(y):= 
        \begin{cases}
            b^1_n, & 
            \| z-y\|_{L^\infty}< 
            \eps_n\theta, \\
            \frac{1-b^1_n}{\eps_n\theta}
            \|  z -y\|_{L^\infty}+2b^1_n-1, & 
            \eps_n\theta\leq 
            \| z-y\|_{L^\infty} 
            \leq 2\eps_n\theta, \\
            1, &\| z-y\|_{L^\infty}> 
            2\eps_n\theta. 
        \end{cases}
    \end{align}
   Then, it holds that \EEE 
    \begin{align}
        \label{eq:estimate_every_cube}
        \mathsf{M}_n(v^z_n)
        \leq 
        C\eps_n
    \end{align} 
  and additionally, for every $m\in 
    \mathcal{S}^i_\mathrm{g}$, we obtain 
    \begin{align}
        \label{eq:nabla_estimate}
        \mathsf{M}_n\big(v^{z_m^i}_n, S^i_m 
        \cap \{v^{z_m^i}_n< v_n\}\big)
        \leq 
        \frac{C}{|\ln\theta|}\mathsf{M}_n(v_n, 
        S^i_m).
    \end{align}
\end{lemma}
 We refer to  \EEE  Figure  \ref{fig:competitor} for a sketch of $v^z_n$.
\EEE We defer the proof of the lemma to the end of the section \EEE  and continue with the proof of Lemma 
\ref{lem:new_construction}. \EEE
\begin{proof}[Proof of Lemma 
    \ref{lem:new_construction}]
     We define 
$ v^{i, m}_n:=\EEE v^{z^i_m}_n$ for every $i, m$ 
following the definition 
given in Lemma \ref{lem:square_fixing}. 
    We set $\tilde{v}_n:= 
    \min\{(\min_i\min_{m} v^{i, m}_n), 
    v_n\}$. 
    We recall that  \EEE $\bigcup_m Q^i_m$ \EEE  covers 
    $ U_{\eps_n\theta/2} \EEE(\Gamma^n_i)$. 
    Additionally, $ v^{i, m}_n = \EEE 
    b^1_n$  on $Q^i_m$ \EEE for every 
     $i,m$ \EEE and therefore   
    $ \min_{m} v^{i, m}_n  \le \EEE  b^1_n$ in 
    $ U_{\eps_n\theta/2} \EEE (\Gamma^n_i)$. This 
    leads to $\tilde{v}_n \leq  b^1_n$ on 
    $ U_{\eps_n\theta/2} \EEE (\Gamma^n_i)$. \EEE Thus, \EEE 
    it remains to show 
    \begin{align*}
       \sum_{Q_i\in\mathcal{Q}_\mathrm{bad}}\EEE\sum_{m\in \EEE \mathcal{S}^i \EEE } \mathsf{M}_n(v^{i, m}_n, 
        \{v^{i, m}_n< v_n\})
        \leq 
        \frac{C}{|\ln\theta|}
    \end{align*}   
  for  $C>0$ depending  on $j_1$, \EEE  as this implies \eqref{eq:estimate_M_n_tilde_v}. \EEE    We split 
    \begin{align*}
        &\sum_{Q_i\in\mathcal{Q}_\mathrm{bad}}\EEE\sum_{m\in \EEE \mathcal{S}^i \EEE} \mathsf{M}_n(v^{i, m}_n, 
        \{v^{i, m}_n< v_n\}) \\
        =\,&
        \sum_{Q_i\in\mathcal{Q}_\mathrm{bad}}\EEE\sum_{m\in \EEE \mathcal{S}^i_{\rm h} \EEE}
        \mathsf{M}_n(v^{i, m}_n, 
        \{v^{i, m}_n< v_n\}) 
        +
        \sum_{Q_i\in\mathcal{Q}_\mathrm{bad}}\EEE\sum_{m\in\EEE \mathcal{S}^i_{\rm g} \EEE}
        \mathsf{M}_n(v^{i, m}_n, 
        \{v^{i, m}_n< v_n\}). 
    \end{align*}
    Concerning the first part, we combine 
     \eqref{eq:amount_holey_squares}   and 
  \eqref{eq:estimate_every_cube} to 
    obtain 
    \begin{align*}
        \sum_{Q_i\in\mathcal{Q}_\mathrm{bad}}\EEE\sum_{m\in \EEE \mathcal{S}^i_{\rm h} \EEE}
        \mathsf{M}_n(v^{i, m}_n, 
        \{v^{i, m}_n< v_n\})
        \leq
        \sum_{Q_i\in\mathcal{Q}_\mathrm{bad}}\EEE\sum_{m\in \EEE \mathcal{S}^i_{\rm h} \EEE}
        \mathsf{M}_n(v^{i, m}_n)  
        \leq 
        C\theta|\ln\theta|.
    \end{align*}
    For the second part of the sum, we combine 
    \eqref{eq:nabla_estimate}, the fact that 
    every  point is contained in a bounded \EEE number \EEE 
    of squares  $S^i_m$, \EEE  
    and \eqref{equation:uniform_energy_estimate}  
    to get 
    \begin{align*}
        \sum_{Q_i\in\mathcal{Q}_\mathrm{bad}}\EEE\sum_{m\in \EEE \mathcal{S}^i_{\rm g} \EEE} 
        \mathsf{M}_n(v^{i, m}_n,
        \{v^{i, m}_n< v_n\})
        = 
        \sum_{Q_i\in\mathcal{Q}_\mathrm{bad}}\EEE\sum_{m\in \EEE \mathcal{S}^i_{\rm g} \EEE}
        \mathsf{M}_n(v^{i, m}_n, 
        S^i_m\cap \{v^{i, m}_n< v_n\})
        \leq 
        \frac{C}{|\ln\theta|}
        \mathsf{M}_n(v_n)
        \leq 
        \frac{C}{|\ln\theta|},
    \end{align*}
    \EEE where in the first step we also used the definition in \eqref{vnzdef}. \EEE
    Combining the two inequalities and using 
    $\theta|\ln\theta|\le  \frac{1}{|\ln\theta|}$ (see \eqref{eq:theta_is_small})
    then gives  the lemma. 
\end{proof}

\EEE We now proceed with the proof of Lemma \ref{lem:square_fixing}. To this end, we  \EEE 
first define \EEE our \EEE  notion of \textit{slices}. \EEE   We start with a general definition on rectangles and subsequently add some further definitions for the squares in $\mathcal{S}^i$.   \EEE  
\begin{definition}[Slices]
  \label{definition:slice}
    Suppose $ R\subset \R^2$ is a rectangle \EEE with side lengths $\delta , \ell >0$. 
    \begin{enumerate}
    \item[(i)]   We denote the two opposite sides of $R$ of 
    length $\ell$ by  
    $ a$ and $c$.   \EEE There exist  \EEE two points $a_0, c_0\in \R^2$
    and a unit vector $\nu\in \mathbb{S}^1$ such that   we can \EEE
    write 
    \begin{align*}
          a =  
        \bigcup_{k\in [0, \ell]} a_k, \quad
        c =  
        \bigcup_{k\in [0, \ell]} c_k,
    \end{align*} 
    where  $        a_k := a_0 + k\nu$ and $c_k := c_0 + k\nu$ \EEE  for all $k \in [0,\ell]$. \EEE   
Defining the \textit{slices}  
    \begin{align*}
        s^{a, c}_k:= [a_k; c_k],
    \end{align*}   
 $R$  \EEE can be written as \EEE  
    \begin{align*}
     R =\bigcup_{k\in [0, \ell]} s^{a, c}_k. 
    \end{align*}
  Moreover, we choose a  vector $\xi\in\mathbb{S}^1$ perpendicular to $\nu$ such that each $s_k^{a, c}$ can be written as 
       \begin{align}\label{orthog}
        s_k^{a, c}= 
        \bigcup_{\lambda\in [0, \delta]}a_k + \lambda        \xi,
    \end{align}
where we recall that $\H^1(s^{a, c}_k) = \delta$. 

\item[(ii)]  For given $w\in [0, 1]$ and a slice $s^{a, c}_k$, and given $v_n$, we call a set 
$A\subset s^{a, c}_k$ \textit{$w$-low}
if $v_n\leq w$ on $A$.  

    \end{enumerate}
\end{definition}
For the next definition, recall also the definition of $l^1_n$ in~\eqref{eq:definition_level_sets_l_j_n}. 

\begin{definition}[Slices in squares of $\mathcal{S}^i$]\label{newslicdef}
For every 
square $S^i_m$, we set $a^i_m$ to be the left side, 
$b^i_m$ the top, $c^i_m$ the right, and $d^i_m$ to 
be the bottom side. 
We define the \EEE \emph{horizontal and vertical slices}, respectively, by \EEE
\begin{align*}
    s^{i, m, \leftrightarrow}_k := 
    s_k^{a^i_m, c^i_m}, \quad 
    s^{i, m, \, {\mathsmaller{\updownarrow}}}_k:= 
    s_k^{b^i_m, d^i_m} \quad \text{ for $k \in [0,4\eps_n\EEE\theta]$}. \EEE
\end{align*}
For these slices, we define the following notions. 
\begin{itemize}
\item[(i)] If $ s^{i, m, \leftrightarrow}_{k}
\cap \Gamma^n_i=\emptyset$, 
we call $s^{i, m, \leftrightarrow}_{k}$ 
an \textit{empty slice}. 
\item[(ii)]  
If $s^{i, m, \leftrightarrow}_{k}\cap \Gamma^n_i\cap 
\{v_n>l^1_n\}\neq \emptyset$, we call 
$s^{i, m, \leftrightarrow}_{k} $ a \textit{hole slice}.
\item[(iii)]
If $s^{i, m, \leftrightarrow}_{k}\cap\Gamma^n_i 
\neq \emptyset $, $ s^{i, m, \leftrightarrow}_{k}\cap \Gamma^n_i\cap 
\{v_n>l^1_n\} = \emptyset$, 
and 
$$ \sup_{y\in s^{i, m, \leftrightarrow}_{k}} 
v_n(y)-\inf_{y\in s^{i, m, \leftrightarrow}_{k}} 
v_n(y)\leq l^2_n-l^1_n,$$ we call 
$s^{i, m, \leftrightarrow}_{k}$ a \textit{good slice}. 
\item[(iv)]
If $s^{i, m, \leftrightarrow}_{k}\cap\Gamma^n_i 
\neq \emptyset$, $ s^{i, m, \leftrightarrow}_{k}\cap \Gamma^n_i\cap 
\{v_n>l^1_n\} = \emptyset $, 
and 
$$ \sup_{y\in s^{i, m, \leftrightarrow}_{k}} 
v_n(y)-\inf_{y\in s^{i, m, \leftrightarrow}_{k}} 
v_n(y)> l^2_n-l^1_n,$$
 we call 
$s^{i, m, \leftrightarrow}_{k}$ 
a \textit{bad slice}.
\end{itemize}
\end{definition}
\EEE We refer to   Figure \ref{fig:Cube_with_center_A} \EEE for an illustration and an explanation for the names of the slices. Note that the squares and thus the slices depend also on $n$,  although \EEE we do not include this in the notation.   \EEE We define
\begin{align*}
    S_\mathrm{e}^{i, m, \leftrightarrow}:= 
    \{k\in [0,  4\varepsilon_n\theta\EEE]\colon s^{i, m, \leftrightarrow}_k 
    \text{ is an empty slice}\}
\end{align*} 
to be the set of all the indices $k$ where $s^{i, m, \leftrightarrow}_k $ is an empty slice and proceed analogously for $ S_\mathrm{h}^{i, m, \leftrightarrow}$, 
$S_\mathrm{g}^{i, m, \leftrightarrow}$, and 
$S_\mathrm{b}^{i, m, \leftrightarrow}$. We also employ the analogous notation for $s^{i, m, \mathsmaller{\updownarrow}}_k$ and the auxiliary sets.  
\EEE

We proceed with a key  lemma which allows us to control the number of bad slices.  
\begin{lemma}[Bound on bad slices]
    \label{lem:competitor}
    Let $R$ be a rectangle with two opposite sides   $ a, c$ of length $\ell $ and distance $\delta$,  \EEE with $\ell\leq \delta=   4 \eps_n\theta$. Let $0<w_1< w_2$ and define $\Delta w :=  w_2-w_1$.  \EEE  Then,   it holds   
    $\L^1(K^\mathrm{b})\leq 
    \frac{  80\pi\eps_n\theta }{
        (\Delta w)^2|\ln\theta|}$,  where 
\begin{align}\label{KKb} K^\mathrm{b}:=  
\Big\{k\in [0, \ell]   \colon \,  \sup\nolimits_{y\in s^{a, c}_k} v_n(y)-
\inf\nolimits_{y\in s^{a, c}_k} v_n(y)
\geq  \Delta w \Big\}.
\end{align}
\end{lemma}
\begin{proof}
We prove the statement by contradiction: we  assume that 
    \begin{align}
        \label{eq:assumption_K_bad}
        \L^1(K^\mathrm{b})>\frac{ 80 \pi
        \eps_n\theta}{(\Delta w)^2|\ln\theta|}.
    \end{align}
    For brevity, we write  $s_k$  \EEE in place of \EEE $  s^{a, c}_k\EEE$. We begin by estimating the energy of $v_n$ 
    on a bad slice \EEE $s_k$. 
Recall the notation of the  \EEE unit \EEE vector $\xi$ orthogonal to 
    $a$ and $c$, and recall that $\delta$  \EEE  is the length of each slice $s_k$, see \eqref{orthog}.   \EEE  We thus get
    \begin{equation}
        \begin{aligned}
            \label{equation:estimate_bad_slice}   
            &\frac{\eps_n}{2}
            \int_{s_k}|\nabla v_n|^2\,\di\H^1
            \geq 
            \frac{\eps_n}{2}
            \int_0^\delta |\nabla v_n(a_k+ t\xi)\cdot \xi|^2\,\di t
            = 
            \frac{\eps_n}{2}
            \int_0^\delta 
             \left(\left((v_n)^\xi_{a_k}\right)'(t)\right)^2
             \,\dt \\
            \geq \,&
            \frac{\eps_n}{2\delta} 
            (\sup_{s_k}v_n-\inf_{s_k} v_n)^2
            \geq 
            \frac{(\Delta w)^2}{ 8\theta},  
        \end{aligned}
    \end{equation}
    where we use  the \EEE Cauchy-Schwarz inequality in the 
    first step, the slicing notation   
    (see Section \ref{sec:notation}) \EEE in the second,  
    Jensen's inequality in the third, 
    and \EEE the definition   in \eqref{KKb} \EEE as well as $\delta= 4\theta  \eps_n \EEE$  \EEE   in the last step.
     \EEE 
    By definition of $K^\mathrm{b}$   and  
    $\{v_n=0\}\subset \{\nabla v_n=0\}$, \EEE we get
    \begin{equation}
        \begin{aligned}
        \label{equation:MM_of_v_n}
        \mathsf{M}\EEE_n\big(v_n, R\EEE \cap \{v_n>0\}\big)
        &\geq \EEE
        \frac{\eps_n}{2} \int_0^\ell \int_{s_k}|
        \nabla v_n|^2
        \,\di \H^1  \,\di k 
        \geq 
        \frac{\eps_n}{2}
        \int_{k\in K^\mathrm{b}}
        \int_{s_k}|\nabla v_n|^2\,\di \H^1 \,\di k 
         \\
         \geq\,& 
         \frac{ 80\EEE\pi\eps_n\theta}
         {\EEE (\Delta w)^2 \EEE |\ln\theta|}         
        \frac{(\Delta w)^2}{ 8\theta} \EEE
      \EEE = \EEE \frac{10\pi\eps_n}{|\ln\theta|},    
        \end{aligned}
    \end{equation}
   where \EEE we used Fubini's theorem  in the \EEE first \EEE step, and 
    \eqref{eq:assumption_K_bad}--\eqref{equation:estimate_bad_slice} \EEE in  \EEE the third step. 
    
  \EEE Our idea consists in \EEE  constructing an admissible competitor 
    that has less 
    Modica--Mortola 
    energy than $v_n$, which would   contradict \EEE
    \eqref{eq:minimality_of_v_n}. 
    For that purpose, let $ \EEE z$ 
    be the center point of the rectangle
    $R$. We set $r_1:= \eps_n\theta^{1/2}$ 
    and $r_2:= \eps_n\theta^{1/4}$. 
    Now,  inspired by the capacity of the annulus $B_{r_2}(z) \setminus B_{r_1}(z)$, \EEE we define the function 
    \begin{align*}
        v(y):=
             \begin{cases}
            0, &\text{for }|z-y|\leq r_1, \\
            (\ln(r_2)-\ln(r_1))^{-1}\EEE
            (\ln ( \EEE |z-y| \EEE )-\ln(r_1)),
            &\text{for } r_1< |z-y|<r_2, \\
            1, &\text{for } |z-y|\geq r_2,
        \end{cases}
        \EEE
    \end{align*}
 and the competitor $v':= 
    \min\{v_n, v\}$. \EEE
    Note that by definition $ v'$ 
    is an admissible function 
     as by construction \EEE
    $ 0\leq v'\leq  v_n\leq 1$     and   
    $v'\in H^1(\Omega';  [0,1] \EEE )$. 
    Now we calculate $ \mathsf{M}_n(v)$. 
    For the second term, 
    we use 
    \eqref{eq:theta_is_small} to estimate 
    \begin{align}
        \label{equation:estimate_second_term_modica_mortola_v}
        \frac{1}{2\eps_n}\int_{\Omega'}(1-v)^2\,\dx 
        \leq \frac{1}{2\eps_n}
        \L^2\big(B_{r_2}(\EEE z \EEE )\big)
        = \frac{1}{2}{\pi\eps_n \EEE \theta^{1/2}
        \EEE}
        \leq  
        \frac{\pi\eps_n}{2\vert\ln\theta\vert}.
    \end{align} 
    \EEE
    For the first term, one can calculate
    \begin{equation}
    \begin{aligned}
        \label{equation:estimate_first_term_modica_mortola_v}
        \frac{\eps_n}{2}
        \int_{\Omega'}|\nabla v|^2\,\dx
        = \frac{  4 \EEE \pi\eps_n}{|\ln\theta|}
    \end{aligned}
    \end{equation}
    \EEE using polar coordinates and   
    $\ln (\theta^a)=a\ln\theta$.
    Therefore, 
    we can combine 
    \eqref{equation:estimate_second_term_modica_mortola_v}
    and 
    \eqref{equation:estimate_first_term_modica_mortola_v}
    to obtain
    \begin{align}
        \label{equation:MM_of_v}
        \EEE \mathsf{M}\EEE_n(v) \leq \frac{9\pi\eps_n}{2|\ln\theta|} 
        < \frac{9\pi\eps_n}{|\ln\theta|}. \EEE
    \end{align}
    Note that by  
    \eqref{eq:theta_is_small} \EEE and the fact that $\ell\leq \delta=   4 \eps_n\theta$ \EEE  
    we also get  
 $r_1 \geq 8\eps_n\theta\geq \text{diam}(R)
    $ \EEE
     and therefore 
    \begin{align}
        \label{eq:R_subset_B_r_1}
        R\subset B_{r_1}( z).
    \end{align} 
\EEE     With \EEE \eqref{equation:MM_of_v_n}, 
    \eqref{eq:R_subset_B_r_1}, and $v=0$ on $B_{r_1}(z)$ we get
    \begin{align*}
       \mathsf{M}\EEE_n(v_n, \EEE B_{r_1} \EEE ( \EEE  z \EEE )\cap 
        \{v_n> v\})\geq 
        \mathsf{M}_n(v_n, R\cap \{v_n>0\}) \EEE
        \geq\frac{ 10\EEE\pi\eps_n}
        {|\ln\theta|},
    \end{align*}
    and with \eqref{equation:MM_of_v} we obtain 
    \begin{align*}
     \mathsf{M}\EEE_n(v', B_{r_2}( z\EEE) \cap \lbrace v_n > v\rbrace)
        < \frac{ 9\EEE\pi\eps_n}{|\ln\theta|},
    \end{align*}
    which   yields \EEE 
    $  \mathsf{M}\EEE_n(v') -  \mathsf{M}\EEE_n
    (  v_n\EEE)<0$.
    This   contradicts \EEE the 
    minimality of $v_n$ (see 
    \eqref{eq:minimality_of_v_n}) 
    and proves the lemma. 
\end{proof}

 \EEE 
Based on the previous lemma, we can find low slices in the sense of Definition \ref{definition:slice}(ii) in every good square. For brevity we define $\hat{D}_n := (\lfloor  D_n^{-1}\rfloor)^{-1}$,  for $D_n$ as defined in \eqref{Dndef}. \EEE

\begin{lemma}[\EEE Low slices in good squares\EEE]
    \label{lem:good_slice_almost_everywhere}
    Let   $S^i_m\in \mathcal{S}^i$.  
    If 
    \begin{align}
        \label{eq:condition_normal_square}
 \H^1\big(
    (\Gamma^n_i \cap S^i_m) \setminus\{v_n= l^1_n\}
        \big)
    < 
     D_n\eps_n\theta, 
    \end{align} 
    there exist
      $\lambda^\leftrightarrow_p, \lambda^{\mathsmaller{\updownarrow}}_p 
    \in[
        4p\eps_n\theta \hat{D}_n,  4 \EEE (p+1) \EEE \eps_n\theta\hat{D}_n] $
    for every $p\in 
      \{0, 
    \dots, \hat{D}_n^{-1}-1
   \}
    $
    such that 
    $s^{i, m, \leftrightarrow}_{\lambda^\leftrightarrow_p}$
    and  $ 
    s^{i, m, {\mathsmaller{\updownarrow}}}_{\lambda^{\mathsmaller{\updownarrow}}_p}$
    are
    $ l^4_n$-low.  
\end{lemma}

\begin{figure}
  \includegraphics{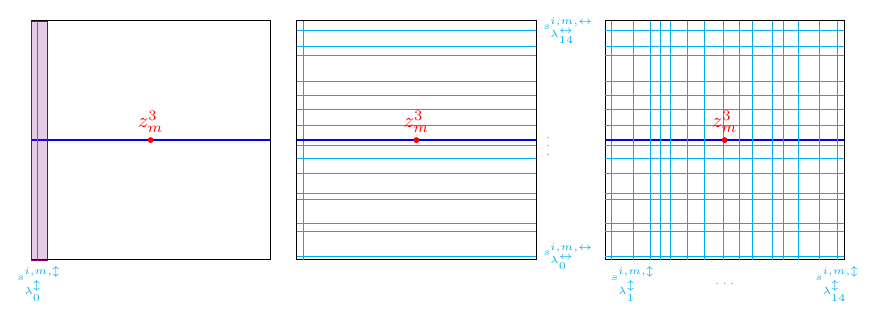}
  \caption{A sketch of the  steps in the proof of \EEE Lemma \ref{lem:good_slice_almost_everywhere} for the square $S^3_m$ (see Figure~\ref{fig:covering_squares}). First figure: Step 1 with the rectangle $ R^{i, m, \mathsmaller{\updownarrow}}_0$ in violet and the resulting $ s^{i, m, \mathsmaller{\updownarrow}}_{\lambda^{\mathsmaller{\updownarrow}}_0}$ in cyan. Second figure: Step 2 with the resulting $ s^{i, m, {\leftrightarrow}}_{\lambda^{\mathsmaller{\updownarrow}}_p}$ in cyan, where for clarity, we omit the rectangles $ R^{i, m, {\leftrightarrow}}_p$. Third figure: Step 3 with the  remaining $ s^{i, m, \mathsmaller{\updownarrow}}_{\lambda^{\mathsmaller{\updownarrow}}_p}$. }
  \label{fig:proof_steps}
\end{figure}

\begin{proof} 
It is not restrictive to assume that 
$ \text{diam}(\Gamma^n_i) > 
4\sqrt{2} \EEE \eps_n\theta$ since $\Gamma^n_i$ separates the 
cube $Q_i$ for every $n$, which requires a minimal 
length independent of $n$. Therefore, for every square 
$S^i_m$, we can find a side which is 
directly connected to the center $z^i_m$ through 
$\Gamma^n_i$.  \EEE Without restriction we assume that  the center $z_m^i$ of $ S^i_m$ \EEE is directly connected 
    to $a^i_m$ (the left side) through 
    $\Gamma^n_i$ \EEE as  the other cases 
    work in exactly the same way up to rotation. \EEE  
We call $R^{i, m, \leftrightarrow}_p $ 
the 
\textit{horizontal rectangle}  enclosed by 
$s^{i, m, \leftrightarrow}_{\lambda^p_1}$ and 
$s^{i, m, \leftrightarrow}_{\lambda^p_2}$, where 
    $\lambda^p_1:=  4p\eps_n\theta\hat{D}_n$ and 
    $\lambda^p_2:=  4(p+1)\eps_n\theta\hat{D}_n$
    for every 
    $p\in\{0, \dots, \hat{D}_n^{-1}  - 1 \EEE \}$, 
    and define the analog for 
   the \textit{vertical rectangle} \EEE 
    $R^{i, m, {\mathsmaller{\updownarrow}}}_p$ with 
    $\leftrightarrow$ replaced 
    by ${\mathsmaller{\updownarrow}}$. For $R^{i, m, \leftrightarrow}_p$, we 
    denote the sides which are not 
    $s^{i, m, \leftrightarrow}_{\lambda^p_1}$ and 
    $s^{i, m, \leftrightarrow}_{\lambda^p_2}$ by 
    $q^{i, m, \leftrightarrow, p}_{1} $ and 
    $q^{i, m, \leftrightarrow, p}_{2}$. \EEE 
    We use the  analogous notation  \EEE  $q^{i, m, {\mathsmaller{\updownarrow}}, p}_1$ and 
    $q^{i, m, {\mathsmaller{\updownarrow}}, p}_{2}$ if $\leftrightarrow$ is
    replaced by ${\mathsmaller{\updownarrow}}$. 
We briefly  describe the strategy of the proof,  and refer also to Figure~\ref{fig:proof_steps} for an illustration. \EEE In Step 
1, we find a 
  vertical slice 
    in the leftmost vertical rectangle $R^{i, m, 
    \mathsmaller{\updownarrow}}_0$ which is 
    $l^2_n$-low. In Step 2, we are able to use 
    the $ l^2_n$-low vertical slice to apply Lemma 
    \ref{lem:competitor} and obtain $l^3_n$-low 
    horizontal slices for every horizontal rectangle. 
    Finally, in Step~3  we apply Lemma \ref{lem:competitor}   
    to all vertical rectangles    (except for  $R^{i, m, 
    \mathsmaller{\updownarrow}}_0$) \EEE
    to obtain $l^4_n$-low vertical slices in 
    every vertical rectangle. 
    
       \smallskip
    \noindent\emph{Step 1: Leftmost vertical rectangle.} \EEE
    As $\Gamma^n_i$ is 
    a continuous curve that connects $z^i_m$ with 
    $a^i_m$, we see that 
    $s^{i, m, {\mathsmaller{\updownarrow}}}_{k}$
     cannot be an empty slice for any 
    $k\in [0, 2\eps_n\theta]$ \EEE 
    (i.e., for the vertical slices left of the center). \EEE 
    
Since \EEE for every hole slice
    $s^{i, m, {\mathsmaller{\updownarrow}}}_k\in 
    s^{i, m, {\mathsmaller{\updownarrow}}}_{\rm h}$
   by definition  it holds \EEE
    $\H^0(s^{i, m, {\mathsmaller{\updownarrow}}}_k
    \cap \Gamma^n_i\cap 
    \{v_n>l^1_n\})\geq 1$, we use
    \eqref{eq:condition_normal_square} and
    the area formula 
    to obtain 
    $ \L^1(S^{i, m, {\mathsmaller{\updownarrow}}}_{\rm h})\leq 
    {D_n\eps_n\theta}
    $. 
    Lemma \ref{lem:competitor} \EEE applied for $w_1 = l_n^1$ and $w_2 = l_n^2$ gives \EEE 
    $ \L^1(S^{i, m, {\mathsmaller{\updownarrow}}}_\mathrm{b})
    \leq  D_n \eps_n\theta$. 
    Therefore, we 
    can find $\lambda^{\mathsmaller{\updownarrow}}_0\in 
   [0,    4 \eps_n\theta\hat{D}_n
  ]$ with 
    $  \lambda^{\mathsmaller{\updownarrow}}_0\in 
    S^{i, m, {\mathsmaller{\updownarrow}}}_\mathrm{g}$, 
  where we recall $\hat{D}_n
    \geq  D_n$.     As a 
    consequence, \EEE using also   $  s^{i, m, \mathsmaller{\updownarrow}}_{\lambda^{\mathsmaller{\updownarrow}}_0}\EEE\cap \{v_n= l^1_n\}\neq\EEE   \emptyset$ by Definition \ref{newslicdef}(iii), \EEE we find that
    $s^{i, m, {\mathsmaller{\updownarrow}}}_{\lambda^{\mathsmaller{\updownarrow}}_0}$
    is $ l^2_n$-low. 
    
       \smallskip
\noindent\emph{Step 2: The horizontal rectangles.} \EEE
  We emphasize that \EEE
    $s^{i, m, {\mathsmaller{\updownarrow}}}_{\lambda^{\mathsmaller{\updownarrow}}_0}
    \cap R^{i, m, \leftrightarrow}_p $ is $l^2_n$-low  for every $ p\in \{0, \dots, \hat{D}_n^{-1}  -1 \EEE \}$. 
  We apply Lemma \ref{lem:competitor} 
    to the rectangle 
    $R^{i, m, \leftrightarrow}_p $ for every 
    $p\in\{0, \dots, \hat{D}_n^{-1}  -1 \EEE \}$
   with \EEE $w_1 = l_n^2$
     and $w_2 = l_n^3$, and the 
    sides $a = q^{i, m, \leftrightarrow, p}_{1}, 
    c = q^{i, m, \leftrightarrow, p}_{2}$. 
    Using a similar \EEE  
    argument as above, we get 
    the existence of $\lambda^\leftrightarrow_p
    \in [
        4p\eps_n\theta \hat{D}_n, 
        4(p+1)\eps_n\theta \hat{D}_n
   ]$ such that 
    $ s^{i, m, \leftrightarrow}_{\lambda^\leftrightarrow_p}$ 
    is $l^3_n$-low, where we also used  
    $ l^3_n-l^2_n\geq l^2_n-l^1_n$ due to 
 \eqref{eq:easy_lvl_set_estimate}.    
    \EEE\EEE Since $l^3_n \le l^4_n$,
     the proof for the horizontal slices is concluded. 
     
        \smallskip
\noindent\emph{Step 3: The remaining vertical 
    rectangles.} By Step 2, \EEE   
    $ s^{i, m, \leftrightarrow}_{\lambda^\leftrightarrow_0}
    \cap  R^{i, m, {\mathsmaller{\updownarrow}}}_p$ 
    is $l^3_n$-low  for every $p\in \{0, \dots, \hat{D}_n^{-1}  -1 \EEE \}$.  
    Repeating the last argument for  
     $R^{i, m, {\mathsmaller{\updownarrow}}}_p$  \EEE
    up to rotation and relabeling, \EEE 
    we finally get   the \EEE
    existence of 
    $\lambda^{\mathsmaller{\updownarrow}}_p \in 
    [4p\eps_n\theta \hat{D}_n, 
        4(p+1)\eps_n\theta \hat{D}_n
    ]$  for every 
    $p\in\{0, \dots, \hat{D}_n^{-1}  - 1 \EEE \}$ \EEE such that 
    $ s^{i, m, {\mathsmaller{\updownarrow}}}_{\lambda^{\mathsmaller{\updownarrow}}_p}$
    is $ l^4_n$-low, \EEE where we again applied Lemma 
    \ref{lem:competitor}, this time for $w_1 = l_n^3$ and 
    $w_2 = l_n^4$, 
  recalling 
    $l^4_n-l^3_n\geq l^2_n-l^1_n$ 
    due to \eqref{eq:easy_lvl_set_estimate}. 
    This concludes the proof of the lemma. \EEE
    \end{proof}
\EEE We close the section with the proof of Lemma \ref{lem:square_fixing}. \EEE

\begin{proof}[Proof of Lemma \ref{lem:square_fixing}]
    As  $\|\nabla v^z_n \|^2_{L^\infty}\leq 
    \frac{C}{(\eps_n\theta)^2}$ and 
    the volume of a square of \EEE sidelength \EEE $4\eps_n\theta$
    \EEE is  $ 16 (\eps_n\theta)^2$,  \EEE
    the estimate \eqref{eq:estimate_every_cube} is  
     straightforward  and therefore  omitted. 
    Concerning \eqref{eq:nabla_estimate}, we 
    can write 
    \begin{align*}
        \nabla v^z_n(y) = 
        \begin{cases}
            (\frac{1-b^1_n}{\eps_n\theta}, 
            0)^T, & 
            |( z\EEE-y)_1|> |( z\EEE-y)_2| \text{ and } 
            \eps_n\theta<\| z\EEE-y\|_{L^\infty} 
            <2\eps_n\theta, \\ 
            (0, \frac{1-b^1_n}{\eps_n\theta}
            )^T, & 
            |( z\EEE-y)_2|> |( z\EEE-y)_1| \text{ and }
            \eps_n\theta<\| z\EEE-y\|_{L^\infty} 
            <2\eps_n\theta, \\
            (0, 0)^T, & \| z\EEE-y\|_{L^\infty}\leq 
            \eps_n\theta \text{ or }
            \| z\EEE-y\|_{L^\infty}\geq 
            2\eps_n\theta,
        \end{cases}
    \end{align*}
    which describes $\nabla v^z_n$ up to   an  
    $L^2$-null set. 
    We now analyze the energy of $ v^z_n$ 
    along slices, 
    where \EEE without restriction we only \EEE treat the case of horizontal 
    slices because the vertical case works 
    in the same way up to rotation.  We recall the slicing notation and 
    use  the fact that $ (\nabla v^z_n)_1 = \nabla v^z_n\cdot 
    e_1$, $(\nabla v^z_n)_2 = \nabla v^z_n\cdot 
    e_2$. 
 For   every \EEE $k \in [0,4\eps_n\theta]$, \EEE  we   have \EEE the identity      \begin{align*}
        \int_{s^{i, m, \leftrightarrow}_k}
        ((\nabla v^z_n)_1)^2\,\di \H^1 
        = 
      \EEE  \int_0^{4\eps_n\theta} \EEE
        (\nabla v^z_n(a^{i, m, \leftrightarrow}_k 
        + t e_1)\cdot e_1)^2\,\di \EEE t \EEE 
        = 
        \int_0^{4\eps_n\theta}
        \left(\left((v^z_n)^{e_1}_{a^{i, m, 
        \leftrightarrow}_k}\right)'(t)\right)^2\,\dt,
    \end{align*}
       where 
    $a^{i, m , \leftrightarrow}_k:= 
    (z^{i, m}_1-2\eps_n\theta, 
    z^{i, m}_2-2\eps_n\theta 
    + k)^T$. 
       Due to $ \| \nabla v^z_n\|^2_{L^\infty}\leq 
    \frac{C}{(\eps_n\theta)^2}$, we   estimate   
    \begin{align}
        \label{eq:energy_competitor_slice} 
        \int_{0}^{4\eps_n\theta}
        \frac{\eps_n}{2} 
        \left(\left((v^z_n)^{e_1}_{a^{i, m, \leftrightarrow}_k}
        \right)'(t)\right)^2
        + 
        \frac{1}{4\eps_n}\left(1-
        (v^z_n)^{e_1}_{a^{i, m, \leftrightarrow}_k}
     (t) 
        \right)^2\,\dt
        \leq \frac{C}{\theta}.
    \end{align}
    If 
    $s^{i, m, \leftrightarrow}_k\cap \{v^z_n<v_n\}
    = \emptyset$, then 
    we have $\mathsf{M}_n(v^z_n, 
    s^{i, m, \leftrightarrow}_k\cap \{v^z_n<v_n\})=0$,  i.e., the slice does not contribute to the energy  $\mathsf{M}_n(v^z_n, 
   \{v^z_n<v_n\})=0$. \EEE
    If on the other hand  it holds \EEE
    $s^{i, m, \leftrightarrow}_k\cap \{v^z_n<v_n\}
    \neq \emptyset$, \EEE the definition in \eqref{vnzdef} implies that \EEE there exists a point 
    $y\in s^{i, m, \leftrightarrow}_k$ with 
    $ v_n(y)\geq b^1_n$. We can find 
    $ t_y\in [0, 
    4\eps_n\theta]$ 
     and $ p_y
    \in\{0,  \dots, \EEE \hat{D}_n^{-1}-1\}$
    \EEE
    such that $ y = ~ a^{i, m, \leftrightarrow}_k  
    + t_y e_1$ 
     and \EEE
    $t_y\in
     [ 4  p_y\eps_n\theta  \hat{D}_n, \EEE 
    4(p_y+1)\eps_n\theta \hat{D}_n \EEE ]$. 
    By Lemma \ref{lem:good_slice_almost_everywhere},   there exists $\lambda^{\mathsmaller{\updownarrow}}_{p_y}$ such that 
    $ s^{i, m, {\mathsmaller{\updownarrow}}}_{\lambda^{\mathsmaller{\updownarrow}}_{p_y}}$ \EEE
     is $l^4_n$-low, \EEE and thus in particular \EEE 
    $v_n((a^{i, m, \leftrightarrow}_k + 
    \lambda^{\mathsmaller{\updownarrow}}_{ p_y} 
      e_1)
)\leq l^4_n$. 
    Due to $ t_y, \lambda^{\mathsmaller{\updownarrow}}_{p_y} \EEE \in
     [ 4  p_y\eps_n\theta\hat{D}_n, 
    4(p_y+1)\eps_n\theta \hat{D}_n]$  
    we get 
    $ 
      | \lambda^{\mathsmaller{\updownarrow}}_{p_y} \EEE 
    -
    t_y 
    |\leq  4\eps_n\theta  \hat{D}_n. \EEE
    $ 
  Recall the definition of $D_n$ in \eqref{Dndef} as well as $\hat{D}_n := (\lfloor  D_n^{-1}\rfloor)^{-1}$. \EEE   By Jensen's inequality, we get 
    \begin{align*}
        \frac{\eps_n}{2}\int_{0}^{4\eps_n\theta}
        \left(
        \left(
            (v_n)^{e_1}_{a^{i, m, \leftrightarrow}_k}\right)'
        (t)\right)^2\,\dt \geq 
        \frac{(b^1_n-l^4_n)^2 }
        {8\theta  \hat{D}_n \EEE }
        \geq \frac{C|\ln\theta|}{\theta}
    \end{align*}
    \EEE for some $C>0$ depending on $j_1$, where we use that $b^1_n-l^4_n>0$  and $l_n^2-l_n^1>0$ \EEE are bounded from below independently of $n$, and only depending on $j_1$,  see \eqref{eq:definition_level_sets_b_j_n} and \eqref{eq:definition_level_sets_l_j_n}. \EEE This leads to 
     \begin{align}
        \label{eq:bad_energy_slice}
        \frac{\eps_n}{2}
        \int_{s^{i, m, \leftrightarrow}_k} 
        |(\nabla v_n)_1|^2 \,\di\H^1(x)
        \geq \frac{C|\ln\theta|}{\theta}
    \end{align}
    for every $ k$ with 
    $s^{i, m , \leftrightarrow}_k\cap \{v^z_n <   v_n\}
    \neq \emptyset$. Taking 
    \eqref{eq:energy_competitor_slice} and 
    \eqref{eq:bad_energy_slice}, integrating 
    over all $k$ 
     satisfying \EEE
    $s^{i, m , \leftrightarrow}_k\cap \{v^z_n < v_n\}
    \neq \emptyset$ 
    and applying 
    the area formula leads to 
    \begin{align}
        \label{eq:first_gradient_part}
        \frac{\eps_n}{2}
        \int_{S^i_m\cap \{v^z_n<v_n\}}
        |(\nabla v^z_n)_1|^2\,\dx
        +  
        \frac{1}{4\eps_n}     \int_{S^i_m\cap \{v^z_n<v_n\}} \EEE (1-v^z_n)^2\,\dx 
        \leq 
        \frac{C\eps_n}{|\ln\theta|}
        \int_{S^i_m}
        |(\nabla v_n)_1|^2\,\dx.
    \end{align}
    Repeating the same argument for 
    the second part of the gradient, we obtain 
    \begin{align}
        \label{eq:second_gradient_part}
        \frac{\eps_n}{2}
        \int_{S^i_m\cap \{v^z_n<v_n\}}
        |(\nabla v^z_n)_2|^2\,\dx
        +  
        \frac{1}{4\eps_n}     \int_{S^i_m\cap \{v^z_n<v_n\}} \EEE  (1-v^z_n)^2\,\dx 
        \leq 
        \frac{C\eps_n}{|\ln\theta|}
        \int_{S^i_m}
        |(\nabla v_n)_2|^2\,\dx.
    \end{align}
    Taking the sum of 
    \eqref{eq:first_gradient_part} and 
    \eqref{eq:second_gradient_part}, we get 
    \begin{align*}
        \mathsf{M}_n\big(v^z_n, S^i_m\cap \{v^z_n<v_n\}\big)
        \leq 
        \frac{C\eps_n}{|\ln\theta|}
        \int_{S^i_m}
        |\nabla v_n|^2\,\dx
        \leq 
            \frac{C}{|\ln\theta|}
         \mathsf{M}_n(v_n, S^i_m),
    \end{align*} 
    which shows \eqref{eq:nabla_estimate} and 
    finishes the proof of the lemma.
\end{proof}

\section*{Acknowledgements} 
 The authors wish to thank Kerrek Stinson for fruitful discussions. \EEE
This research was funded by the Deutsche 
Forschungsgemeinschaft (DFG, German Research Foundation)
 - 377472739/GRK 2423/2-2023. The authors are very grateful for this support. \\
\textbf{Data Availability Statement}. No datasets were generated or analyzed during the current
study. \\
\textbf{Conflict of Interest}. The authors declare that they have no conflict of interest.

\printbibliography

\end{document}